\documentclass[12pt,letterpaper,twoside,reqno]{amsart}

\usepackage[margin=1in]{geometry}
\usepackage[protrusion=true,expansion=false]{microtype}
\usepackage{enumitem}
\usepackage{tikz-cd}
\usepackage{amssymb,colonequals}
\usepackage{mathtools}
\usepackage{aliascnt}

\usepackage{xcolor}

\definecolor{citationblue}{HTML}{004B87}
\definecolor{referenceblue}{HTML}{63BAFF}
\definecolor{reflavender}{HTML}{b5a2cb}
\definecolor{referencepink}{HTML}{B05276}
\usepackage[colorlinks=true,linkcolor=referencepink,citecolor=citationblue,urlcolor=referenceblue,linkbordercolor=reflavender,citebordercolor=citationblue,urlbordercolor=referenceblue]{hyperref}
\AddToHook{begindocument/end}{\hypersetup{pdfborder={0 0 1}}}
\usepackage[nameinlink,noabbrev]{cleveref}

\usepackage{mathpazo}
\usepackage{euler}

\numberwithin{equation}{section}

\allowdisplaybreaks[2]

\makeatletter
\def\thm@space@setup{%
  \thm@preskip=6pt plus 3pt minus 2pt
  \thm@postskip=6pt plus 3pt minus 2pt
}
\makeatother

\setlist[enumerate]{label=\textup{(\roman*)},leftmargin=2em,itemsep=0.25em,topsep=0.35em}
\setlist[itemize]{leftmargin=1.7em,itemsep=0.25em,topsep=0.35em}

\newtheorem{theorem}{Theorem}[section]
\newaliascnt{proposition}{theorem}
\newtheorem{proposition}[proposition]{Proposition}
\aliascntresetthe{proposition}
\newaliascnt{lemma}{theorem}
\newtheorem{lemma}[lemma]{Lemma}
\aliascntresetthe{lemma}

\theoremstyle{definition}
\newaliascnt{definition}{theorem}
\newtheorem{definition}[definition]{Definition}
\aliascntresetthe{definition}
\newaliascnt{construction}{theorem}
\newtheorem{construction}[construction]{Construction}
\aliascntresetthe{construction}
\AddToHook{env/construction/end}{\qed}
\newaliascnt{example}{theorem}
\newtheorem{example}[example]{Example}
\aliascntresetthe{example}

\theoremstyle{remark}
\newaliascnt{remark}{theorem}
\newtheorem{remark}[remark]{Remark}
\aliascntresetthe{remark}

\crefname{theorem}{Theorem}{Theorems}
\crefname{proposition}{Proposition}{Propositions}
\crefname{lemma}{Lemma}{Lemmas}
\crefname{definition}{Definition}{Definitions}
\crefname{construction}{Construction}{Constructions}
\crefname{example}{Example}{Examples}
\crefname{remark}{Remark}{Remarks}
\crefname{section}{Section}{Sections}
\crefname{subsection}{Subsection}{Subsections}
\crefname{subsubsection}{Section}{Sections}
\Crefname{subsubsection}{Section}{Sections}
\crefname{equation}{Equation}{Equations}

\newcommand{\R}{\mathbb R}
\newcommand{\Z}{\mathbb Z}
\newcommand{\C}{\mathbb C}

\title{Discretizing the Dirac Operator on $\R^n$}

\author[Lily Zhang]{Lily Zhang}
\address[Lily Zhang]{Department of Mathematics, Texas A\&M University}
\email{lilyzhang@tamu.edu}
\date{}
\hypersetup{pdftitle={Discretizing the Dirac Operator},pdfauthor={Lily Zhang}}



\begin{document}

\begin{abstract}
For $n\geqslant 1$, we show that the coarse and local index classes of the spin Dirac operator on $\mathbb R^n$ admit representatives constructed from coordinate shifts. Using the Loring element, we obtain explicit Laurent polynomial formulas in the coordinate unitaries on $\mathbb Z^n$. To represent the local index, we join the corresponding operators on consecutive dyadic lattices by continuous paths.
\end{abstract}

%%%%%%%%%%%%%%%%%%%%%%%%%%%%%%%%%%%%%%%

\maketitle

%\tableofcontents

\section{Introduction}

\subsection{Background and motivation}

Let us start with a simple picture. Suppose we mark four equally spaced points on a circle of circumference four. A quarter turn takes each marked point to the next. Imagine winding the real line around the circle, starting with $0$ at one of the marked points. The four marked points then \emph{lift} to the integers, and we lift the quarter turn to the translation that takes $1$ to $0$. This is one of the translations generated by the Dirac operator on the line. For a smooth function $f$ of compact support, the translated function takes the value $f(m+1)$ at each integer $m$. Thus we obtain the backward shift of the values of $f$ on $\Z$. On $\Z^n$ we have one such shift in each coordinate. This brings us to the question that motivated this paper.

\begin{center}
\textit{Can we use coordinate shifts to represent the coarse and local index classes of the Dirac operator on $\R^n$?}
\end{center}

%coarse index stop, local index, however, we need to take...

%Now the sum is the same,,,... order...(1.1)

For the coarse index in dimension one, we use the backward shift on $\Z$. For the local index, however, we will be taking smaller and smaller steps. Let us go back to the circle. An eighth of a turn takes each of the four marked points halfway to the next. If we mark the four midpoints as well, we obtain the backward shift on $\frac12\Z$. Bisecting the arcs again, we obtain the shift on $\frac14\Z$, and so on. Each subdivision halves the length of a step, that is, the propagation of the shift. We would like to join these shifts by a uniformly norm-continuous path of unitaries whose propagation goes to zero, as in Yu's definition of the localization algebra \cite[Definition 3.1]{Yu1997}.

Let us compare the backward shifts on $\Z$ and $\frac12\Z$. To view both shifts on $\ell^2(\frac12\Z)$, we extend the shift on $\Z$ by the identity on $\ell^2(\Z+1/2)$. Write $\delta_x$ for the basis vector at $x$. The first shift takes $\delta_1$ to $\delta_0$ and $\delta_{1/2}$ to itself. The second takes $\delta_1$ to $\delta_{1/2}$ and $\delta_{1/2}$ to $\delta_0$. We can swap $\delta_0$ and $\delta_{1/2}$ by rotating their difference through a half turn without changing their sum. For $0\leqslant t\leqslant1$ we take
\begin{equation}\label{eq:intro-shift-path}
    \begin{aligned}
        \delta_1+\delta_{1/2}&\longmapsto\delta_0+\delta_{1/2},\\
        \delta_1-\delta_{1/2}&\longmapsto e^{\pi\mathrm{i}t}(\delta_0-\delta_{1/2}).
    \end{aligned}
\end{equation}
The two vectors on each side of \eqref{eq:intro-shift-path} are orthogonal and have norm $\sqrt{2}$. We do the same for each pair $\delta_{m+1},\delta_{m+1/2}$ with $m\in\Z$. This gives a path of unitaries joining the two shifts. Since each pair is taken to linear combinations of $\delta_m$ and $\delta_{m+1/2}$, the propagation is at most one.

In \eqref{eq:intro-shift-path} and all its integer translates, we replace each $\delta_x$ by $\delta_{x/2}$. We obtain a path joining the shifts on $\frac12\Z$ and $\frac14\Z$, now with propagation at most $1/2$. We extend each operator in the first path to $\ell^2(\frac14\Z)$ by the identity on the new basis vectors, such as $\delta_{1/4}$. The first path then ends where the second begins. Continuing in this way, we obtain a path on $[0,\infty)$. Since we use the same formula for the half turn on each unit interval, the path is uniformly norm-continuous. Each dilation halves the bound on propagation.

\subsection{Main results}

%subsubsection , 1.2.1, 1.2.2 coarse/local
%%% transition: we give general... 

We now state our results in arbitrary dimension. Let $D_n$ be the spin Dirac operator on $\R^n$. We write $\operatorname{Ind}(D_n)$ for its coarse index in the $K$-theory of the Roe algebra $C^*(\R^n)$ and $\operatorname{Ind}_L(D_n)$ for its local index in the $K$-theory of the localization algebra $C_L^*(\R^n)$ \cite{WillettYu2020}.

\subsubsection{The coarse index}

We first construct a generator of $K_{n\bmod 2}(C^*(\Z^n))$ using Laurent polynomials in the coordinate unitaries.

Let $e_1,\ldots,e_n$ be the standard basis vectors of $\R^n$. Let $e_0$ be a rank-one projection on a separable infinite-dimensional Hilbert space $H$. For $1\leqslant j\leqslant n$, let $u_j$ be the unitary on $\ell^2(\Z^n)\otimes H$ given by
\begin{equation}\label{eq:intro-coordinate-unitaries}
    u_j(\delta_x\otimes\xi)=\delta_{x-e_j}\otimes e_0\xi+\delta_x\otimes(1-e_0)\xi
\end{equation}
for all $x\in\Z^n$ and $\xi\in H$. Thus $u_j$ acts by the backward shift in the $j$th coordinate on $\ell^2(\Z^n)\otimes e_0H$ and by the identity on its orthogonal complement. These unitaries commute. Since $e_0$ has rank one, $(u_j-1)$ is locally compact. It has propagation one, so $(u_j-1)\in C^*(\Z^n)$.

% (u_j-1)... 

% but e(u,u) not finite propagation, but we want...(transition)

In dimension one we take $v=u_1$. In dimension two we use the smooth functions $f,g,h$ of \cref{def:loring-element} to construct the Loring element $e(u_1,u_2)$. Since $u_1$ and $u_2$ commute, $e(u_1,u_2)$ is a projection \cite[\S\,3, (2)--(3)]{Willett2020}. It does not have finite propagation, so we approximate $f,g,h$ uniformly on $S^1$ by Laurent polynomials $f_L,g_L,h_L$ of degree at most $L$. We choose the polynomials to be real-valued on $S^1$ with $f_L(1)=1$ and $g_L(1)=h_L(1)=0$.

%% we use f,g,h to construct loring element, e 里面有fgh，我们现在要构造，所以。。。具体的在3.4

For a unitary $u$ in a unital $C^*$-algebra $B$ and $v\in M_\ell(B)$, let
\begin{equation}\label{eq:intro-loring-polynomial}
    e_L(u,v)\colonequals
    \begin{pmatrix}
        f_L(u) & g_L(u)+h_L(u)v\\
        v^*h_L(u)+g_L(u) & 1-f_L(u)
    \end{pmatrix}.
\end{equation}
Here we write $u$ for $uI_\ell$. As $L\to\infty$, $e_L(u_1,u_2)$ converges in norm to $e(u_1,u_2)$.

%% clarify q,q_0 pair definition.

Write $p_\ell^{(2\ell)}\colonequals\operatorname{diag}(I_\ell,0_\ell)$. In dimension two we take the ordered pair $(q,q_0)\colonequals(e_L(u_1,u_2),p_1^{(2)})$. For $m\geqslant3$, we evaluate the matrices from dimension $m-1$ at the first $m-1$ coordinate unitaries on $\Z^m$. If $m$ is odd, we replace the pair $(q,q_0)$ by the matrix
\begin{equation}\label{eq:odd-recursion}
    v\colonequals\bigl(1+(u_m-1)q_0\bigr)\bigl(1+(u_m^*-1)q\bigr).
\end{equation}
If $m$ is even, we replace the $\ell\times\ell$ matrix $v$ by the ordered pair
\begin{equation}\label{eq:intro-even-recursion}
    (q,q_0)\colonequals\bigl(p_\ell^{(2\ell)},e_L(u_m,v)\bigr).
\end{equation}

All the matrix entries are Laurent polynomials in the coordinate unitaries and hence have finite propagation. If we replace each $u_j$ by $1$, we obtain a matrix over $\C$, which we call the \emph{scalar part}. Since $e_L(1,v)=p_\ell^{(2\ell)}$ for every $\ell\times\ell$ matrix $v$, the matrices $q$ and $q_0$ have the same scalar part in every even dimension.

Let $0<\rho<1/4$. A \emph{$\rho$-quasi-projection} is a self-adjoint matrix $q$ with $\|q^2-q\|<\rho$. Let $\chi\colonequals\chi_{[1/2,\infty)}$. If $q$ and $q_0$ are two such matrices with the same scalar part, then $[\chi(q)]$ and $[\chi(q_0)]$ map to the same class in $K_0(\C)$. Thus the ordered pair $(q,q_0)$ represents $[\chi(q)]-[\chi(q_0)]$ in $K_0(C^*(\Z^n))$. A \emph{$\rho$-quasi-unitary} is a matrix $v$ with $\|v^*v-1\|,\|vv^*-1\|<\rho$. It is invertible and represents $[v]$ in $K_1(C^*(\Z^n))$.

%%%%%% motivation, why we compute

%%% same scalar, same class, spell out

%%%%%% duplication to 1.3

%%% the two matrices

\begin{theorem}[Roe algebra representatives, see \cref{thm:roe-generators}]\label{thm:intro-roe-representatives}
Let $n\geqslant1$ and $0<\rho<1/4$. Choose $L$ sufficiently large. If $n$ is even, the matrices $q$ and $q_0$ are $\rho$-quasi-projections. If $n$ is odd, the matrix $v$ is a $\rho$-quasi-unitary.

Let $\beta_n$ be the class of the pair or the quasi-unitary and let $i_n\colon\Z^n\hookrightarrow\R^n$ be the inclusion. Then $\beta_n$ and $(i_n)_*\beta_n$ generate $K_{n\bmod 2}(C^*(\Z^n))$ and $K_{n\bmod 2}(C^*(\R^n))$, respectively. Moreover,
\begin{equation}\label{eq:coarse-dirac-index-comparison}
    (i_n)_*\beta_n=\varepsilon_n\operatorname{Ind}(D_n)\qquad\text{for some }\varepsilon_n\in\{-1,1\}.
\end{equation}
\end{theorem}

For $n\geqslant2$, we show that the Mayer--Vietoris boundary map, with the half-space $x_n\leqslant0$ first, takes $\beta_n$ to $(-1)^{n-1}\beta_{n-1}$. Since the boundary maps are isomorphisms, $\beta_n$ is a generator if and only if $\beta_1$ is.

\subsubsection{The local index}

We evaluate the Laurent polynomials at the coordinate unitaries on $2^{-k}\Z^n$ for each integer $k\geqslant0$. 

Can we simply use \eqref{eq:intro-shift-path} in each coordinate? At time zero we want $e_L(u_1,u_2)$ on $\Z^2$ and its scalar part $p_1^{(2)}$ on the new points of $\frac12\Z^2$. On the summand corresponding to $\Z\times(\Z+1/2)$, the two coordinate paths start at $u_1$ and $1$, respectively. Substitution in \eqref{eq:intro-loring-polynomial} gives $e_L(u_1,1)$ on this summand. We first join $p_1^{(2)}$ to $e_L(u_1,1)$ and then follow the path given by substitution.

For each integer $k\geqslant0$ and $1\leqslant j\leqslant n$, let
\begin{equation}\label{eq:intro-dyadic-coordinate-unitaries}
    S_j^{(k)}\delta_x\colonequals\delta_{x+2^{-k}e_j},\qquad
    u_j^{(k)}\colonequals 1+\bigl((S_j^{(k)})^{-1}-1\bigr)\otimes e_0,
\end{equation}
for all $x\in2^{-k}\Z^n$. By \eqref{eq:intro-coordinate-unitaries}, we have $u_j^{(0)}=u_j$.

Let
\begin{equation}\label{eq:intro-euclidean-module}
    H_{\R^n}\colonequals
    \ell^2\left(\bigcup_{k\geqslant0}2^{-k}\Z^n\right)\otimes H. 
\end{equation}
The \emph{dilation} $x\mapsto x/2$ defines a unitary
\begin{equation}\label{eq:intro-dilation}
\begin{aligned}
    W\colon H_{\R^n}&\longrightarrow H_{\R^n},\\
    \delta_x\otimes\xi&\longmapsto\delta_{x/2}\otimes\xi.
\end{aligned}
\end{equation}
We also write $W$ for any finite direct sum of copies of this unitary.

%%%% some copies

\begin{theorem}[Localization algebra representatives, see \cref{thm:localization-generators}]\label{thm:intro-localization-representatives}
Let $n\geqslant1$ and $0<\rho<1/4$. Choose $L$ sufficiently large. Write each matrix in \cref{thm:intro-roe-representatives} as $P(u_1,\ldots,u_n)$, where $P$ is an $\ell\times\ell$ matrix of Laurent polynomials.

For each such $P$ there is a piecewise smooth path $a$ on $[0,\infty)$ with $a-P(1,\ldots,1)\in M_\ell(C_L^*(\R^n))$. For every integer $k\geqslant0$, $a(k)$ acts by $P(u_1^{(k)},\ldots,u_n^{(k)})$ on $(\ell^2(2^{-k}\Z^n)\otimes H)^{\oplus\ell}$ and by $P(1,\ldots,1)$ on the orthogonal complement. For $0\leqslant t'\leqslant1$ we have
\begin{equation}\label{eq:intro-path-dilation}
    \begin{aligned}
        a(k+t')&=W^ka(t')W^{-k},\\
        \operatorname{prop}\bigl(a(k+t')-P(1,\ldots,1)\bigr)&\leqslant\bigl(\lceil n/2\rceil+L\lfloor n/2\rfloor\bigr)2^{-k}.
    \end{aligned}
\end{equation}

If $n$ is even, the paths corresponding to $q$ and $q_0$ form an ordered pair of $\rho$-quasi-projections in $M_\ell(C_L^*(\R^n)^+)$. We take the constant path for the scalar projection. If $n$ is odd, the path corresponding to $v$ is a $\rho$-quasi-unitary in the same algebra.

Let $\widetilde{\beta}_n$ be the class of the pair or the quasi-unitary. Then $\widetilde{\beta}_n$ generates $K_{n\bmod 2}(C_L^*(\R^n))$ and
\begin{equation}\label{eq:evaluation-of-localization-representative}
    (\operatorname{ev}_0)_*\widetilde{\beta}_n=(i_n)_*\beta_n,\qquad
    \widetilde{\beta}_n=\varepsilon_n\operatorname{Ind}_L(D_n),
\end{equation}
where $(\operatorname{ev}_0)_*$ is induced by the evaluation-at-zero $*$-homomorphism $a\mapsto a(0)$ and $\varepsilon_n$ is the sign in \eqref{eq:coarse-dirac-index-comparison}.
\end{theorem}

%%%%% evaluation at zero we should specify the path, .... 

Taking $k=0$ in the description of $a(k)$ gives the first equality in \eqref{eq:evaluation-of-localization-representative}. By \cite[\S\,4]{Yu1997}, $(\operatorname{ev}_0)_*$ takes $\operatorname{Ind}_L(D_n)$ to $\operatorname{Ind}(D_n)$. Since $(\operatorname{ev}_0)_*$ is an isomorphism by \cite[Theorem 3.3.6]{WillettYu2020}, the second equality follows from \eqref{eq:coarse-dirac-index-comparison}.

\subsection{Related work}

%%%%%%refree, ....

%%%% subsubsection, math, physics,...

\subsubsection{Roe algebras and localization algebras}

We identify $C(\mathbb T^n)$ with a $C^*$-subalgebra of the Roe algebra $C^*(\Z^n)$ using the Fourier transform and the map $T\mapsto T\otimes e_0$. Li and Willett \cite{LiWillett2018} showed that any element of $K_0(C(\mathbb T^2))$ with first Chern class one maps to a generator of $K_0(C^*(\Z^2))$. For general $n$, we identify $\R^n$ with $(S^1\setminus\{1\})^n$ and extend functions in $C_0(\R^n)$ by zero to $\mathbb T^n$. Ewert and Meyer \cite{EwertMeyer2019} showed that under the composite inclusion $C_0(\R^n)\hookrightarrow C^*(\Z^n)$ the Bott class maps to a generator of $K_{n\bmod 2}(C^*(\Z^n))$. In \cref{thm:intro-roe-representatives} we give explicit Laurent polynomial representatives for this generator up to sign.

In dimension one, Ludewig and Thiang \cite{LudewigThiang2022} represented a generator of $K_1(C^*(\R))$ by the right shift on a copy of $\ell^2(\Z)$ in $L^2(\R)$, extended by the identity on its orthogonal complement.

For the local index we use the Laurent polynomials on every dyadic lattice. We obtain the path on $[k,k+1]$ from the path on $[0,1]$ by dilation. Yu \cite{Yu1997} used the same dilations $x\mapsto 2^{-k}x$ in the Euclidean case of his proof of the coarse Baum--Connes conjecture for simply connected Riemannian manifolds with nonpositive curvature and bounded geometry. To define the local index map from $K$-homology to the $K$-theory of the localization algebra, he used partitions of unity to define a family of operators $F(t)$ such that $\operatorname{prop}(F(t))\to0$ as $t\to\infty$. 

Subsequently, Yu \cite{Yu1998} proved the same conjecture for proper metric spaces with finite asymptotic dimension. In the proof, he used quasi-projections and quasi-unitaries of finite propagation to represent $K$-theory classes of the kernel of evaluation at zero.

\subsubsection{Lattice Dirac operators}

When we discretize the free Dirac operator on $\R^n$, we can ask whether the resolvents converge in norm as the lattice spacing goes to zero. In dimensions one, two and three, Cornean, Garde and Jensen \cite{CorneanGardeJensen2022} showed that the answer depends on the choice of discretization. For a discretization on the square lattice, Schmidt and Umeda \cite{SchmidtUmeda2023} proved strong resolvent convergence and showed that norm resolvent convergence fails. 

Nakamura \cite{Nakamura2024} proved generalized norm resolvent convergence for a discrete Dirac operator with a Wilson term and for the staggered fermion model.

Can we also recover the index of a Dirac operator from a discretization? In lattice gauge theory, Hasenfratz, Laliena and Niedermayer \cite{HasenfratzEtAl1998} identified the index of the fixed point Dirac operator with the fixed point topological charge. For a smooth $\mathrm{SU}(N)$ gauge field on the four-dimensional torus and $0<m_0<2$, Adams \cite{Adams2001} showed that the index of the Overlap Dirac operator equals the continuum topological charge for sufficiently small lattice spacing.

For the standard flat torus of even dimension $n$, Yamashita \cite{Yamashita2021} and Kubota \cite{Kubota2022} gave formulas for the Fredholm index of a twisted spin Dirac operator in terms of the lattice Wilson--Dirac operator. Aoki, Fukaya, Furuta, Matsuo, Onogi and Yamaguchi \cite{AokiEtAl2026} compared the Hermitian Dirac operator on the torus with the Hermitian Wilson--Dirac operator on the lattice as the mass varies over $[-M,M]$, where $M>0$. They showed that for sufficiently small lattice spacing the two families define the same class in $K^1([-M,M],\{-M,M\})$. For $0<m<2$, Kubota \cite{Kubota2022} expressed the top-degree Bott element on the dual torus $\mathbb T^n$ as a difference of $K_0$-classes using the universal Hermitian Wilson--Dirac operator with mass $m$.

%%%%%%%%%%%%%%%%%%%%%%%%%%%%%%%%%%%%%%%

\subsection{Outline of the paper}

We begin with some preliminaries in \S\,\ref{sec:preliminaries}. In \S\,\ref{sec:roe-recursion} we construct the representatives on $\Z^n$ by induction on $n$ and prove \cref{thm:intro-roe-representatives}. In \S\,\ref{sec:localization} we join the representatives on consecutive dyadic lattices and prove \cref{thm:intro-localization-representatives}.

\subsection*{Acknowledgments}

I am grateful to my advisor, Professor Guoliang Yu, for proposing the topic, sharing numerous ideas, and providing feedback on this article. I thank Professor Qiaochu Ma for helpful suggestions on the writing of this paper. I also thank Professor Runjie Hu for useful comments.

%I take full responsibility for everything in this article.

\section{Preliminaries}\label{sec:preliminaries}

We recall the facts about Roe algebras and operator $K$-theory that we need to construct the representatives in \cref{thm:intro-roe-representatives,thm:intro-localization-representatives}.

\subsection{Roe algebras and propagation}

For the matrices in \eqref{eq:intro-loring-polynomial}--\eqref{eq:intro-even-recursion}, we need propagation estimates for sums, products and adjoints of operators. We begin with the definition of the Roe algebra \cite[\S\S\,4.1 and 5.1]{WillettYu2020}.

\begin{definition}\label{def:roe-algebra}
Let $X$ be a nonempty proper metric space. A \emph{geometric module over $X$} is a separable Hilbert space $H_X$ equipped with a non-degenerate representation of $C_0(X)$. We call $H_X$ \emph{ample} if no non-zero element of $C_0(X)$ acts by a compact operator.

For a Borel set $E\subseteq X$, we write $\chi_E$ for both its \emph{characteristic function} and the corresponding projection on $H_X$. Let $T\in\mathcal B(H_X)$. We say that $T$ is \emph{locally compact} if $\chi_KT$ and $T\chi_K$ are compact operators for every compact $K\subseteq X$.

The \emph{support} of $T$, denoted by $\operatorname{supp}(T)$, consists of all pairs $(y,x)\in X\times X$ such that $\chi_VT\chi_U\ne0$ for all open neighborhoods $U$ of $x$ and $V$ of $y$. We define the \emph{propagation} of $T$ by
\begin{equation}\label{eq:operator-propagation}
    \operatorname{prop}(T)\colonequals\sup\{d(y,x):(y,x)\in\operatorname{supp}(T)\}\in[0,\infty].
\end{equation}
We say that $T$ has \emph{finite propagation} if $\operatorname{prop}(T)<\infty$.

The \emph{Roe $*$-algebra} $\C[H_X]$ consists of all locally compact operators of finite propagation on $H_X$. Its norm closure in $\mathcal B(H_X)$ is the \emph{Roe algebra} $C^*(H_X)$.
\end{definition}

If $H_X$ is ample, we also write $C^*(X)$ for $C^*(H_X)$.

Let $S,T\in\mathcal B(H_X)$. By \cite[Corollary 4.1.14]{WillettYu2020}, we have
\begin{equation}\label{eq:prop-prop}
\begin{gathered}
    \operatorname{prop}(S+T)\leqslant\max\{\operatorname{prop}(S),\operatorname{prop}(T)\},\\
    \operatorname{prop}(T^*)=\operatorname{prop}(T),\\
    \operatorname{prop}(TS)\leqslant\operatorname{prop}(T)+\operatorname{prop}(S).
\end{gathered}
\end{equation}

We equip the direct sum $H_X^{\oplus\ell}$ of $\ell$ copies of $H_X$ with the diagonal action of $C_0(X)$. Let $T=(T_{ij})\in M_\ell(\mathcal B(H_X))$. For open sets $U,V\subseteq X$, we have $\chi_VT\chi_U=(\chi_VT_{ij}\chi_U)_{i,j}$.

Thus $\operatorname{supp}(T_{ij})\subseteq\operatorname{supp}(T)$ for all $i,j$. Conversely, suppose that $(y,x)$ is outside the support of every entry of $T$. By taking finite intersections, we can choose open neighborhoods $U$ of $x$ and $V$ of $y$ such that $\chi_VT_{ij}\chi_U=0$ for all $i,j$. Hence
\begin{equation}\label{eq:matrix-propagation}
    \operatorname{supp}(T)=\bigcup_{i,j}\operatorname{supp}(T_{ij}),\qquad
    \operatorname{prop}(T)=\max_{i,j}\operatorname{prop}(T_{ij}).
\end{equation}

On an ample module the identity is not locally compact. To work with the unitaries in \eqref{eq:intro-dyadic-coordinate-unitaries}, we use the \emph{unitization of the Roe algebra}.

Let $A$ be a $C^*$-algebra and let $A^+$ be its unitization. As in \cite[Definition 1.1.9]{WillettYu2020}, we adjoin a unit even when $A$ is unital. Let $\pi$ be the canonical quotient map
\begin{equation}\label{eq:unitization-quotient}
\begin{aligned}
    \pi\colon A^+&\longrightarrow\C,\\
    a+\lambda 1&\longmapsto\lambda.
\end{aligned}
\end{equation}

\begin{definition}\label{def:scalar-projections}
For $\ell\geqslant1$, let $\pi_\ell\colon M_\ell(A^+)\to M_\ell(\C)$ be the map given by applying $\pi$ entry by entry. We call $\pi_\ell(a)$ the \emph{scalar part} of $a\in M_\ell(A^+)$.

We identify each scalar matrix $(c_{ij})\in M_\ell(\C)$ with $(c_{ij}1_{A^+})\in M_\ell(A^+)$. Under this identification, $a-\pi_\ell(a)\in M_\ell(A)$.

For each integer $0\leqslant j\leqslant\ell$, let $p_j^{(\ell)}\colonequals\operatorname{diag}(I_j,0_{\ell-j})\in M_\ell(\C)$.
\end{definition}

%%%%%%%%%%%%%%%%%%%%%%%%%%%%%%%%%%

Let $a\in M_\ell(C^*(X)^+)$. Since $\pi_\ell(a)$ has propagation zero, we have
\begin{equation}\label{eq:unitization-propagation}
    \operatorname{prop}(a)=\operatorname{prop}\bigl(a-\pi_\ell(a)\bigr).
\end{equation}

%%%%%%%%%%%%%%%%%%%%%%%%%%%%%%%%%%%%%%%

\subsection{The integer lattice and the coordinate shifts}\label{subsec:coordinate-shifts}

We use the Euclidean metric on $\R^n$ and its restriction to $\Z^n$. The inclusion $i_n\colon\Z^n\hookrightarrow\R^n$ is isometric. By rounding each coordinate to the nearest integer, we see that every point of $\R^n$ is within $\sqrt n/2$ of $\Z^n$. Thus $i_n$ is a coarse equivalence by \cite[Definition 1.4.4]{NowakYu2023}.

By \cite[Theorem 5.1.15]{WillettYu2020}, we obtain an isomorphism
\begin{equation}\label{eq:lattice-inclusion-isomorphism}
    (i_n)_*\colon K_*(C^*(\Z^n)) \overset{\cong}{\longrightarrow} K_*(C^*(\R^n)).
\end{equation}

Recall that $H$ is a separable infinite-dimensional Hilbert space and $e_0$ is a rank-one projection on $H$. Let $H_{\Z^n}\colonequals\ell^2(\Z^n)\otimes H$, with $C_0(\Z^n)$ acting by multiplication on the first factor. This is an ample $\Z^n$-module.

Let $T\in\mathcal B(H_{\Z^n})$ and write $T=(T_{yx})_{y,x\in\Z^n}$, where $T_{yx}\in\mathcal B(H)$. Since $\Z^n$ is discrete, we have
\begin{equation}\label{eq:lattice-matrix-support}
    \operatorname{supp}(T)=\{(y,x):T_{yx}\ne0\},
    \qquad
    \operatorname{prop}(T)=\sup_{T_{yx}\ne0}\|y-x\|.
\end{equation}
If $T$ has finite propagation, then $T\in\C[H_{\Z^n}]$ if and only if each $T_{yx}$ is compact.

On the real line, let $D_1\colonequals-i\,d/dx$. For $h=2^{-k}$, $x\in h\Z$ and $f\in C_c^\infty(\R)$, we have by \cite[Example 6.6(3)]{Kowalski2009} and \eqref{eq:intro-dyadic-coordinate-unitaries}
\begin{equation}\label{eq:line-translation}
    (e^{ihD_1}f)(x)=f(x+h)=\bigl((S_1^{(k)})^{-1}(f|_{h\Z})\bigr)(x).
\end{equation}

Let $S_i\colonequals S_i^{(0)}$ for $1\leqslant i\leqslant n$. The operator $S_i^{-1}\otimes 1_H-1$ is not locally compact, since each diagonal entry is $-1_H$. For the unitary $u_i$ in \eqref{eq:intro-coordinate-unitaries}, we have
\begin{equation}\label{eq:coordinate-unitary}
    u_i=S_i^{-1}\otimes e_0+1\otimes(1-e_0).
\end{equation}
Since $S_i^{-1}\delta_x=\delta_{x-e_i}$, we have
\begin{equation}\label{eq:coordinate-unitary-entries}
    (u_i-1)_{yx}=
    \begin{cases}
        e_0 & \text{if } y=x-e_i,\\
        -e_0 & \text{if } y=x,\\
        0 & \text{otherwise}.
    \end{cases}
\end{equation}
Since $e_0$ has rank one, we obtain by \eqref{eq:lattice-matrix-support}
\begin{equation}\label{eq:coordinate-propagation}
    (u_i-1)\in\C[H_{\Z^n}],\qquad \operatorname{prop}(u_i)=\operatorname{prop}(u_i-1)=1.
\end{equation}
Thus $u_i\in C^*(\Z^n)^+$. Since $S_iS_j=S_jS_i$ and $e_0(1-e_0)=0$, we have
\begin{equation}\label{eq:coordinate-commutation}
    u_i u_j=S_i^{-1}S_j^{-1}\otimes e_0+1\otimes(1-e_0)=u_j u_i.
\end{equation}

To estimate the propagation of the entries of \eqref{eq:intro-loring-polynomial}, let $u$ be a unitary of finite propagation on $H_X$ and let $P(z)=\sum_{|m|\leqslant L}a_mz^m$ be a Laurent polynomial. For $m<0$ we have $u^m=(u^*)^{-m}$. By \eqref{eq:prop-prop}, we obtain $\operatorname{prop}(u^m)\leqslant |m|\operatorname{prop}(u)$ for every $m\in\Z$. Since scalar operators have propagation zero, we have
\begin{equation}\label{eq:polynomial-propagation}
\begin{aligned}
    \operatorname{prop}\bigl(P(u)-P(1)1\bigr)
    &=\operatorname{prop}\bigl(P(u)\bigr)\\
    &\leqslant\max_{|m|\leqslant L}\operatorname{prop}(u^m)
    \leqslant L\operatorname{prop}(u).
\end{aligned}
\end{equation}
By \eqref{eq:coordinate-unitary}, we have
\begin{equation}\label{eq:coordinate-laurent-difference}
    P(u_i)-P(1)1=\bigl(P(S_i^{-1})-P(1)1\bigr)\otimes e_0.
\end{equation}
Each matrix entry on the right is compact since it is a scalar multiple of $e_0$. By \eqref{eq:coordinate-propagation} and \eqref{eq:polynomial-propagation}, we obtain
\begin{equation}\label{eq:integer-lattice-laurent-propagation}
    P(u_i)-P(1)1\in\C[H_{\Z^n}],\qquad
    \operatorname{prop}\bigl(P(u_i)-P(1)1\bigr)\leqslant L.
\end{equation}

%%%%%%%%%%%%%%%%%%%%%%%%%%%%%%%%%%%%%%%

\subsection{Quasi-projections, quasi-unitaries, and functional calculus}\label{subsec:quasi-projections-functional-calculus}

We now recall how to represent $K_0$-classes by pairs of quasi-projections and $K_1$-classes by quasi-unitaries. We use the terminology of Yu \cite[\S\,4]{Yu1998}.

\begin{definition}\label{def:quasi-projection-unitary}
Let $A$ be a $C^*$-algebra. For $0<\delta<1/4$, a \emph{$\delta$-quasi-projection} in $A$ is an element $q\in A$ such that
\begin{equation}\label{eq:quasi-projection-inequality}
        q=q^*,\qquad \|q^2-q\|<\delta.
\end{equation}
For $0<\delta<1$, a \emph{$\delta$-quasi-unitary} in a unital $C^*$-algebra $B$ is an element $u\in B$ such that
\begin{equation}\label{eq:quasi-unitary-inequalities}
        \|u^*u-1\|<\delta,\qquad \|uu^*-1\|<\delta.
\end{equation}
\end{definition}

Let $q\in A$ be a $\delta$-quasi-projection. For $t\in\operatorname{spec}(q)$, we have $|t^2-t|\leqslant\|q^2-q\|<1/4$. Hence $1/2\notin\operatorname{spec}(q)$. Let $\chi\colonequals\chi_{[1/2,\infty)}$. Since $\chi$ is continuous on $\operatorname{spec}(q)$ and $\chi(0)=0$, the element $\chi(q)$ is a projection in $A$.

Let $q,q_0\in M_\ell(A^+)$ be quasi-projections with the same scalar part. By naturality of the continuous functional calculus, we have
\begin{equation}\label{eq:spectral-projection-minus-scalar}
    \pi_*\bigl([\chi(q)]-[\chi(q_0)]\bigr)=[\chi(\pi_\ell(q))]-[\chi(\pi_\ell(q_0))]=0.
\end{equation}
Thus by \cite[Definition 2.1.13]{WillettYu2020},
\begin{equation}\label{eq:pair-in-k-zero}
    [\chi(q)]-[\chi(q_0)]\in \ker\bigl(\pi_*\colon K_0(A^+)\longrightarrow K_0(\C)\bigr)=K_0(A).
\end{equation}

Let $b$ be an element of a unital $C^*$-algebra. By \cite[Theorem 1.2.1]{WillettYu2020},
\begin{equation}\label{eq:unit-distance-invertible}
    \|1-b\|<1\quad\Longrightarrow\quad b\text{ is invertible}.
\end{equation}

Let $p$ be a projection in a unital $C^*$-algebra $B$ and let $a=a^*\in B$ satisfy $\|a-p\|<1/2$. We show that
\begin{equation}\label{eq:segment-spectrum}
    t\longmapsto\chi\bigl((1-t)p+ta\bigr), \qquad 0\leqslant t\leqslant1,
\end{equation}
is a continuous path of projections from $p$ to $\chi(a)$.

Let $b\in C([0,1],B)$ be given by $b(t)=(1-t)p+ta$. We regard $p$ as a constant function. Since $2p-1$ is a self-adjoint unitary, we have
\begin{equation}\label{eq:segment-invertibility}
    \|(2p-1)(2b-1)-1\|=2\|b-p\|=2\|a-p\|<1.
\end{equation}
By \eqref{eq:unit-distance-invertible}, $(2p-1)(2b-1)$ is invertible. Hence $2b-1$ is invertible and $1/2\notin\operatorname{spec}(b)$. By continuous functional calculus, $\chi(b)$ is a projection in $C([0,1],B)$. Since evaluation at $t$ is a $*$-homomorphism, we have $\chi(b)(t)=\chi(b(t))$ for every $t\in[0,1]$.

Let $u$ be a $\delta$-quasi-unitary. By \eqref{eq:quasi-unitary-inequalities} and \eqref{eq:unit-distance-invertible}, both $u^*u$ and $uu^*$ are invertible. Since
\begin{equation}\label{eq:quasi-unitary-inverse}
    \bigl((u^*u)^{-1}u^*\bigr)u=1,\qquad u\bigl(u^*(uu^*)^{-1}\bigr)=1,
\end{equation}
$u$ is invertible. In particular, every $\delta$-quasi-unitary $u\in M_\ell(A^+)$ represents a class $[u]\in K_1(A)$ \cite[Definition 2.5.1]{WillettYu2020}.

%%%%%%%%%%%%%%%%%%%%%%%%%%%%%%%%%%%%%%%

\subsection{The Mayer--Vietoris boundary map}\label{subsec:halfspace-convention}

We show that the Mayer--Vietoris boundary maps for $\Z^n$ and $\R^n$ are isomorphisms and that they commute with the maps induced by the lattice inclusions.

\begin{definition}\label{def:lattice-halfspaces}
For $n\geqslant 1$, let
\begin{equation}\label{eq:lattice-halfspaces}
\begin{aligned}
    E_n^{\Z}&\colonequals\Z^{n-1}\times\Z_{\leqslant0},&
    F_n^{\Z}&\colonequals\Z^{n-1}\times\Z_{\geqslant0},\\
    Y_n^{\Z}&\colonequals E_n^{\Z}\cap F_n^{\Z}=\Z^{n-1}\times\{0\}.
\end{aligned}
\end{equation}
For $x=(x',x_n)\in\Z^n$, we have
\begin{equation}\label{eq:lattice-halfspace-distances}
    \max\{d(x,E_n^{\Z}),d(x,F_n^{\Z})\}=|x_n|=d(x,Y_n^{\Z}).
\end{equation}
Thus the decomposition $\Z^n=E_n^{\Z}\cup F_n^{\Z}$ is coarsely excisive. We identify $Y_n^{\Z}$ with $\Z^{n-1}$ by projection onto the first $n-1$ coordinates. For $i=0,1$, we write
\begin{equation}\label{eq:lattice-boundary-map}
    \partial_n^{\Z}\colon K_i(C^*(\Z^n))\longrightarrow K_{i-1}(C^*(\Z^{n-1}))
\end{equation}
for the Mayer--Vietoris boundary map associated to the ordered pair $(E_n^{\Z},F_n^{\Z})$.

For $\R^n$, let
\begin{equation}\label{eq:euclidean-half-spaces}
    E_n\colonequals\R^{n-1}\times(-\infty,0],\quad
    F_n\colonequals\R^{n-1}\times[0,\infty),\quad
    Y_n\colonequals E_n\cap F_n.
\end{equation}
The decomposition $\R^n=E_n\cup F_n$ is also coarsely excisive. As before, we identify $Y_n$ with $\R^{n-1}$ and write
\begin{equation}\label{eq:roe-boundary-map}
    \partial_n^R\colon K_i(C^*(\R^n))\longrightarrow K_{i-1}(C^*(\R^{n-1}))
\end{equation}
for the boundary map associated to $(E_n,F_n)$.
\end{definition}

%%%%%%%%%%%

\subsubsection{The Eilenberg swindle}

By exactness of the Mayer--Vietoris sequence \cite[Theorem 7.5.5]{WillettYu2020}, it suffices to show that the Roe algebra of each half-space has trivial $K$-theory.

Let $X\colonequals F_n^{\Z}$. Following Ewert and Meyer \cite{EwertMeyer2019}, let $V$ be the isometry on $H_X=\ell^2(X)\otimes H$ given by
\begin{equation}\label{eq:halfspace-step}
V(\delta_x\otimes\xi)=\delta_{x+e_n}\otimes\xi.
\end{equation}

Let $H_X^\infty\colonequals\bigoplus_{j=0}^\infty H_X$, with the diagonal action of $C_0(X)$. This is again an ample $X$-module. For $T\in\C[H_X]$, let
\begin{equation}\label{eq:halfspace-translates}
    \Phi(T)\colonequals\bigoplus_{j=0}^\infty V^jT(V^*)^j.
\end{equation}
For $x,y\in X$ and $j\geqslant0$, we have
\begin{equation}\label{eq:halfspace-matrix-entries}
    \bigl(V^jT(V^*)^j\bigr)_{yx}=
    \begin{cases}
        T_{y-je_n,x-je_n} & \text{if } j\leqslant\min\{x_n,y_n\},\\
        0 & \text{otherwise}.
    \end{cases}
\end{equation}
Thus each matrix entry of $\Phi(T)$ has only finitely many nonzero blocks, and each is compact. Since translation preserves distances and the first summand is $T$, we have $\operatorname{prop}(\Phi(T))=\operatorname{prop}(T)$. Hence $\Phi(T)\in\C[H_X^\infty]$.

Since $(V^*)^jV^j=1$ for every $j\geqslant0$ and $\|\Phi(T)\|=\|T\|$, $\Phi$ extends by continuity to a $*$-homomorphism $\Phi\colon C^*(H_X)\to C^*(H_X^\infty)$. Let $\iota$ be the $*$-homomorphism induced by the inclusion of $H_X$ into the first summand of $H_X^\infty$. Let $U$ be the isometry on $H_X^\infty$ given by $U(\xi_0,\xi_1,\ldots)=(0,V\xi_0,V\xi_1,\ldots)$. For $T\in C^*(H_X)$, we have
\begin{equation}\label{eq:halfspace-cancellation}
\Phi(T)=\underbrace{T\oplus0\oplus0\oplus\cdots}_{\iota(T)}+\underbrace{0\oplus VTV^*\oplus V^2T(V^*)^2\oplus\cdots}_{U\Phi(T)U^*}.
\end{equation}

The inclusion of $H_X$ into the first summand of $H_X^\infty$ covers the identity on $X$. Since $d(x,x+e_n)=1$, so does $U$. By \cite[Theorem 5.1.15]{WillettYu2020}, conjugation by $U$ induces the identity on $K_*(C^*(H_X^\infty))$, and $\iota_*$ is an isomorphism.

The two $*$-homomorphisms on the right of \eqref{eq:halfspace-cancellation} have orthogonal images. By \cite[Lemma 2.7.6]{WillettYu2020}, we obtain
\begin{equation}\label{eq:halfspace-cancellation-k}
    \Phi_*=\iota_*+\Phi_*,\qquad \iota_*=0.
\end{equation}
Hence $K_*(C^*(F_n^{\Z}))=0$.

By \cite[Proposition 7.5.2]{WillettYu2020} with $X=\R^{n-1}$, we also have $K_*(C^*(F_n))=0$. The map $(x',t)\mapsto(x',-t)$ restricts to isometries from $F_n^{\Z}$ onto $E_n^{\Z}$ and from $F_n$ onto $E_n$. Thus
\begin{equation}\label{eq:halfspace-vanishing}
    K_*(C^*(E_n^{\Z}))=K_*(C^*(F_n^{\Z}))=K_*(C^*(E_n))=K_*(C^*(F_n))=0.
\end{equation}
Hence the boundary maps in \eqref{eq:lattice-boundary-map} and \eqref{eq:roe-boundary-map} are isomorphisms in both degrees.

\subsubsection{Naturality for the inclusion of the lattice}\label{subsec:lattice-naturality}

Let $Y$ be a closed subset of a proper metric space $X$, and let $H_X$ be an ample $X$-module. An operator $T\in\mathcal B(H_X)$ is \emph{supported near $Y$} if there is $R>0$ such that
\begin{equation}\label{eq:relative-roe-algebra}
    \operatorname{supp}(T)\subseteq N_R(Y)\times N_R(Y),\qquad N_R(Y)\colonequals\{x\in X:d(x,Y)<R\}.
\end{equation}
The \emph{relative Roe algebra} $C_X^*(Y)$ is the norm closure of the operators in $\C[H_X]$ supported near $Y$. It is an ideal in $C^*(X)$ \cite{EwertMeyer2019}.

Let $X=E\cup F$ be one of the two coarsely excisive decompositions in \cref{def:lattice-halfspaces}, and let $Y=E\cap F$. By the proof of \cite[Theorem 7.5.5]{WillettYu2020}, we have
\begin{equation}\label{eq:relative-roe-ideals}
    C_X^*(E)+C_X^*(F)=C^*(X),\qquad C_X^*(E)\cap C_X^*(F)=C_X^*(Y).
\end{equation}

Recall the definition of $H_{\R^n}$ in \eqref{eq:intro-euclidean-module}. We let $C_0(\R^n)$ act by pointwise multiplication on the first factor. The union of the dyadic lattices is countable and dense in $\R^n$, and its intersection with $Y_n$ is dense in $Y_n$. Thus for either decomposition, $H_X$ is an ample $X$-module and $\chi_Y H_X$ is an ample $Y$-module.

As in the proof of \cite[Theorem 7.5.5]{WillettYu2020}, we identify $C^*(Y)$ with the full corner $\chi_Y C_X^*(Y)\chi_Y$. The inclusion of this corner into $C_X^*(Y)$ induces an isomorphism on $K$-theory. 

The inclusion $V_0\colon H_{\Z^n}\hookrightarrow H_{\R^n}$ is an isometry covering $i_n$. By \cite[Definition 5.1.14]{WillettYu2020}, the $*$-homomorphism $T\mapsto V_0TV_0^*$ induces $(i_n)_*$ in \eqref{eq:lattice-inclusion-isomorphism}. For $T\in C^*(\Z^n)$ and Borel sets $U,V\subseteq\R^n$, we have
\begin{equation}\label{eq:lattice-inclusion-compression}
    \chi_V V_0TV_0^*\chi_U=V_0\chi_{V\cap\Z^n}T\chi_{U\cap\Z^n}V_0^*.
\end{equation}
Since $\Z^n$ is closed and discrete in $\R^n$, we have $\operatorname{supp}(V_0TV_0^*)=(i_n\times i_n)(\operatorname{supp}(T))$. In particular, if $T$ is supported near $E_n^{\Z}$, then $V_0TV_0^*$ is supported near $E_n$. The same holds for $F_n^{\Z}$ and $F_n$. Taking norm closures, we obtain
\begin{equation}\label{eq:lattice-half-space-inclusions}
    V_0 C_{\Z^n}^*(E_n^{\Z})V_0^* \subseteq C_{\R^n}^*(E_n),\qquad  V_0 C_{\Z^n}^*(F_n^{\Z})V_0^* \subseteq C_{\R^n}^*(F_n).
\end{equation}
By \eqref{eq:lattice-inclusion-compression} with $U=V=Y_n$, we have $V_0C^*(Y_n^{\Z})V_0^*\subseteq C^*(Y_n)$. The restriction of $V_0$ to $\ell^2(Y_n^{\Z})\otimes H$ covers $i_{n-1}$, where $i_0$ is the identity on a point.

By \eqref{eq:lattice-half-space-inclusions} and naturality of the Mayer--Vietoris sequence \cite[Proposition 2.7.15]{WillettYu2020}, we obtain the commutative diagram
\begin{equation}\label{eq:lattice-euclidean-boundary-naturality}
    \begin{tikzcd}[column sep=large,row sep=large]
        K_i(C^*(\Z^n)) \arrow[r,"{(i_n)_*}"] \arrow[d,"{\partial_n^{\Z}}"'] &
        K_i(C^*(\R^n)) \arrow[d,"{\partial_n^R}"] \\
        K_{i-1}(C^*(\Z^{n-1})) \arrow[r,"{(i_{n-1})_*}"'] &
        K_{i-1}(C^*(\R^{n-1}))
    \end{tikzcd}.
\end{equation}

%%%%%%%%%%%%%%%%%%%%%%%%%%%%%%%%%%%%%%%

\section{Construction of the representatives on \texorpdfstring{$\Z^n$}{the integer lattice}}\label{sec:roe-recursion}

We construct the representatives in \cref{thm:intro-roe-representatives} by induction on the dimension. For $n\geqslant2$, we show that $\beta_n=-(\beta_{n-1}\times\beta_1)$, where $\times$ denotes the external product.

\subsection{The backward shift and the Loring element}

We first compute the image of $\beta_1$ under the Mayer--Vietoris boundary map in \eqref{eq:lattice-boundary-map}. We then use the Loring element to construct a representative of $\beta_2$.

\subsubsection{The backward shift on \texorpdfstring{$\Z$}{the integers}}
\label{subsec:one-dimensional-generator}

For the unitary $u_1$ in \eqref{eq:coordinate-unitary}, let
\begin{equation}\label{eq:beta-one}
    \beta_1\colonequals [u_1]\in K_1(C^*(\Z)).
\end{equation}

\begin{proposition}\label{prop:one-dimensional-boundary}
Let $p$ be the projection onto $\C\delta_0$ in $\ell^2(\Z)$. The class $\beta_1$ generates $K_1(C^*(\Z))$. With the negative half-line first, we have
\begin{equation}\label{eq:backward-shift-boundaries}
    \partial_1^{\Z}(\beta_1)=\partial_1^R\bigl((i_1)_*\beta_1\bigr)=-[p\otimes e_0].
\end{equation}
\end{proposition}

\begin{proof}
Let $I=C_{\Z}^*(E_1^{\Z})$ and $J=C_{\Z}^*(F_1^{\Z})$. By \eqref{eq:relative-roe-ideals},
\begin{equation}\label{eq:half-line-ideals}
    I+J=C^*(\Z),\qquad
I\cap J=C_{\Z}^*(\{0\})=\mathcal K(H_{\Z}).
\end{equation}
The operators in $\C[H_{\Z}]$ supported near $0$ are the finitely supported matrices over $\mathcal K(H)$. Their norm closure is $\mathcal K(H_{\Z})$. As in the proof of \cite[Proposition 2.7.15]{WillettYu2020}, we compute $\partial_1^{\Z}(\beta_1)$ using the index map for the extension
\begin{equation}\label{eq:ordered-half-line-extension}
    0\longrightarrow I\cap J\longrightarrow I\longrightarrow (I+J)/J\longrightarrow 0.
\end{equation}

Let $P\colonequals\chi_{\Z_{\leqslant0}}$ and $T\colonequals u_1P+(1-P)$. By \eqref{eq:coordinate-unitary-entries},
\begin{equation}\label{eq:negative-half-line-lift}
    T-1=(u_1-1)P\in I,\qquad u_1-T=(u_1-1)(1-P)\in J.
\end{equation}
Thus $T\in I^+$ lifts the image of $u_1$ in $((I+J)/J)^+$.

Since $S_1^{-1}$ maps $\ell^2(\Z_{\leqslant0})$ onto $\ell^2(\Z_{<0})$, we have by \eqref{eq:coordinate-unitary}
\begin{equation}\label{eq:negative-half-line-projection}
    (1-P)u_1P=0,\qquad u_1Pu_1^*=P-p\otimes e_0.
\end{equation}
Hence
\begin{equation}\label{eq:negative-compression-projections}
\begin{aligned}
    T^*T&=Pu_1^*u_1P+(1-P)=1,\\
    TT^*&=u_1Pu_1^*+(1-P)=1-p\otimes e_0.
\end{aligned}
\end{equation}

By \cite[Remark 2.8.2, (2.20)]{WillettYu2020}, we obtain
\begin{equation}\label{eq:negative-half-line-index}
\begin{aligned}
    \partial_1^{\Z}(\beta_1)&=[TT^*]-[1]\\
    &=[1-p\otimes e_0]-[1]\\
    &=-[p\otimes e_0].
\end{aligned}
\end{equation}

By \cite[Example 2.7.3]{WillettYu2020}, we have
\begin{equation}\label{eq:rank-one-boundary}
\begin{aligned}
    K_0(\mathcal K(H_{\Z})) &\overset{\cong}{\longrightarrow}\Z,\\
    -[p\otimes e_0] &\longmapsto -\operatorname{rank}(p\otimes e_0)=-1.
\end{aligned}
\end{equation}
Since $\partial_1^{\Z}$ is an isomorphism by \S\,\ref{subsec:halfspace-convention}, $\beta_1$ generates $K_1(C^*(\Z))$. Finally, $i_0$ is the identity on a point. By \eqref{eq:lattice-euclidean-boundary-naturality}, we obtain the first equality in \eqref{eq:backward-shift-boundaries}.
\end{proof}

%%%%%%%%%%%%%%%%%%%%%%%%%%%%%%%%%%%%%%%

\subsubsection{The boundary of an external product}

\begin{remark}\label{conv:products}
Let $X=\Z^r$ and $Y=\Z^s$, where $\Z^0$ is a point. We identify $H_X\otimes H_Y$ with $H_{X\times Y}$ using a unitary $U\colon H\otimes H\to H$ such that $U(e_0\otimes e_0)U^*=e_0$.

Consider the composition
\begin{equation}\label{eq:roe-tensor-product-homomorphism}
    \begin{tikzcd}[column sep=5em]
        C^*(X)\otimes_{\max} C^*(Y)
        \arrow[r,two heads,"\text{quotient}","{\text{\cite[(1.15)]{WillettYu2020}}}"']
        & C^*(X)\otimes_{\min} C^*(Y)
        \arrow[r,hook,"\text{inclusion}","{\text{\cite[(3.1)]{EngelWulffZeidler2021}}}"']
        & C^*(X\times Y)
    \end{tikzcd}.
\end{equation}

Following \cite[Remark 3.2]{EngelWulffZeidler2021}, we compose the external tensor product in $K$-theory with the map induced by \eqref{eq:roe-tensor-product-homomorphism} to define the external product
\begin{equation}\label{eq:roe-external-product}
    \times\colon K_i(C^*(X))\otimes K_j(C^*(Y))\longrightarrow K_{i+j}(C^*(X\times Y)).
\end{equation}
Since each such identification covers the identity on $X\times Y$, the external product is independent of $U$ by \cite[Lemma 5.1.12]{WillettYu2020}.\footnote{See the authors' \href{https://math.hawaii.edu/\%7Erufus/Errata.pdf}{errata} of December 8, 2025, items 21 and 34.}

We identify $K_*(C^*(Y\times X))$ with $K_*(C^*(X\times Y))$ by the isomorphism induced by $(b,a)\mapsto(a,b)$. By graded commutativity, we have
\begin{equation}\label{eq:external-product-graded-commutativity}
    y\times x=(-1)^{ij}x\times y
    \qquad\text{for all }x\in K_i(C^*(X)),
    \quad y\in K_j(C^*(Y)).
\end{equation}

For $Y=\Z^0$, we identify $X\times Y$ with $X$ and use $H_{\Z}$ as an ample module over the point. By \cite[Lemma 5.1.8]{WillettYu2020}, $C^*(Y)=\mathcal K(H_{\Z})$.

Let $\xi$ be a unit vector in $\C\delta_0\otimes e_0H$ and let $V\colon H_X\to H_X\otimes H_{\Z}$ be the isometry given by $V\eta=\eta\otimes\xi$. By \cite[\S\,2]{Willett2020}, the map $x\mapsto x\times[p\otimes e_0]$ is induced by the $*$-homomorphism $T\mapsto T\otimes(p\otimes e_0)=VTV^*$. Since $V$ covers the identity on $X$, we have by \cite[Lemma 5.1.12 and Remark 5.1.13]{WillettYu2020}
\begin{equation}\label{eq:external-product-rank-one-class}
    x\times[p\otimes e_0]=x \qquad\text{for all }x\in K_*(C^*(X)).
\end{equation}
\end{remark}

\begin{lemma}[Boundary of an external product]\label{lem:product-boundary-sign}
Let $n\geqslant2$ and $x\in K_i(C^*(\Z^{n-1}))$, where $i=0,1$. For the boundary maps in \eqref{eq:lattice-boundary-map}, we have
\begin{equation}\label{eq:boundary-product-rule}
        \partial_n^{\Z}(x\times\beta_1)=(-1)^i x\times\partial_1^{\Z}(\beta_1),
\end{equation}
with $\partial_1^{\Z}(\beta_1)=-[p\otimes e_0]$.
\end{lemma}

\begin{proof}
Let $\bar\beta_1$ be the image of $\beta_1$ in $K_1((I+J)/J)$, where $I$ and $J$ are as in \eqref{eq:half-line-ideals}. We tensor \eqref{eq:ordered-half-line-extension} on the left by $C^*(\Z^{n-1})$ using the maximal tensor product. Let $\partial$ be the boundary map for this short exact sequence. We write $\boxtimes$ for the external tensor product in $K$-theory. By \cite[Remark 3.2]{EngelWulffZeidler2021} and the proof of \cref{prop:one-dimensional-boundary},
\begin{equation}\label{eq:tensor-half-line-boundary}
\begin{aligned}
    \partial(x\boxtimes\bar\beta_1)&=(-1)^i x\boxtimes\partial_1^{\Z}(\beta_1)\\
    &=(-1)^{i+1}x\boxtimes[p\otimes e_0].
\end{aligned}
\end{equation}

Let $T\in\C[H_{\Z^{n-1}}]$ and $S\in\C[H_{\Z}]$. If $S$ is supported near $E_1^{\Z}$, then $T\otimes S$ is supported near $E_n^{\Z}$. The same holds for $F_1^{\Z}$ and $F_n^{\Z}$. Taking norm closures, we obtain the restrictions of \eqref{eq:roe-tensor-product-homomorphism}
\begin{equation}\label{eq:products-half-space-ideals}
\begin{aligned}
    C^*(\Z^{n-1})\otimes_{\max} I&\longrightarrow C^*_{\Z^n}(E_n^{\Z}),\\
    C^*(\Z^{n-1})\otimes_{\max} J&\longrightarrow C^*_{\Z^n}(F_n^{\Z}).
\end{aligned}
\end{equation}

By \eqref{eq:products-half-space-ideals}, we obtain the following commutative diagram of short exact sequences
\begin{equation}\label{eq:product-boundary-diagram}
\begin{tikzcd}[font=\small, column sep=0.85em, row sep=2em]
0 \arrow[r] & C^*(\Z^{n-1})\otimes_{\max}(I\cap J) \arrow[r] \arrow[d] & C^*(\Z^{n-1})\otimes_{\max}I \arrow[r] \arrow[d] & C^*(\Z^{n-1})\otimes_{\max}\bigl((I+J)/J\bigr) \arrow[r] \arrow[d] & 0 \\
0 \arrow[r] & C^*_{\Z^n}(Y_n^{\Z}) \arrow[r] & C^*_{\Z^n}(E_n^{\Z}) \arrow[r] & C^*(\Z^n)/C^*_{\Z^n}(F_n^{\Z}) \arrow[r] & 0
\end{tikzcd}.
\end{equation}
By naturality of the external tensor product, $x\boxtimes\bar\beta_1$ and $x\times\beta_1$ have the same image in $K_{i+1}(C^*(\Z^n)/C^*_{\Z^n}(F_n^{\Z}))$.

Since $T\otimes(p\otimes e_0)$ belongs to the full corner over $Y_n^{\Z}$ in \S\,\ref{subsec:lattice-naturality}, $x\boxtimes[p\otimes e_0]$ maps to $x\times[p\otimes e_0]$ by \cref{conv:products}. By naturality of the six-term exact sequence \cite[Theorem 2.6.5]{WillettYu2020}, we obtain \eqref{eq:boundary-product-rule} from \eqref{eq:tensor-half-line-boundary}.
\end{proof}

%%%%%%%%%%%%%%%%%%%%%%%%%%%%%%%%%%%%%%%

\subsubsection{The Loring element}\label{subsec:loring-element}

To represent $-(\beta_1\times\beta_1)$, we first compute the class of the Loring element in $K_0(C(S^1\times S^1))$.

\begin{definition}\label{def:loring-element}
Let $\theta\colon S^1\to[0,\pi/2]$ be a smooth function equal to $0$ near $1$ and to $\pi/2$ near $-1$. Following \cite[\S\,2, (1)--(4)]{Loring1988}, for $z=e^{2\pi it}$ with $0\leqslant t\leqslant1$, let $f(z)\colonequals\cos^2\theta(z)$ and
\begin{equation}\label{eq:loring-function-gh}
    \bigl(g(z),h(z)\bigr)\colonequals
    \begin{cases}
\bigl(\cos\theta(z)\sin\theta(z),0\bigr), & 0\leqslant t\leqslant 1/2,\\
\bigl(0,\cos\theta(z)\sin\theta(z)\bigr), & 1/2\leqslant t\leqslant1.
    \end{cases}
\end{equation}
Since $g$ and $h$ vanish near $1$ and $-1$, both are smooth on $S^1$. We have
\begin{equation}\label{eq:loring-functions}
    f^2+g^2+h^2=f,\qquad
    gh=0,\qquad
    f(1)=1,\qquad
    g(1)=h(1)=0.
\end{equation}

For unitaries $u,v$ in a unital $C^*$-algebra $B$, the \emph{Loring element} \cite[\S\,3, (2)]{Willett2020} is
\begin{equation}\label{eq:loring-element-matrix}
    e(u,v)\colonequals
    \begin{pmatrix}
        f(u) & g(u)+h(u)v\\
        v^*h(u)+g(u) & 1-f(u)
    \end{pmatrix}
    \in M_2(B).
\end{equation}
\end{definition}
The matrix $e(u,v)$ is self-adjoint. If $u$ and $v$ commute, then $e(u,v)$ is a projection by \eqref{eq:loring-functions}.

\begin{lemma}\label{lem:loring-sign}
For $j=1,2$, let $z_j$ be the coordinate function on the $j$th copy of $S^1$. We also write $z_j$ for its pullback to $S^1\times S^1$. In $K_0(C(S^1\times S^1))$ we have
\begin{equation}\label{eq:loring-sign-convention}
        [e(z_1,z_2)]-[p_1^{(2)}]
        =
        -\bigl([z_1]\times[z_2]\bigr).
\end{equation}
\end{lemma}

\begin{proof}
Write $z_1=e^{2\pi it}$ for $0\leqslant t\leqslant1$. We identify $C_0((0,1))$ with the ideal of functions in $C(S^1)$ that vanish at $1$. Consider the extension
\begin{equation}\label{eq:loring-evaluation-at-one}
    0\longrightarrow C_0((0,1))\longrightarrow C_0((0,1])\xrightarrow{\operatorname{ev}_1}\C\longrightarrow0,
\end{equation}
where $\operatorname{ev}_1$ denotes evaluation at $1$. We use $\operatorname{Ind}$ for both boundary maps in $K$-theory. We lift $1\in\C$ to the function $t\mapsto t$. By \cite[Definition 2.8.4]{WillettYu2020}, we have
\begin{equation}\label{eq:loring-cone-exponential}
    \operatorname{Ind}[1]=[t\mapsto e^{-2\pi it}]\in K_1(C_0((0,1))).
\end{equation}
Under the inclusion $C_0((0,1))\hookrightarrow C(S^1)$, this class maps to $[z_1^*]=-[z_1]$. We tensor \eqref{eq:loring-evaluation-at-one} on the right by $C(S^1)$. Let $\partial$ be the composition
\begin{equation}\label{eq:loring-suspension-map}
    K_1(C(S^1))\xrightarrow{\operatorname{Ind}}
    K_0\bigl(C_0((0,1)\times S^1)\bigr)
    \longrightarrow K_0(C(S^1\times S^1)),
\end{equation}
where the second map is induced by the inclusion of the ideal of functions vanishing on $\{1\}\times S^1$. Since $[z_2]=[1]\times[z_2]$, we have by \cite[Remark 3.2]{EngelWulffZeidler2021} and \eqref{eq:loring-cone-exponential}
\begin{equation}\label{eq:loring-suspension-product}
    \partial([z_2])=[z_1^*]\times[z_2]=-\bigl([z_1]\times[z_2]\bigr).
\end{equation}

We also compute $\partial([z_2])$ using a unitary lift. Let
\begin{equation}\label{eq:loring-lift-endpoints}
V(0)\colonequals\begin{pmatrix}0&-1\\1&0\end{pmatrix},\qquad
V(1)\colonequals\begin{pmatrix}0&-z_2^*\\z_2&0\end{pmatrix}.
\end{equation}
For $0<t<1$, let
\begin{equation}\label{eq:loring-unitary-path}
    V(t)\colonequals
    \begin{cases}
        \cos\theta(z_1)V(0)-\sin\theta(z_1)I_2, & 0<t\leqslant 1/2,\\
        \cos\theta(z_1)V(1)-\sin\theta(z_1)I_2, & 1/2\leqslant t<1.
    \end{cases}
\end{equation}
By \eqref{eq:loring-lift-endpoints}, $V(0)$ and $V(1)$ are skew-adjoint unitaries. Thus $V(t)$ is unitary for every $t\in[0,1]$. In both cases of \eqref{eq:loring-unitary-path}, we have $V(1/2)=-I_2$. Since $\theta$ vanishes near $1$, $V$ is constant near each endpoint. As $V(0)\in M_2(\C)$, $V$ is a unitary lift of $V(1)$ in $M_2(C_0((0,1]\times S^1)^+)$.

By \eqref{eq:loring-function-gh} and \eqref{eq:loring-element-matrix},
\begin{equation}\label{eq:loring-projection-path}
    \begin{aligned}
        V(t)p_1^{(2)}V(t)^*
        &=\begin{pmatrix}
            1-f(z_1)&-g(z_1)-h(z_1)z_2^*\\
            -g(z_1)-h(z_1)z_2&f(z_1)
          \end{pmatrix}\\
        &=V(0)e(z_1,z_2)V(0)^*.
    \end{aligned}
\end{equation}
For $t=0,1$, we have $V(t)p_1^{(2)}V(t)^*=I_2-p_1^{(2)}$. We apply \cite[Definition 2.4.3 and Remark 2.4.5]{WillettYu2020} and conjugate both projections by $V(0)^*$. By \eqref{eq:loring-projection-path},
\begin{equation}\label{eq:loring-index-boundary}
    \begin{aligned}
        \partial([z_2])
        &=[Vp_1^{(2)}V^*]-[I_2-p_1^{(2)}]\\
        &=[e(z_1,z_2)]-[p_1^{(2)}].
    \end{aligned}
\end{equation}
Comparing \eqref{eq:loring-suspension-product} and \eqref{eq:loring-index-boundary}, we obtain \eqref{eq:loring-sign-convention}.
\end{proof}

We choose the Laurent polynomials $f_L,g_L,h_L$ in \eqref{eq:intro-loring-polynomial} so that
\begin{equation}\label{eq:loring-poly-normalization}
    f_L(1)=1,\qquad g_L(1)=h_L(1)=0.
\end{equation}
Let $a$ be one of $f,g,h$. By the Stone--Weierstrass theorem, we can choose Laurent polynomials $P_L$ of degree at most $L$, real-valued on $S^1$, such that $\|P_L-a\|_\infty\to0$ as $L\to\infty$.

Let $a_L\colonequals P_L-P_L(1)+a(1)$. Then $a_L(1)=a(1)$ and
\begin{equation}\label{eq:laurent-value-at-one}
    \|a_L-a\|_\infty \leqslant\|P_L-a\|_\infty+|P_L(1)-a(1)| \leqslant 2\|P_L-a\|_\infty.
\end{equation}

%%%%%%%%%%%%%%%%%%%%%%%%%%%%%%%%%%%%%%%

\subsubsection{The class in dimension two}\label{subsec:two-dimensional-class}

Let $u_1,u_2$ be the coordinate unitaries on $H_{\Z^2}$ in \eqref{eq:coordinate-unitary}. For each $L$, let
\begin{equation}\label{eq:dimension-two-quasi-projection-pair}
        q_{2,L} \colonequals e_L(u_1,u_2)\in M_2(C^*(\Z^2)^+),
\end{equation}
where $e_L$ is as in \eqref{eq:intro-loring-polynomial}.

\begin{lemma}\label{lem:two-dimensional-basic-properties}
For every $L$, the matrix $q_{2,L}$ is self-adjoint with $\pi_2(q_{2,L})=p_1^{(2)}$. We have $q_{2,L}-p_1^{(2)}\in M_2(\C[H_{\Z^2}])$ and $\operatorname{prop}(q_{2,L}-p_1^{(2)})\leqslant L+1$. Moreover, $\|q_{2,L}^2-q_{2,L}\|\rightarrow 0$ as $L\rightarrow\infty$.
\end{lemma}

\begin{proof}
Since $f_L,g_L,h_L$ are real-valued on $S^1$, $q_{2,L}$ is self-adjoint. By \eqref{eq:loring-poly-normalization} and \eqref{eq:integer-lattice-laurent-propagation}, the operators $f_L(u_1)-1$, $g_L(u_1)$ and $h_L(u_1)$ belong to $\C[H_{\Z^2}]$ and have propagation at most $L$.

By \eqref{eq:coordinate-propagation}, $(u_2-1)\in\C[H_{\Z^2}]$ and $\operatorname{prop}(u_2-1)=1$. Thus
\begin{equation}\label{eq:loring-lattice-off-diagonal}
    h_L(u_1)u_2=h_L(u_1)+h_L(u_1)(u_2-1)\in\C[H_{\Z^2}].
\end{equation}
It follows that $q_{2,L}-p_1^{(2)}\in M_2(\C[H_{\Z^2}])$. In particular, $\pi_2(q_{2,L})=p_1^{(2)}$. By \eqref{eq:prop-prop} and \eqref{eq:matrix-propagation}, we have $\operatorname{prop}(q_{2,L}-p_1^{(2)})\leqslant L+1$.

Let $u,w$ be unitaries in a unital $C^*$-algebra $B$. For $b\in B$, we have
\begin{equation}\label{eq:off-diagonal-matrix-norm}
    \left\|\begin{pmatrix}0&b\\b^*&0\end{pmatrix}\right\|^2
    =\left\|\begin{pmatrix}bb^*&0\\0&b^*b\end{pmatrix}\right\|
    =\|b\|^2.
\end{equation}
By the triangle inequality and functional calculus, we obtain
\begin{equation}\label{eq:loring-approximation-norm}
\begin{aligned}
    \|e_L(u,w)-e(u,w)\|
    &\leqslant \|(f_L-f)(u)\|
       +\|(g_L-g)(u)+(h_L-h)(u)w\|\\
    &\leqslant \|f_L-f\|_\infty+\|g_L-g\|_\infty+\|h_L-h\|_\infty.
\end{aligned}
\end{equation}
By uniform convergence, $q_{2,L}\to e(u_1,u_2)$ in norm. Since $u_1$ and $u_2$ commute by \eqref{eq:coordinate-commutation}, $e(u_1,u_2)$ is a projection. Hence $\|q_{2,L}^2-q_{2,L}\|\to0$ as $L\to\infty$.
\end{proof}

By \cref{lem:two-dimensional-basic-properties}, we have $\|q_{2,L}^2-q_{2,L}\|<1/4$ for all sufficiently large $L$. To compare $\chi(q_{2,L})$ with $e(u_1,u_2)$, we also require
\begin{equation}\label{eq:dimension-two-approximation-threshold}
    \|f_L-f\|_\infty+\|g_L-g\|_\infty+\|h_L-h\|_\infty<1/4.
\end{equation}
Since $q_{2,L}$ has scalar part $p_1^{(2)}$, we may define
\begin{equation}\label{eq:beta-two}
    \beta_2\colonequals[\chi(q_{2,L})]-[p_1^{(2)}]
    \in K_0(C^*(\Z^2)).
\end{equation}

For $m\geqslant1$, let $\mathbb T^m\colonequals(S^1)^m$. To compute $\beta_2$ and carry out the induction, we use the $*$-homomorphism
\begin{equation}\label{eq:torus-lattice-map}
\begin{aligned}
    \Phi_m\colon C(\mathbb T^m)&\longrightarrow C^*(\Z^m),\\
    F&\longmapsto F(S_1^{-1},\ldots,S_m^{-1})\otimes e_0.
\end{aligned}
\end{equation}
For a Laurent polynomial $F$, $\Phi_m(F)$ has finite propagation and compact matrix entries. Thus $\Phi_m(F)\in C^*(\Z^m)$ for all $F\in C(\mathbb T^m)$ by uniform approximation.

For $F\in M_\ell(C(\mathbb T^m))$, we apply $\Phi_m$ entry by entry. By \eqref{eq:coordinate-unitary},
\begin{equation}\label{eq:torus-matrix-evaluation}
    F(u_1,\ldots,u_m)
    =\Phi_m(F)+F(1,\ldots,1)\bigl(I_\ell-\Phi_m(I_\ell)\bigr).
\end{equation}

Under the Fourier transform $\delta_x\mapsto z_1^{x_1}\cdots z_m^{x_m}$, $F(S_1^{-1},\ldots,S_m^{-1})$ is multiplication by $F(z_1^{-1},\ldots,z_m^{-1})$ on $L^2(\mathbb T^m,\C^\ell)$. Since the two terms in \eqref{eq:torus-matrix-evaluation} act on orthogonal summands, we have
\begin{equation}\label{eq:torus-matrix-norm}
    \|F(u_1,\ldots,u_m)\|
    =\max\{\|\Phi_m(F)\|,\|F(1,\ldots,1)\|\}
    =\|F\|_\infty.
\end{equation}

Let $P,P_0\in M_\ell(C(\mathbb T^m))$ be projections with $P(1,\ldots,1)=P_0(1,\ldots,1)$. The second term in \eqref{eq:torus-matrix-evaluation} is the same for $P$ and $P_0$, so its class cancels in $K_0(C^*(\Z^m)^+)$.

For a unitary $v\in M_\ell(C(\mathbb T^m))$ with $v(1,\ldots,1)=I_\ell$, we have $v(u_1,\ldots,u_m)=I_\ell+\Phi_m(v-I_\ell)$. Thus
\begin{equation}\label{eq:torus-classes}
\begin{aligned}
    (\Phi_m)_*([P]-[P_0])
    &=[P(u_1,\ldots,u_m)]-[P_0(u_1,\ldots,u_m)],\\
    (\Phi_m)_*[v]
    &=[v(u_1,\ldots,u_m)].
\end{aligned}
\end{equation}
In particular, $(\Phi_1)_*[z]=[u_1]=\beta_1$.

By \cref{conv:products}, $U(e_0\otimes e_0)U^*=e_0$. Thus for $F\in C(\mathbb T^r)$ and $G\in C(\mathbb T^s)$ we have
\begin{equation}\label{eq:torus-product-functions}
    \Phi_r(F)\otimes\Phi_s(G)
    \overset{\eqref{eq:roe-tensor-product-homomorphism}}{\longmapsto}
    \Phi_{r+s}(F\otimes G).
\end{equation}
By functoriality of the external product, we obtain the commutative diagram
\begin{equation}\label{eq:torus-product-square}
    \begin{tikzcd}[column sep=large,row sep=large]
        K_i(C(\mathbb T^r))\otimes K_j(C(\mathbb T^s))
        \arrow[r,"\times"] \arrow[d,"{(\Phi_r)_*\otimes(\Phi_s)_*}"'] &
        K_{i+j}(C(\mathbb T^{r+s})) \arrow[d,"{(\Phi_{r+s})_*}"] \\
        K_i(C^*(\Z^r))\otimes K_j(C^*(\Z^s)) \arrow[r,"\times"'] &
        K_{i+j}(C^*(\Z^{r+s}))
    \end{tikzcd}.
\end{equation}

\begin{proposition}\label{prop:beta-two-product-boundary}
For $\beta_2$ in \eqref{eq:beta-two}, we have $\beta_2=-(\beta_1\times\beta_1)$.
\end{proposition}

\begin{proof}
We apply $(\Phi_2)_*$ to \eqref{eq:loring-sign-convention}. Since $e(1,1)=p_1^{(2)}$, we obtain by \eqref{eq:torus-classes} and \eqref{eq:torus-product-square} with $r=s=1$
\begin{equation}\label{eq:dimension-two-loring-external-product}
        [e(u_1,u_2)]-[p_1^{(2)}]
        =
        -\bigl(\beta_1\times\beta_1\bigr).
\end{equation}
By \eqref{eq:loring-approximation-norm} and \eqref{eq:dimension-two-approximation-threshold}, we have
\begin{equation}\label{eq:two-shifts-projection-homotopy}
    \|q_{2,L}-e(u_1,u_2)\|<1/4.
\end{equation}
By \eqref{eq:segment-spectrum}, there is a continuous path of projections from $e(u_1,u_2)$ to $\chi(q_{2,L})$. Each projection has scalar part $p_1^{(2)}$. The endpoints represent the same $K_0$-class by \cite[Proposition 2.2.9]{WillettYu2020}. We obtain the formula for $\beta_2$ from \eqref{eq:beta-two} and \eqref{eq:dimension-two-loring-external-product}.
\end{proof}

%%%%%%%%%%%%%%%%%%%%%%%%%%%%%%%%%%%%%%%

\subsection{Induction and analytic estimates}\label{subsec:induction-data-analytic-control}

We first set up notation for the representatives of $\beta_m$. For the inductive step in even dimensions, we need an estimate for $\|e_L(u,v)^2-e_L(u,v)\|$ when $v$ is a quasi-unitary.

\subsubsection{Representatives in even and odd dimensions}

Let $L\geqslant1$ be an integer.

For $m=2$, let $(q,q_0)\colonequals(q_{2,L},p_1^{(2)})$. For even $m\geqslant4$, let $(q,q_0)$ be the ordered pair in \eqref{eq:intro-even-recursion}. Let $\ell=2j$ be the size of $q$ and $q_0$. Since $f_L,g_L,h_L$ are real-valued on $S^1$, $q$ and $q_0$ are self-adjoint by \eqref{eq:intro-loring-polynomial}. By \eqref{eq:loring-poly-normalization}, we have $\pi_\ell(q)=\pi_\ell(q_0)=p_j^{(\ell)}$.

If $\max\{\|q^2-q\|,\|q_0^2-q_0\|\}<1/4$, we write
\begin{equation}\label{eq:even-induction-data}
    \beta_m\colonequals[\chi(q)]-[\chi(q_0)]\in K_0(C^*(\Z^m)).
\end{equation}

Let $u_{\beta_1,L}\colonequals u_1$. For odd $m\geqslant3$, let $u_{\beta_m,L}$ be the $\ell\times\ell$ matrix in \eqref{eq:odd-recursion}. Since $\pi(u_m)=1$, both factors in \eqref{eq:odd-recursion} have scalar part $I_\ell$.

If $u_{\beta_m,L}$ is a $\delta$-quasi-unitary for some $0<\delta<1$, we write
\begin{equation}\label{eq:odd-induction-data}
   \beta_m\colonequals[u_{\beta_m,L}]\in K_1(C^*(\Z^m)).
\end{equation}

Let $P$ be a matrix Laurent polynomial in $m$ variables. Let $a$ and $\widetilde a$ be the matrices obtained by evaluating $P$ at the first $m$ coordinate unitaries on $\Z^m$ and $\Z^{m+1}$, respectively. By \eqref{eq:coordinate-commutation}, the entries of $\widetilde a$ commute with $u_{m+1}$ and $u_{m+1}^*$.

For $1\leqslant i\leqslant m$, we have $S_i\delta_{(x,k)}=\delta_{(x+e_i,k)}$. Thus
\begin{equation}\label{eq:induction-matrix-entries}
    \widetilde a_{(y,k'),(x,k)}
    =
    \begin{cases}
        a_{yx}, & k=k',\\
        0, & k\neq k',
    \end{cases}
\end{equation}
for all $x,y\in\Z^m$ and $k,k'\in\Z$. Hence $\widetilde a$ is the direct sum of copies of $a$, one for each $k\in\Z$. In particular, $\|\widetilde a\|=\|a\|$. By \eqref{eq:lattice-matrix-support}, we have $\operatorname{prop}(\widetilde a)=\operatorname{prop}(a)$.

%%%%%%%%%%%%%%%%%%%%%%%%%%%%%%%%%%%%%%%

\subsubsection{An estimate for \texorpdfstring{$e_L(u,v)$}{eL(u,v)}}

For even $m\geqslant4$, we apply the following lemma with $u=u_m$ and $v=u_{\beta_{m-1},L}$ as in \eqref{eq:intro-even-recursion}.

\begin{lemma}\label{lem:quantitative-loring-estimate}
Let $u$ and $v$ belong to the same unital $C^*$-algebra, with $u$ unitary. Assume that $u$ commutes with both $v$ and $v^*$. Let $\delta\geqslant 0$, and suppose that $\|v^*v-I\|\leqslant\delta$ and $\|vv^*-I\|\leqslant\delta$. Then $e_L(u,v)$ is self-adjoint and
\begin{equation}\label{eq:quantitative-loring-estimate}
        \|e_L(u,v)^2-e_L(u,v)\|
        \leqslant
        \|f_L^2+g_L^2+h_L^2-f_L\|_\infty
        +\|h_L\|_\infty^2\delta
        +2\sqrt{1+\delta}\,\|g_Lh_L\|_\infty.
\end{equation}
\end{lemma}

\begin{proof}
For the sake of simplicity, we write $f=f_L(u)$, $g=g_L(u)$ and $h=h_L(u)$. These elements are self-adjoint since $f_L,g_L,h_L$ are real-valued on $S^1$. They commute with one another and with $v$ and $v^*$. In particular, $e_L(u,v)$ is self-adjoint.

We square $e_L(u,v)$ (see \eqref{eq:intro-loring-polynomial}). The $(1,2)$-entry of $e_L(u,v)^2-e_L(u,v)$ is
\begin{equation}\label{eq:loring-square-off-diagonal}
    f(g+hv)+(g+hv)(I-f)-(g+hv)
    =f(g+hv)-(g+hv)f=0.
\end{equation}
The $(2,1)$-entry is its adjoint. For the diagonal entries $a$ and $b$ we obtain
\begin{equation}\label{eq:loring-square-diagonal-entries}
    \begin{aligned}
        a&\colonequals f^2+(g+hv)(v^*h+g)-f\\
         &=f^2+g^2-f+hvv^*h+gh(v+v^*)\\
         &=f^2+g^2+h^2-f+h(vv^*-I)h+gh(v+v^*),\\
        b&\colonequals (v^*h+g)(g+hv)+(I-f)^2-(I-f)\\
         &=f^2+g^2-f+hv^*vh+gh(v+v^*)\\
         &=f^2+g^2+h^2-f+h(v^*v-I)h+gh(v+v^*).
    \end{aligned}
\end{equation}
Thus $\|e_L(u,v)^2-e_L(u,v)\|=\max\{\|a\|,\|b\|\}$.

We have $\|v\|^2=\|v^*v\|\leqslant1+\delta$. By functional calculus,
\begin{equation}\label{eq:loring-functional-calculus-bound}
    \begin{aligned}
        \|f^2+g^2+h^2-f\| &\leqslant \|f_L^2+g_L^2+h_L^2-f_L\|_\infty,\\
        \|h(vv^*-I)h\|,\ \|h(v^*v-I)h\| &\leqslant \|h\|^2\delta\leqslant \|h_L\|_\infty^2\delta,\\
        \|gh(v+v^*)\| &\leqslant 2\|gh\|\,\|v\| \leqslant 2\sqrt{1+\delta}\,\|g_Lh_L\|_\infty.
    \end{aligned}
\end{equation}
Adding the three bounds in \eqref{eq:loring-functional-calculus-bound}, we obtain \eqref{eq:quantitative-loring-estimate}.
\end{proof}

\subsection{The odd-dimensional step}\label{subsec:roe-odd-step}

Let $n\geqslant3$ be odd. We evaluate the pair $(q,q_0)$ in dimension $n-1$ at the first $n-1$ coordinate unitaries on $H_{\Z^n}$. We write $u_n$ for $u_nI_\ell$.

Let $P$ be a projection and $u$ a unitary on a Hilbert space $\mathcal H$ such that $uP=Pu$. With respect to the decomposition $\mathcal H=\operatorname{im}P\oplus\ker P$, we have
\begin{equation}\label{eq:scalar-projection-shift-factors}
    1+(u-1)P=uP+(1-P)=
    \begin{pmatrix}
        u|_{\operatorname{im}P}&0\\
        0&I_{\ker P}
    \end{pmatrix}.
\end{equation}
For $n=3$ we have $q_0=p_1^{(2)}$, so the first factor in \eqref{eq:odd-recursion} is $1+(u_3-1)p_1^{(2)}$. For $n\geqslant5$ we have $q=p_j^{(\ell)}$, so the second factor is $1+(u_n^*-1)p_j^{(\ell)}$. In either case this factor is unitary by \eqref{eq:scalar-projection-shift-factors}. So it suffices to estimate the two norms in \eqref{eq:quasi-unitary-inequalities} for the other factor.

\begin{lemma}\label{lem:odd-quasi-unitary-estimate}
Let $0<\delta<1/4$. Assume that one of $q,q_0$ is $p_j^{(\ell)}$ and the other is a $\delta$-quasi-projection. Then $u_{\beta_n,L}$ is a $4\delta$-quasi-unitary. If both $q-p_j^{(\ell)}$ and $q_0-p_j^{(\ell)}$ have propagation at most $r$, then
\begin{equation}\label{eq:odd-step-propagation-bound}
        \operatorname{prop}(u_{\beta_n,L}-I_\ell)
        \leqslant r+1.
\end{equation}
\end{lemma}

\begin{proof}
We first consider the case $q_0=p_j^{(\ell)}$. By \eqref{eq:scalar-projection-shift-factors}, $1+(u_n-1)p_j^{(\ell)}$ is unitary with adjoint $1+(u_n^*-1)p_j^{(\ell)}$. Since $q=q^*$ and $q$ commutes with $u_n$, we have
\begin{equation}\label{eq:odd-step-left-unitarity-identity}
\begin{aligned}
        u_{\beta_n,L}^*u_{\beta_n,L}-I_\ell
        &=
        \bigl(1+(u_n-1)q\bigr)
        \bigl(1+(u_n^*-1)q\bigr)-I_\ell\\
        &=(u_n+u_n^*-2)q+(u_n-1)(u_n^*-1)q^2\\
        &=(2-u_n-u_n^*)(q^2-q).
\end{aligned}
\end{equation}
For $u_{\beta_n,L}u_{\beta_n,L}^*$ we multiply the two factors containing $q$ first. We obtain
\begin{equation}\label{eq:odd-step-right-unitarity-identity}
        u_{\beta_n,L}u_{\beta_n,L}^*-I_\ell
        =
        \bigl(1+(u_n-1)p_j^{(\ell)}\bigr)
        (2-u_n-u_n^*)(q^2-q)
        \bigl(1+(u_n^*-1)p_j^{(\ell)}\bigr).
\end{equation}
By unitary invariance of the norm and the estimate $\|2-u_n-u_n^*\|\leqslant 2+\|u_n\|+\|u_n^*\|=4$, we have
\begin{equation}\label{eq:odd-step-q-unitarity-bounds}
    \|u_{\beta_n,L}^*u_{\beta_n,L}-I_\ell\|=\|u_{\beta_n,L}u_{\beta_n,L}^*-I_\ell\|
    \leqslant 4\|q^2-q\|<4\delta.
\end{equation}

If $q=p_j^{(\ell)}$, we take the adjoint in \eqref{eq:odd-recursion}. Since $q,q_0$ are self-adjoint and commute with $u_n$, we have
\begin{equation}\label{eq:odd-recursion-adjoint}
    u_{\beta_n,L}^*=\bigl(1+(u_n-1)q\bigr)\bigl(1+(u_n^*-1)q_0\bigr).
\end{equation}
We apply the first case to $u_{\beta_n,L}^*$ and obtain \eqref{eq:odd-step-q-unitarity-bounds} with $q_0$ in place of $q$.

To estimate the propagation in both cases, we expand \eqref{eq:odd-recursion} as
\begin{equation}\label{eq:odd-step-propagation-expansion}
\begin{aligned}
    u_{\beta_n,L}-I_\ell
    &=(u_n-1)q_0+(u_n^*-1)q\\
    &\quad +(2-u_n-u_n^*)q_0q.
\end{aligned}
\end{equation}
By \eqref{eq:unitization-propagation}, $q$ and $q_0$ have propagation at most $r$. Since one of them is the scalar projection $p_j^{(\ell)}$, we have
\begin{equation}\label{eq:odd-pair-product-propagation}
    \operatorname{prop}(q_0q)
    \leqslant \operatorname{prop}(q_0)+\operatorname{prop}(q)
    \leqslant r.
\end{equation}
By \eqref{eq:prop-prop} and \eqref{eq:coordinate-propagation}, $(u_n-1)$, $(u_n^*-1)$ and $(2-u_n-u_n^*)$ have propagation at most $1$. So each term in \eqref{eq:odd-step-propagation-expansion} has propagation at most $r+1$.
\end{proof}

\begin{proposition}\label{prop:odd-product-boundary}
Let $n\geqslant3$ be odd and let $(q,q_0)$ be the pair in \eqref{eq:even-induction-data} for $m=n-1$. One of $q,q_0$ is the scalar projection $p_j^{(\ell)}$. If both matrices are $\delta$-quasi-projections for some $0<\delta<1/4$, then $\beta_n=-(\beta_{n-1}\times\beta_1)$.
\end{proposition}

\begin{proof}
By \cref{lem:odd-quasi-unitary-estimate}, $u_{\beta_n,L}$ is a $4\delta$-quasi-unitary. Since $4\delta<1$, we have $\beta_n=[u_{\beta_n,L}]$ by \eqref{eq:odd-induction-data}.

By functional calculus, the projections $\chi(q)$ and $\chi(q_0)$ commute with $u_n$. We compare $u_{\beta_n,L}$ with
\begin{equation}\label{eq:odd-step-spectral-projection-product}
    \widehat u\colonequals\bigl(1+(u_n-1)\chi(q_0)\bigr)\bigl(1+(u_n^*-1)\chi(q)\bigr).
\end{equation}
By \eqref{eq:scalar-projection-shift-factors}, both factors are unitary. Since $\chi(p_j^{(\ell)})=p_j^{(\ell)}$, it follows from \eqref{eq:odd-recursion} that
\begin{equation}\label{eq:odd-unitary-difference}
    \|u_{\beta_n,L}-\widehat u\|=
    \begin{cases}
        \|(u_n^*-1)(q-\chi(q))\|,& q_0=p_j^{(\ell)},\\
        \|(u_n-1)(q_0-\chi(q_0))\|,& q=p_j^{(\ell)}.
    \end{cases}
\end{equation}
For $x\in\R$ we have $|x-\chi(x)|^2=\min\{|x|,|1-x|\}^2\leqslant|x^2-x|$. By functional calculus,
\begin{equation}\label{eq:odd-projection-distances}
    \|q-\chi(q)\|^2\leqslant\|q^2-q\|<\delta,
    \qquad
    \|q_0-\chi(q_0)\|^2\leqslant\|q_0^2-q_0\|<\delta.
\end{equation}
Since $\|u_n-1\|\leqslant2$, we obtain from \eqref{eq:odd-unitary-difference} and \eqref{eq:odd-projection-distances}
\begin{equation}\label{eq:odd-step-spectral-projection-distance}
    \|u_{\beta_n,L}-\widehat u\|
    \leqslant 2\max\{\|q-\chi(q)\|,\|q_0-\chi(q_0)\|\}
    <2\sqrt{\delta}<1.
\end{equation}
For $0\leqslant t\leqslant1$ we have
\begin{equation}\label{eq:odd-unitary-segment}
    (1-t)\widehat u+tu_{\beta_n,L}=\widehat u\bigl(I_\ell+t(\widehat u^*u_{\beta_n,L}-I_\ell)\bigr).
\end{equation}
By \eqref{eq:odd-step-spectral-projection-distance},
\begin{equation}\label{eq:odd-segment-norm}
    \|t(\widehat u^*u_{\beta_n,L}-I_\ell)\|=t\|u_{\beta_n,L}-\widehat u\|<1.
\end{equation}
By \eqref{eq:unit-distance-invertible}, the path in \eqref{eq:odd-unitary-segment} consists of invertibles. Both endpoints have scalar part $I_\ell$, so the same is true along the line segment. Hence $\beta_n=[\widehat u]$.

By \eqref{eq:torus-matrix-norm}, we also have $\|q^2-q\|,\|q_0^2-q_0\|<\delta$ in $M_\ell(C(\mathbb T^{n-1}))$. Thus $\chi(q)$ and $\chi(q_0)$ are projections in this algebra. Both take the value $p_j^{(\ell)}$ at $(1,\ldots,1)$.

Let $z$ be the coordinate function on $S^1$ and $z_n$ its pullback to $\mathbb T^{n-1}\times S^1$. Let
\begin{equation}\label{eq:k0-k1-product-representative}
    V\colonequals
    \underbrace{\bigl(I_\ell+(z_n-1)\chi(q_0)\bigr)}_{\text{represents }[\chi(q_0)]\times[z]}
    \underbrace{\bigl(I_\ell+(\overline z_n-1)\chi(q)\bigr)}_{\text{represents }[\chi(q)]\times[\overline z]}.
\end{equation}
Here we use graded commutativity and the formula $[u]\times[p]=[u\otimes p+1\otimes(1-p)]$ in \cite[\S\,2]{Willett2020}. Since $[\overline z]=-[z]$, we have
\begin{equation}\label{eq:odd-torus-product}
    [V]=\bigl([\chi(q_0)]-[\chi(q)]\bigr)\times[z].
\end{equation}
We apply $(\Phi_n)_*$ to \eqref{eq:odd-torus-product}. Note that $V(1,\ldots,1)=I_\ell$. By \eqref{eq:torus-classes}, \eqref{eq:torus-product-square} and \eqref{eq:even-induction-data}, we have
\begin{equation}\label{eq:odd-step-external-product}
    \begin{aligned}
        \beta_n=[\widehat u]=(\Phi_n)_*[V]
        &=(\Phi_{n-1})_*\bigl([\chi(q_0)]-[\chi(q)]\bigr)\times\beta_1\\
        &=-(\beta_{n-1}\times\beta_1).
    \end{aligned}
\end{equation}
\end{proof}

%%%%%%%%%%%%%%%%%%%%%%%%%%%%%%%%%%%%%%%

\subsection{The even-dimensional step}\label{subsec:roe-even-step}

Let $n\geqslant4$ be even and let $v=u_{\beta_{n-1},L}$ have size $\ell$. We evaluate $v$ at the first $n-1$ coordinate unitaries on $H_{\Z^n}$. We write $u_n$ for $u_nI_\ell$. To define $\beta_n$ by \eqref{eq:even-induction-data}, it suffices to show that the second matrix $e_L(u_n,v)$ in \eqref{eq:intro-even-recursion} is a quasi-projection.

\begin{lemma}\label{lem:even-basic-properties}
For all sufficiently large $L$, if $\max\{\|v^*v-I_\ell\|,\|vv^*-I_\ell\|\}\leqslant1/4$, then $\|e_L(u_n,v)^2-e_L(u_n,v)\|<1/4$.
\end{lemma}

\begin{proof}
By \eqref{eq:coordinate-commutation}, $u_n$ commutes with $v$ and $v^*$. We take $\delta=1/4$ in \eqref{eq:quantitative-loring-estimate}. By uniform convergence and \eqref{eq:loring-functions},
\begin{equation}\label{eq:even-step-loring-limit}
    \|f_L^2+g_L^2+h_L^2-f_L\|_\infty
    +\frac14\|h_L\|_\infty^2+\sqrt{5}\,\|g_Lh_L\|_\infty
    \longrightarrow \frac14\|h\|_\infty^2.
\end{equation}
Since $h^2=f(1-f)-g^2\leqslant1/4$, the limit is at most $1/16$. Thus the right hand side of \eqref{eq:quantitative-loring-estimate} is less than $1/4$ for all sufficiently large $L$.
\end{proof}

\begin{lemma}\label{lem:even-propagation}
If $\operatorname{prop}(v-I_\ell)\leqslant r$, then
\begin{equation}\label{eq:even-step-propagation-bound}
    \operatorname{prop}\bigl(e_L(u_n,v)-p_\ell^{(2\ell)}\bigr)\leqslant L+r.
\end{equation}
\end{lemma}

\begin{proof}
By \eqref{eq:loring-poly-normalization} and \eqref{eq:integer-lattice-laurent-propagation}, $f_L(u_n)-1$, $g_L(u_n)$ and $h_L(u_n)$ have propagation at most $L$. The diagonal entries of $e_L(u_n,v)-p_\ell^{(2\ell)}$ are $\pm(f_L(u_n)-1)$. By \eqref{eq:unitization-propagation}, we have $\operatorname{prop}(v)=\operatorname{prop}(v-I_\ell)\leqslant r$. For the $(1,2)$-entry we obtain from \eqref{eq:prop-prop}
\begin{equation}\label{eq:even-step-off-diagonal-decomposition}
    \operatorname{prop}\bigl(g_L(u_n)+h_L(u_n)v\bigr)
    \leqslant\max\{L,L+r\}=L+r.
\end{equation}
The $(2,1)$-entry is its adjoint and has the same propagation. By \eqref{eq:matrix-propagation}, we obtain \eqref{eq:even-step-propagation-bound}.
\end{proof}

%%%%%%%%%%%%%%%%%%%%%%%%%%%%%%%%%%%%%%%

To apply \eqref{eq:loring-sign-convention}, we need two commuting unitaries. We replace $v$ by the unitary in its polar decomposition.

\begin{lemma}\label{lem:unitary-replacement}
Let $A$ be a $C^*$-algebra. Let $u,v\in M_\ell(A^+)$ have scalar part $I_\ell$, with $u$ unitary and $v$ a $\delta$-quasi-unitary for some $0<\delta<1/4$. Suppose that $u$ commutes with $v$ and $v^*$. Then $w\colonequals v(v^*v)^{-1/2}$ is a unitary with scalar part $I_\ell$ and commutes with $u$. Moreover, $[w]=[v]$ in $K_1(A)$. For every $L$ satisfying \eqref{eq:dimension-two-approximation-threshold}, we have
\begin{equation}\label{eq:polar-replacement-class}
        [\chi(e_L(u,v))]-[p_\ell^{(2\ell)}]
        =
        [e(u,w)]-[p_\ell^{(2\ell)}]
        \quad\text{in }K_0(A).
\end{equation}
\end{lemma}

\begin{proof}
By \eqref{eq:quasi-unitary-inverse}, $v$ is invertible. Let $|v|\colonequals(v^*v)^{1/2}$. We have
\begin{equation}\label{eq:polar-unitary-products}
    w^*w=|v|^{-1}v^*v|v|^{-1}=I_\ell,
    \qquad
    ww^*=v(v^*v)^{-1}v^*=I_\ell.
\end{equation}
By functional calculus, $u$ commutes with $|v|$ and hence with $w$.

As in \cite[Remark 2.5.5]{WillettYu2020}, let
\begin{equation}\label{eq:polar-replacement-path}
    v_s\colonequals v(v^*v)^{-s/2},
    \qquad 0\leqslant s\leqslant1.
\end{equation}
This is a norm-continuous path of invertibles from $v$ to $w$. By functional calculus, $\pi_\ell(v_s)=I_\ell$ for all $s\in[0,1]$. Hence $[w]=[v]$.

Since $v=w|v|$ and $\|(|v|+I_\ell)^{-1}\|\leqslant1$, we have
\begin{equation}\label{eq:polar-unitary-distance}
\begin{aligned}
    \|v-w\|
    &=\bigl\||v|-I_\ell\bigr\|\\
    &=\bigl\|(v^*v-I_\ell)(|v|+I_\ell)^{-1}\bigr\|\\
    &\leqslant\|v^*v-I_\ell\|<1/4.
\end{aligned}
\end{equation}
By \eqref{eq:loring-functions} and \eqref{eq:dimension-two-approximation-threshold}, $\|h_L\|_\infty\leqslant\|h\|_\infty+\|h_L-h\|_\infty<1/2+1/4<1$. By \eqref{eq:intro-loring-polynomial}, we have
\begin{equation}\label{eq:even-step-off-diagonal-difference}
    e_L(u,v)-e_L(u,w)
    =\begin{pmatrix}
        0&h_L(u)(v-w)\\
        (v-w)^*h_L(u)&0
    \end{pmatrix}.
\end{equation}
By \eqref{eq:off-diagonal-matrix-norm}, $\|e_L(u,v)-e_L(u,w)\|=\|h_L(u)(v-w)\|$. By \eqref{eq:polar-unitary-distance}, \eqref{eq:loring-approximation-norm} and \eqref{eq:dimension-two-approximation-threshold},
\begin{equation}\label{eq:direct-loring-comparison}
\begin{aligned}
    \|e_L(u,v)-e(u,w)\|
    &\leqslant\|e_L(u,v)-e_L(u,w)\|+\|e_L(u,w)-e(u,w)\|\\
    &\leqslant\|h_L\|_\infty\|v-w\|+\|e_L(u,w)-e(u,w)\|\\
    &<1/4+1/4=1/2.
\end{aligned}
\end{equation}
Since $u$ and $w$ are commuting unitaries, $e(u,w)$ is a projection. The matrix $e_L(u,v)$ is self-adjoint by \cref{lem:quantitative-loring-estimate}. By \eqref{eq:direct-loring-comparison} and \eqref{eq:segment-spectrum},
\begin{equation}\label{eq:even-projection-segment}
    t\longmapsto\chi\bigl((1-t)e(u,w)+te_L(u,v)\bigr),
    \qquad 0\leqslant t\leqslant1,
\end{equation}
is a continuous path of projections from $e(u,w)$ to $\chi(e_L(u,v))$. By \eqref{eq:loring-functions} and \eqref{eq:loring-poly-normalization}, each projection has scalar part $p_\ell^{(2\ell)}$. Hence we obtain \eqref{eq:polar-replacement-class} by \cite[Proposition 2.2.9]{WillettYu2020}.
\end{proof}

%%%%%%%%%%%%%%%%%%%%%%%%%%%%%%%%%%%%%%%

For $v=u_{\beta_{n-1},L}$, suppose that $\max\{\|v^*v-I_\ell\|,\|vv^*-I_\ell\|\}<1/4$ and that $L$ is large enough for \cref{lem:even-basic-properties} and \eqref{eq:dimension-two-approximation-threshold}. By \eqref{eq:intro-even-recursion} and \eqref{eq:even-induction-data},
\begin{equation}\label{eq:even-beta-definition}
    \beta_n=[p_\ell^{(2\ell)}]-[\chi(e_L(u_n,v))]\in K_0(C^*(\Z^n)).
\end{equation}

\begin{proposition}\label{prop:even-product-boundary}
For even $n\geqslant4$ and $\beta_n$ as in \eqref{eq:even-beta-definition}, we have $\beta_n=-(\beta_{n-1}\times\beta_1)$.
\end{proposition}

\begin{proof}
We first consider $v$ on $H_{\Z^{n-1}}$. Let $w\colonequals v(v^*v)^{-1/2}$. By \cref{lem:unitary-replacement} with $u=I_\ell$ and by \eqref{eq:odd-induction-data}, we have $[w]=[v]=\beta_{n-1}$ in $K_1(C^*(\Z^{n-1}))$.

By \eqref{eq:torus-matrix-norm}, the two bounds on $v$ also hold on $\mathbb T^{n-1}$. Thus we can regard $w$ as a unitary in $M_\ell(C(\mathbb T^{n-1}))$. Since $w(1,\ldots,1)=v(1,\ldots,1)=I_\ell$, it follows from \eqref{eq:torus-classes} that $(\Phi_{n-1})_*[w]=\beta_{n-1}$.

In \eqref{eq:loring-sign-convention} we use the identity on the first copy of $C(S^1)$. On the second copy we use the unital $*$-homomorphism
\begin{equation}\label{eq:even-unitary-substitution}
\begin{aligned}
    C(S^1)&\longrightarrow M_\ell(C(\mathbb T^{n-1})),\\
    z&\longmapsto w.
\end{aligned}
\end{equation}
By functoriality of the external product and the identifications in \cite[Remarks 2.1.15 and 2.5.7]{WillettYu2020}, we have
\begin{equation}\label{eq:even-torus-product}
    [e(z,w)]-[p_\ell^{(2\ell)}]=-\bigl([z]\times[w]\bigr).
\end{equation}
We apply $(\Phi_n)_*$ to \eqref{eq:even-torus-product} with the last coordinate first on both $\mathbb T^n$ and $\Z^n$. Note that $e(1,I_\ell)=p_\ell^{(2\ell)}$. By \eqref{eq:torus-classes} and \eqref{eq:torus-product-square} with $r=1$ and $s=n-1$, we have
\begin{equation}\label{eq:even-step-loring-product}
    [e(u_n,w)]-[p_\ell^{(2\ell)}]
    =-\bigl(\beta_1\times(\Phi_{n-1})_*[w]\bigr)
    =-\bigl(\beta_1\times\beta_{n-1}\bigr).
\end{equation}

In \eqref{eq:even-beta-definition} the scalar projection comes first. By \eqref{eq:polar-replacement-class} with $u=u_n$ and by \eqref{eq:even-step-loring-product}, we have
\begin{equation}\label{eq:even-step-factor-interchange}
    \begin{aligned}
        \beta_n
        &=[p_\ell^{(2\ell)}]-[\chi(e_L(u_n,v))]\\
        &=[p_\ell^{(2\ell)}]-[e(u_n,w)]\\
        &=\beta_1\times\beta_{n-1}\\
        &=-\bigl(\beta_{n-1}\times\beta_1\bigr).
    \end{aligned}
\end{equation}
In the last equality we used \eqref{eq:external-product-graded-commutativity} with both factors of odd degree to return to the order $(x_1,\ldots,x_n)$.
\end{proof}

%%%%%%%%%%%%%%%%%%%%%%%%%%%%%%%%%%%%%%%

\subsection{A common degree bound for the Laurent polynomials}\label{subsec:roe-degree-choices-independence}

In \eqref{eq:intro-even-recursion}, both the polynomials $f_L,g_L,h_L$ and the matrix $v=u_{\beta_{m-1},L}$ depend on $L$. To compute $\beta_n$ by induction, we need the same choice of $L$ in dimensions $1,\ldots,n$.

\begin{lemma}\label{lem:single-L-choice}
Let $f_L,g_L,h_L$ be as in \S\,\ref{subsec:loring-element}, let $N\geqslant1$ be an integer and let $\epsilon>0$. For all sufficiently large $L$, we have the following estimates in every dimension $1\leqslant m\leqslant N$.

For even $m$ let
\begin{equation}\label{eq:common-degree-ordered-pairs}
    (q,q_0)=
    \begin{cases}
        (q_{2,L},p_1^{(2)}), & m=2,\\
        (p_\ell^{(2\ell)},e_L(u_m,u_{\beta_{m-1},L})), & m\geqslant4,
    \end{cases}
\end{equation}
where $\ell$ is the size of $u_{\beta_{m-1},L}$ in the second case. Then
\begin{equation}\label{eq:common-degree-projection-bounds}
        \|q^2-q\|<\min\{\epsilon,1/4\},
        \qquad
        \|q_0^2-q_0\|<\min\{\epsilon,1/4\}.
\end{equation}

For odd $m$, with $u_{\beta_1,L}=u_1$ and $u_{\beta_m,L}$ as in \eqref{eq:odd-recursion} for $m\geqslant3$, we have
\begin{equation}\label{eq:common-degree-unitarity-bounds}
        \|u_{\beta_m,L}^*u_{\beta_m,L}-I\|<\epsilon,
        \qquad
        \|u_{\beta_m,L}u_{\beta_m,L}^*-I\|<\epsilon.
\end{equation}
\end{lemma}

\begin{proof}
We prove by induction on $m$ that the norms in \eqref{eq:common-degree-projection-bounds} and \eqref{eq:common-degree-unitarity-bounds} converge to zero as $L\rightarrow\infty$.

For $m=1$, the two norms in \eqref{eq:common-degree-unitarity-bounds} are zero since $u_{\beta_1,L}=u_1$ is unitary. For $m=2$, we have $\|q_{2,L}^2-q_{2,L}\|\rightarrow0$ by \cref{lem:two-dimensional-basic-properties}, and $p_1^{(2)}$ is a projection.

Suppose we have proved convergence in dimension $m\geqslant2$.

If $m$ is even, the hypotheses of \cref{lem:odd-quasi-unitary-estimate} are satisfied for all sufficiently large $L$. By \eqref{eq:odd-step-q-unitarity-bounds} and \eqref{eq:odd-recursion-adjoint}, both norms in \eqref{eq:common-degree-unitarity-bounds} for dimension $m+1$ are bounded by
\begin{equation}\label{eq:odd-output-unitarity-estimates}
    4\max\{\|q^2-q\|,\|q_0^2-q_0\|\}\longrightarrow0.
\end{equation}

Now let $m$ be odd. Let $v\colonequals u_{\beta_m,L}$ and $\delta\colonequals\max\{\|v^*v-I\|,\|vv^*-I\|\}$. By the inductive hypothesis, $\delta\to0$. By uniform convergence and \eqref{eq:loring-functions},
\begin{equation}\label{eq:common-degree-loring-bound}
\begin{aligned}
    \|f_L^2+g_L^2+h_L^2-f_L\|_\infty&\longrightarrow0,\\
    \|h_L\|_\infty^2\delta&\longrightarrow0,\\
    2\sqrt{1+\delta}\,\|g_Lh_L\|_\infty&\longrightarrow0.
\end{aligned}
\end{equation}
In dimension $m+1$, the first matrix in \eqref{eq:common-degree-ordered-pairs} is a projection. For the second, it follows from \eqref{eq:quantitative-loring-estimate} with $u=u_{m+1}$ that $\|e_L(u_{m+1},v)^2-e_L(u_{m+1},v)\|\to0$. Since $m$ takes only the values $1,\ldots,N$, \eqref{eq:common-degree-projection-bounds} and \eqref{eq:common-degree-unitarity-bounds} hold for all sufficiently large $L$.
\end{proof}

\begin{proposition}\label{prop:independence-of-L}
Let $n\geqslant1$. For any choice of the sequences $f_L,g_L,h_L$ in \S\,\ref{subsec:loring-element}, we obtain the same class $\beta_n$ for all sufficiently large $L$.
\end{proposition}

\begin{proof}
We apply \cref{lem:single-L-choice} with $N=n$ and $\epsilon=1/4$. For all sufficiently large $L$, we also have \eqref{eq:dimension-two-approximation-threshold} and can apply \cref{lem:even-basic-properties} in every even dimension $4\leqslant m\leqslant n$.

By \cref{prop:beta-two-product-boundary,prop:odd-product-boundary,prop:even-product-boundary}, we have
\begin{equation}\label{eq:common-degree-recursion}
    \beta_m=-\bigl(\beta_{m-1}\times\beta_1\bigr),
    \qquad 2\leqslant m\leqslant n.
\end{equation}
Since $\beta_1=[u_1]$ by \eqref{eq:beta-one}, it follows by induction that $\beta_n$ is determined by $n$ and $\beta_1$.
\end{proof}

%%%%%%%%%%%%%%%%%%%%%%%%%%%%%%%%%%%%%%%

\subsection{The classes of the lattice representatives}\label{subsec:roe-generator-theorem}

We use \eqref{eq:common-degree-recursion} to compute the image of $\beta_n$ under the Mayer--Vietoris boundary map.

\begin{theorem}\label{thm:roe-generators}
Let $n\geqslant1$ and $0<\rho<1/4$. Let $f_L,g_L,h_L$ be as in \S\,\ref{subsec:loring-element}. For even $m$ we take the ordered pair in \eqref{eq:common-degree-ordered-pairs} and for odd $m$ the matrix $u_{\beta_m,L}$.

For all sufficiently large $L$, we obtain a pair of $\rho$-quasi-projections with the same scalar part in every even dimension $m\leqslant n$ and a $\rho$-quasi-unitary in every odd dimension $m\leqslant n$. For each matrix $a$ of size $\ell$ in dimension $m$ we have
\begin{equation}\label{eq:lattice-degree-bound}
    \operatorname{prop}\bigl(a-\pi_\ell(a)\bigr)
    \leqslant \lceil m/2\rceil+L\lfloor m/2\rfloor,
    \qquad 1\leqslant m\leqslant n.
\end{equation}

Let $\beta_m$ be as in \eqref{eq:even-induction-data} for even $m$ and \eqref{eq:odd-induction-data} for odd $m$. For $n\geqslant2$, we have
\begin{equation}\label{eq:generator-half-space-boundaries}
        \partial_n^{\Z}(\beta_n)=(-1)^{n-1}\beta_{n-1},
        \qquad
        \partial_n^R\bigl((i_n)_*\beta_n\bigr)=(-1)^{n-1}(i_{n-1})_*\beta_{n-1}.
\end{equation}
The classes $\beta_n$ and $(i_n)_*\beta_n$ generate $K_{n\bmod 2}(C^*(\Z^n))$ and $K_{n\bmod 2}(C^*(\R^n))$, respectively. For some $\varepsilon_n\in\{-1,1\}$, we have
\begin{equation}\label{eq:lattice-dirac-index}
    (i_n)_*\beta_n=\varepsilon_n\operatorname{Ind}(D_n).
\end{equation}
\end{theorem}

\begin{proof}
We obtain the norm estimates from \cref{lem:single-L-choice} with $N=n$ and $\epsilon=\rho$. We also take $L$ large enough to apply \cref{prop:independence-of-L} in each dimension $m\leqslant n$.

By \eqref{eq:coordinate-propagation} and \cref{lem:two-dimensional-basic-properties}, the propagation bounds in dimensions one and two are $1$ and $L+1$, respectively. By \eqref{eq:odd-step-propagation-bound} and \eqref{eq:even-step-propagation-bound}, we add $1$ to the preceding bound if $m$ is odd and $L$ if $m$ is even. Thus we obtain $k(L+1)$ for $m=2k$ and $k(L+1)+1$ for $m=2k+1$, as in \eqref{eq:lattice-degree-bound}.

For $n\geqslant2$, we apply \cref{lem:product-boundary-sign} to \eqref{eq:common-degree-recursion}. Since $\beta_{n-1}$ has degree $n-1$ modulo $2$, we have
\begin{equation}\label{eq:lattice-generator-boundary-induction}
    \begin{aligned}
        \partial_n^{\Z}(\beta_n)
        &=-(-1)^{n-1}\beta_{n-1}\times\partial_1^{\Z}(\beta_1)\\
        &=(-1)^{n-1}\beta_{n-1}\times[p\otimes e_0]\\
        &\overset{\mathclap{\text{\eqref{eq:external-product-rank-one-class}}}}{=}(-1)^{n-1}\beta_{n-1}.
    \end{aligned}
\end{equation}
By \eqref{eq:lattice-euclidean-boundary-naturality}, we also have
\begin{equation}\label{eq:euclidean-generator-boundary-induction}
        \partial_n^R\bigl((i_n)_*\beta_n\bigr)
        =(i_{n-1})_*\partial_n^{\Z}(\beta_n)
        =(-1)^{n-1}(i_{n-1})_*\beta_{n-1}.
\end{equation}

By \cref{prop:one-dimensional-boundary}, $\beta_1$ generates $K_1(C^*(\Z))$. Since the boundary maps in \eqref{eq:lattice-boundary-map} are isomorphisms, we deduce by induction that $\beta_n$ generates $K_{n\bmod 2}(C^*(\Z^n))$ for every $n\geqslant1$.

Since $\R^n$ is the universal cover of the flat $n$-torus, $K_{n\bmod 2}(C^*(\R^n))$ is infinite cyclic with generator $\operatorname{Ind}(D_n)$ \cite[\S\,3.3]{WillettYu2020}. By \eqref{eq:lattice-inclusion-isomorphism}, $(i_n)_*\beta_n$ is also a generator. This proves \eqref{eq:lattice-dirac-index}.
\end{proof}

Taking $m=n$, we obtain \cref{thm:intro-roe-representatives}.

%%%%%%%%%%%%%%%%%%%%%%%%%%%%%%%%%%%%%%%

\section{Representatives in the localization algebra}\label{sec:localization}

We construct the paths in \cref{thm:intro-localization-representatives} by joining the representatives on consecutive dyadic lattices.

\subsection{The localization algebra and evaluation at zero}\label{subsec:localization-models}

Let $X$ be a nonempty proper metric space and let $H_X$ be an ample $X$-module.

\begin{definition}[{see \cite[Definition 4.1]{Yu2000} and \cite[Definition 3.3.1]{WillettYu2020}}]\label{def:localization-algebra}
The \emph{localization algebra} $C_L^*(X)$ is the completion in the supremum norm of the $*$-algebra of all bounded and uniformly norm-continuous functions
\begin{equation}\label{eq:localization-algebra-function}
        a\colon [0,\infty)\longrightarrow\C[H_X]
\end{equation}
such that $\operatorname{prop}(a(t))\to0$ as $t\to\infty$.

We write $\operatorname{ev}_0$ for the evaluation homomorphism
\begin{equation}\label{eq:evaluation-at-zero}
\begin{aligned}
    \operatorname{ev}_0\colon C_L^*(X)&\longrightarrow C^*(X),\\
    a&\longmapsto a(0).
\end{aligned}
\end{equation}
\end{definition}

For $a\in M_\ell(C_L^*(X)^+)$ we have $\pi_\ell(a(t))=\pi_\ell(a)$ for all $t\geqslant0$.

As in the proof of \cite[Lemma 7.1.3]{WillettYu2020}, the map $(\operatorname{ev}_0)_*$ is independent of the choice of ample module.

%Thus we may use $H_{\R^n}$ as in \eqref{eq:intro-euclidean-module}.

In \cite[Theorem 3.3.6]{WillettYu2020} the paths are defined on $[1,\infty)$ and evaluated at $1$. Applying this theorem to the paths $t\mapsto a(t-1)$, we obtain the isomorphism
\begin{equation}\label{eq:euclidean-evaluation-isomorphism}
    (\operatorname{ev}_0)_*\colon K_{n\bmod 2}(C_L^*(\R^n))
    \longrightarrow K_{n\bmod 2}(C^*(\R^n)).
\end{equation}
By the proof of \cite[Corollary 3.3.5]{WillettYu2020}, we have
\begin{equation}\label{eq:dirac-evaluation}
    (\operatorname{ev}_0)_*\operatorname{Ind}_L(D_n)
    =\operatorname{Ind}(D_n).
\end{equation}

%%%%%%%%%%%%%%%%%%%%%%%%%%%%%%%%%%%%%%%

\subsection{Representatives on the dyadic lattices}\label{subsec:lattice-dyadic-comparison}

For each integer $k\geqslant0$, let
\begin{equation}\label{eq:euclidean-dyadic-module}
    H^{(k)}\colonequals\ell^2(2^{-k}\Z^n)\otimes H\subseteq H^{(k+1)}\subseteq H_{\R^n}.
\end{equation}
Let
\begin{equation}\label{eq:dyadic-module-inclusion}
\begin{aligned}
    V_k\colon H^{(k)}&\longrightarrow H_{\R^n},\\
    \delta_x\otimes\xi&\longmapsto\delta_x\otimes\xi \qquad (x\in 2^{-k}\Z^n,\ \xi\in H)
\end{aligned}
\end{equation}
be the inclusion. Then
\begin{equation}\label{eq:dyadic-inclusion-image}
    \operatorname{im}V_k=\chi_{2^{-k}\Z^n}H_{\R^n},
    \qquad
    V_{k+1}|_{H^{(k)}}=V_k.
\end{equation}

The isometry $V_k$ covers the inclusion $2^{-k}\Z^n\hookrightarrow\R^n$. By \cite[Lemma 5.1.12]{WillettYu2020}, we obtain a $*$-homomorphism
\begin{equation}\label{eq:dyadic-inclusion-roe-algebras}
\begin{aligned}
    C^*(2^{-k}\Z^n)&\longrightarrow C^*(\R^n),\\
    T&\longmapsto V_kTV_k^*.
\end{aligned}
\end{equation}

\subsubsection{Dilation}\label{subsec:dyadic-dilation}

The unitary $W$ in \eqref{eq:intro-dilation} covers the dilation $x\mapsto x/2$ of $\R^n$. For integers $j,k\geqslant0$, we have
\begin{equation}\label{eq:fixed-dilation}
    W^k(\delta_x\otimes\xi)=\delta_{2^{-k}x}\otimes\xi,
    \qquad W^kH^{(j)}=H^{(j+k)}.
\end{equation}
We also write $W^k$ for its restrictions to $H^{(j)}$ and $(H^{(j)})^{\oplus\ell}$ and $W^{-k}$ for their inverses. The diagram
\begin{equation}\label{eq:dyadic-dilation}
    \begin{tikzcd}[column sep=large,row sep=large]
        H^{(j)} \arrow[r,hook,"{V_j}"] \arrow[d,"{W^k}"'] &
        H_{\R^n} \arrow[d,"{W^k}"] \\
        H^{(j+k)} \arrow[r,hook,"{V_{j+k}}"'] & H_{\R^n}
    \end{tikzcd}
\end{equation}
commutes by \eqref{eq:fixed-dilation}.

Let $T$ be a bounded operator on $H_{\R^n}$ and let $E,F\subseteq\R^n$ be open. Since $2^{-k}x\in E$ if and only if $x\in2^kE$, we have $\chi_E W^k=W^k\chi_{2^kE}$. Hence
\begin{equation}\label{eq:dilation-compression}
    \chi_E W^k T W^{-k}\chi_F
    =W^k\chi_{2^k E}T\chi_{2^k F}W^{-k}.
\end{equation}
Since $x\mapsto 2^kx$ is a homeomorphism, it follows from \cref{def:roe-algebra} and \eqref{eq:dilation-compression} that
\begin{equation}\label{eq:dilated-operator-support}
    \operatorname{supp}(W^kTW^{-k})=\bigl\{(2^{-k}y,2^{-k}x):(y,x)\in\operatorname{supp}(T)\bigr\}.
\end{equation}
Since $\|2^{-k}y-2^{-k}x\|=2^{-k}\|y-x\|$, we obtain
\begin{equation}\label{eq:dilation-propagation}
    \operatorname{prop}\bigl(W^kTW^{-k}\bigr)
    =2^{-k}\operatorname{prop}(T).
\end{equation}
For operators on $H^{(j)}$ we obtain \eqref{eq:dilation-propagation} in the same way. For a path $T(t')$ differentiable in norm, we also have
\begin{equation}\label{eq:dilation-derivative}
    \frac{d}{dt'}\bigl(W^kT(t')W^{-k}\bigr)=W^kT'(t')W^{-k},
    \qquad
    \|W^kT'(t')W^{-k}\|=\|T'(t')\|.
\end{equation}

%%%%%%%%%%%%%%%%%%%%%%%%%%%%%%%%%%%%%%%

\subsubsection{Coordinate shifts on the dyadic lattices}\label{subsec:dyadic-coordinate-unitaries}

Let $u_i^{(k)}$ be as in \eqref{eq:intro-dyadic-coordinate-unitaries}. As in \eqref{eq:coordinate-commutation}, $u_1^{(k)},\ldots,u_n^{(k)}$ are commuting unitaries.

\begin{lemma}\label{lem:scale-propagation}
For $1\leqslant i\leqslant n$, we have
\begin{equation}\label{eq:scale-shift-prop}
    (u_i^{(k)}-1)\in\C[H^{(k)}],\qquad
    \operatorname{prop}(u_i^{(k)})=\operatorname{prop}(u_i^{(k)}-1)=2^{-k}.
\end{equation}
For every Laurent polynomial $P$ of degree at most $L$, we have
\begin{equation}\label{eq:scale-laurent-prop}
    \operatorname{prop}\bigl(P(u_i^{(k)})-P(1)1\bigr)\leqslant L\,2^{-k}.
\end{equation}
\end{lemma}

\begin{proof}
By \eqref{eq:intro-dyadic-coordinate-unitaries}, for $x\in2^{-k}\Z^n$ and $\xi\in H$ we have
\begin{equation}\label{eq:dyadic-unitary-powers-minus-identity}
    (u_i^{(k)}-1)(\delta_x\otimes\xi)
    =(\delta_{x-2^{-k}e_i}-\delta_x)\otimes e_0\xi.
\end{equation}
Since $e_0$ has rank one, we obtain \eqref{eq:scale-shift-prop} as in \eqref{eq:coordinate-propagation}. By \eqref{eq:polynomial-propagation}, we obtain \eqref{eq:scale-laurent-prop}.
\end{proof}

%%%%%%%%%%%%%%%%%%%%%%%%%%%%%%%%%%%%%%%

\subsubsection{The recursion on \texorpdfstring{$2^{-k}\mathbb Z^n$}{the lattice at scale k}}\label{subsec:scale-recursive-representatives}

In the matrices of \cref{thm:roe-generators} we replace each $u_i$ by $u_i^{(k)}$. For even $n$ we write $(q^{(k)},q_0^{(k)})$ for the ordered pair. The scalar projection is $q_0^{(k)}$ for $n=2$ and $q^{(k)}$ for $n\geqslant4$.

For odd $n$ we denote the matrix by $u_{\beta_n,L}^{(k)}$. In particular, $u_{\beta_1,L}^{(k)}=u_1^{(k)}$.

\begin{lemma}\label{lem:scale-endpoint-bounds}
Let $P$ be a matrix Laurent polynomial in $n$ variables. For every integer $k\geqslant0$, we have
\begin{equation}\label{eq:dilation-polynomial}
    P(u_1^{(k)},\ldots,u_n^{(k)})=W^kP(u_1,\ldots,u_n)W^{-k}.
\end{equation}
\end{lemma}

\begin{proof}
Let $j\geqslant0$ be an integer. By \eqref{eq:fixed-dilation}, for $1\leqslant i\leqslant n$, $x\in2^{-j}\Z^n$ and $\xi\in H$, we have
\begin{equation}\label{eq:dyadic-dilation-shift-conjugacy}
\begin{aligned}
    W^k(S_i^{(j)}\otimes1_H)(\delta_x\otimes\xi)
    &=\delta_{2^{-k}x+2^{-(j+k)}e_i}\otimes\xi\\
    &=(S_i^{(j+k)}\otimes1_H)W^k(\delta_x\otimes\xi).
\end{aligned}
\end{equation}
We take $j=0$ in \eqref{eq:dyadic-dilation-shift-conjugacy}. Since $W^k$ acts as the identity on the second tensor factor, it follows from \eqref{eq:intro-dyadic-coordinate-unitaries} that
\begin{equation}\label{eq:dyadic-dilation-unitary-conjugacy}
    W^k u_i W^{-k}=u_i^{(k)}.
\end{equation}
We obtain \eqref{eq:dilation-polynomial} by taking linear combinations, products and adjoints.
\end{proof}

Since $W^k$ is unitary, it follows from \eqref{eq:dilation-polynomial} that the estimates in \cref{lem:single-L-choice} hold on every dyadic lattice with the same choice of $L$.

\begin{lemma}\label{lem:scale-recursive-propagation}
Let $P$ be one of the matrix Laurent polynomials in dimension $n$ in \cref{thm:roe-generators}. Let
\begin{equation}\label{eq:dyadic-propagation-constant}
    C_0\colonequals\lceil n/2\rceil+L\lfloor n/2\rfloor.
\end{equation}
For each $k\geqslant0$, the scalar part of $P(u_1^{(k)},\ldots,u_n^{(k)})$ is $P(1,\ldots,1)$, and
\begin{equation}\label{eq:dyadic-recursive-propagation-bounds}
    \operatorname{prop}\bigl(P(u_1^{(k)},\ldots,u_n^{(k)})-P(1,\ldots,1)\bigr)
    \leqslant C_0\,2^{-k}.
\end{equation}
\end{lemma}

\begin{proof}
Since $\pi(u_i^{(k)})=1$, the scalar part is $P(1,\ldots,1)$. We apply \eqref{eq:dilation-polynomial} to $P-P(1,\ldots,1)$. By \eqref{eq:dilation-propagation} and \eqref{eq:lattice-degree-bound},
\begin{equation}\label{eq:dyadic-propagation-calculation}
\begin{aligned}
    \operatorname{prop}\bigl(P(u_1^{(k)},\ldots,u_n^{(k)})-P(1,\ldots,1)\bigr)
    &=2^{-k}\operatorname{prop}\bigl(P(u_1,\ldots,u_n)-P(1,\ldots,1)\bigr)\\
    &\leqslant C_0\,2^{-k}.
\end{aligned}
\end{equation}
\end{proof}

%%%%%%%%%%%%%%%%%%%%%%%%%%%%%%%%%%%%%%%

\subsection{Paths between representatives at consecutive scales}

Let $k\geqslant0$ be an integer. To define the path $a$ of \cref{thm:intro-localization-representatives} on $[k,k+1]$, we first construct a path $b_k$ on $H^{(k+1)}$ with propagation at most $C_0\,2^{-k}$. At $t'=0$ we take the representative on $H^{(k)}$ and its scalar part on the orthogonal complement. At $t'=1$ we take the representative on $H^{(k+1)}$.

\subsubsection{A path between coordinate shifts on consecutive dyadic lattices}\label{subsec:dyadic-rotation}

We first consider one coordinate. We start with the direct sum of the backward shift on $\ell^2(2^{-k}\Z)$ and the identity. Multiplying on the left by $\left(\begin{smallmatrix}0&I\\ I&0\end{smallmatrix}\right)$, we obtain the backward shift on $\ell^2(2^{-(k+1)}\Z)$.

\begin{construction}
We write $S_i^{(k)}$ and $S_i^{(k+1)}$ for the shifts on the $i$th coordinate factor. We decompose the finer lattice in this coordinate as
\begin{equation}\label{eq:dyadic-decomposition-one}
        2^{-(k+1)}\mathbb Z=2^{-k}\mathbb Z\sqcup\bigl(2^{-k}\mathbb Z+2^{-(k+1)}\bigr).
\end{equation}
With respect to the decomposition in \eqref{eq:dyadic-decomposition-one}, we use the unitary
\begin{equation}\label{eq:dyadic-coordinate-decomposition}
\begin{aligned}
    \ell^2(2^{-(k+1)}\Z)&\longrightarrow \ell^2(2^{-k}\Z)\oplus\ell^2(2^{-k}\Z),\\
    \delta_x&\longmapsto(\delta_x,0),\qquad \delta_{x+2^{-(k+1)}}\longmapsto(0,\delta_x),
\end{aligned}
\end{equation}
where $x\in2^{-k}\Z$. On these basis vectors the backward shift acts by
\begin{equation}\label{eq:dyadic-shift-basis-vectors}
    \begin{aligned}
        (S_i^{(k+1)})^{-1}\delta_x
        &=\delta_{x-2^{-(k+1)}}=\delta_{(x-2^{-k})+2^{-(k+1)}},\\
        (S_i^{(k+1)})^{-1}\delta_{x+2^{-(k+1)}}&=\delta_x.
    \end{aligned}
\end{equation}
Thus, with respect to \eqref{eq:dyadic-coordinate-decomposition},
\begin{equation}\label{eq:fine-shift-block-matrix}
        (S_i^{(k+1)})^{-1}=
        \begin{pmatrix}
        0 & I\\
        (S_i^{(k)})^{-1} & 0
        \end{pmatrix}.
\end{equation}

For $0\leqslant t'\leqslant1$, let
\begin{equation}\label{eq:Sigmaik}
    T_i^{(k)}(t')\colonequals
    \frac12
    \begin{pmatrix}
        1+e^{\pi\mathrm{i} t'}&1-e^{\pi\mathrm{i} t'}\\
        1-e^{\pi\mathrm{i} t'}&1+e^{\pi\mathrm{i} t'}
    \end{pmatrix}
    \begin{pmatrix}
        (S_i^{(k)})^{-1}&0\\
        0&I
    \end{pmatrix}.
\end{equation}
The subspaces of vectors of the form $(\xi,\xi)$ and $(\xi,-\xi)$, where $\xi\in\ell^2(2^{-k}\Z)$, are orthogonal complements. The first factor in \eqref{eq:Sigmaik} acts on these subspaces by $1$ and $e^{\pi\mathrm{i} t'}$, respectively. Thus both factors are unitary.

At $t'=0$ the first factor is the identity. At $t'=1$ it takes $(\xi,\eta)$ to $(\eta,\xi)$. By \eqref{eq:Sigmaik} and \eqref{eq:fine-shift-block-matrix}, we obtain
\begin{equation}\label{eq:dyadic-shift-path-endpoints}
    T_i^{(k)}(0)=(S_i^{(k)})^{-1}\oplus I,\qquad
    T_i^{(k)}(1)=(S_i^{(k+1)})^{-1}.
\end{equation}

In dimension $n$ we let $T_i^{(k)}(t')$ act on the $i$th factor of $\ell^2(2^{-(k+1)}\mathbb Z^n)$ and as the identity on the other factors. On $H^{(k+1)}$ let
\begin{equation}\label{eq:dyadic-unitary-path}
        u_i^{(k)}(t') \colonequals 1+\bigl(T_i^{(k)}(t')-1\bigr)\otimes e_0.
\end{equation}
The unitaries $T_1^{(k)}(t'),\ldots,T_n^{(k)}(t')$ commute since they act on different tensor factors. It follows from \eqref{eq:dyadic-unitary-path} that $u_1^{(k)}(t'),\ldots,u_n^{(k)}(t')$ are commuting unitaries.

Multiplying the matrices in \eqref{eq:Sigmaik}, we obtain
\begin{equation}\label{eq:shift-path-linear-combination}
    T_i^{(k)}(t')
    =\frac{1+e^{\pi\mathrm{i} t'}}{2}T_i^{(k)}(0)
    +\frac{1-e^{\pi\mathrm{i} t'}}{2}T_i^{(k)}(1).
\end{equation}
Thus $t'\mapsto u_i^{(k)}(t')$ is smooth in norm. On $2^{-(k+1)}\Z^n$, the operators $T_i^{(k)}(0)$ and $T_i^{(k)}(1)$ have propagation $2^{-k}$ and $2^{-(k+1)}$, respectively, by \eqref{eq:dyadic-shift-path-endpoints}. By \eqref{eq:dyadic-unitary-path} and \eqref{eq:shift-path-linear-combination},
\begin{equation}\label{eq:omegaik-control}
    \operatorname{prop}\bigl(u_i^{(k)}(t')-1\bigr)
    \leqslant\max\{2^{-k},2^{-(k+1)}\}=2^{-k}.
\end{equation}
Each matrix entry of $(u_i^{(k)}(t')-1)$ is a scalar multiple of $e_0$. Thus $(u_i^{(k)}(t')-1)\in\C[H^{(k+1)}]\subseteq C^*(2^{-(k+1)}\Z^n)$.

Taking the Cartesian product of the decompositions in \eqref{eq:dyadic-decomposition-one} over the $n$ coordinates, we obtain
\begin{equation}\label{eq:dyadic-lattice-coset-decomposition}
        2^{-(k+1)}\mathbb Z^n
        =
        \bigsqcup_{\epsilon\in\{0,1\}^n}
        \bigl(2^{-k}\mathbb Z^n+2^{-(k+1)}\epsilon\bigr).
\end{equation}
Translation by $-2^{-(k+1)}\epsilon$ identifies the coset indexed by $\epsilon$ with $2^{-k}\Z^n$. We use the unitary
\begin{equation}\label{eq:H-block-decomp}
\begin{aligned}
    H^{(k+1)}&\longrightarrow\bigoplus_{\epsilon\in\{0,1\}^n}H^{(k)},\\
    \delta_{x+2^{-(k+1)}\epsilon}\otimes\xi
    &\longmapsto\delta_x\otimes\xi
        \quad\text{in the summand indexed by }\epsilon,
\end{aligned}
\end{equation}
where $x\in2^{-k}\Z^n$ and $\xi\in H$.
\end{construction}

Let $P$ be the nonconstant $\ell\times\ell$ matrix Laurent polynomial in dimension $n$ in \cref{thm:roe-generators}. In even dimensions we keep the scalar projection fixed. Let
\begin{equation}\label{eq:substitution-at-shifts}
    \tau_k(t')\colonequals P\bigl(u_1^{(k)}(t'),\ldots,u_n^{(k)}(t')\bigr).
\end{equation}

At $t'=1$ we have $u_i^{(k)}(1)=u_i^{(k+1)}$ by \eqref{eq:dyadic-shift-path-endpoints} and \eqref{eq:dyadic-unitary-path}. At $t'=0$ we use \eqref{eq:H-block-decomp}. We write $T|_\epsilon$ for the restriction of $T$ to the summand indexed by $\epsilon$. For $x\in2^{-k}\Z^n$ we have $x_i+2^{-(k+1)}\epsilon_i\in2^{-k}\Z$ if and only if $\epsilon_i=0$. Hence
\begin{equation}\label{eq:coordinate-path-coset-restriction}
        \left.u_i^{(k)}(0)\right|_\epsilon=
        \begin{cases}
        u_i^{(k)}, & \epsilon_i=0,\\
        I, & \epsilon_i=1.
        \end{cases}
\end{equation}
For matrices of size $\ell$ we take $\ell$ copies of each summand in \eqref{eq:H-block-decomp}. Thus $\tau_k(0)$ is block diagonal. On the summand indexed by $0$ we recover the representative on the coarser lattice. In particular,
\begin{equation}\label{eq:tau-endpoint-pair}
    \bigl(\tau_k(0)|_0,\tau_k(1)\bigr)=
    \begin{cases}
        \bigl(u_{\beta_n,L}^{(k)},u_{\beta_n,L}^{(k+1)}\bigr), & n\text{ odd},\\
        \bigl(q^{(k)},q^{(k+1)}\bigr), & n=2,\\
        \bigl(q_0^{(k)},q_0^{(k+1)}\bigr), & n\geqslant4\text{ even}.
    \end{cases}
\end{equation}
For $\epsilon\ne0$, at least one of the coordinate unitaries restricts to the identity.

For example, let $n=2$ and write $h=2^{-k}$. We order the summands in \eqref{eq:H-block-decomp} by $(0,0),(0,1),(1,0),(1,1)$. The following diagram shows the action of $T_1^{(k)}(0)$ and $T_1^{(k)}(1)$ on the standard basis of $\ell^2((h/2)\Z^2)$.
\begin{equation}\label{eq:dyadic-square-grid}
\begin{tikzpicture}[
    baseline=(current bounding box.center), x=0.98cm, y=0.98cm, font=\small, line cap=round,
    site/.style={draw, inner sep=0pt, outer sep=0.5pt, line width=0.6pt},
    shift arrow/.style={->, >=stealth, line width=0.8pt},
    loop arrow/.style={->, >=stealth, line width=0.6pt}
]

\foreach \panel/\offset/\time in {coarse/0/0,fine/6.10/1} {
    \begin{scope}[xshift=\offset cm]
        \node at (2,2.83) {$t'=\time$};
        \foreach \i in {1,2,3,4}
            \draw[densely dotted,line width=0.2pt] (\i,0) -- (\i,2);
        \foreach \j in {1,2}
            \draw[densely dotted,line width=0.2pt] (0,\j) -- (4,\j);
        
        \draw[line width=0.3pt] (-0.12,0) -- (4.28,0)
            node[right,inner sep=2pt] {$x_1$};
        \draw[line width=0.3pt] (0,-0.13) -- (0,2.33)
            node[above,inner sep=2pt] {$x_2$};

        \foreach \j/\shape in {0/circle,1/rectangle,2/circle} {
            \foreach \i/\fillcolor in {0/black,1/white,2/black,3/white,4/black} {
                \node[site,\shape,fill=\fillcolor,minimum size=4.4pt]
                    (\panel-\i-\j) at (\i,\j) {};
            }
        }
        \foreach \i/\labeltext in {0/0,1/{h/2},2/h,3/{3h/2},4/{2h}}
            \node[font=\footnotesize] at (\i,-0.64) {$\labeltext$};
        \foreach \j/\labeltext in {1/{h/2},2/h}
            \node[anchor=east,font=\footnotesize] at (-0.12,\j) {$\labeltext$};
    \end{scope}
}

\foreach \j in {0,1,2} {
    \foreach \from/\to in {2/0,4/2}
        \draw[shift arrow] (coarse-\from-\j.north west)
            to[out=152,in=28] (coarse-\to-\j.north east);
    \foreach \i in {1,3}
        \draw[loop arrow] (coarse-\i-\j.south west)
            .. controls +(-0.31,-0.35) and +(0.31,-0.35) .. (coarse-\i-\j.south east);
    \foreach \from/\to in {1/0,2/1,3/2,4/3}
        \draw[shift arrow] (fine-\from-\j.west) -- (fine-\to-\j.east);
}

\node[anchor=east,inner sep=0pt] at (3.6,-1.2)
    {$h\mathbb Z^2+\frac{h}{2}\epsilon$,\quad $\epsilon=$};
\foreach \x/\shape/\fillcolor/\bits in
    {3.98/circle/black/{(0,0)},5.46/rectangle/black/{(0,1)},
     6.94/circle/white/{(1,0)},8.42/rectangle/white/{(1,1)}} {
    \node[site,\shape,fill=\fillcolor,minimum size=4.4pt] at (\x,-1.2) {};
    \node[anchor=west,inner sep=0pt] at ({\x+0.15},-1.2) {$\bits$};
}
\end{tikzpicture}
\end{equation}
At $t'=0$ we shift the basis vectors at the filled circles and filled squares by $h$ to the left and fix the others. At $t'=1$ we shift every basis vector by $h/2$ to the left.

By \eqref{eq:loring-poly-normalization} and \eqref{eq:intro-loring-polynomial}, $e_L(I,v)=p_1^{(2)}$ for both $v=u_2^{(k)}$ and $v=I$. Thus by \eqref{eq:coordinate-path-coset-restriction},
\begin{equation}\label{eq:two-dimensional-substitution-blocks}
    \tau_k(0)
    =
    e_L(u_1^{(k)},u_2^{(k)})
    \oplus\underbrace{e_L(u_1^{(k)},I)}_{\epsilon=(0,1)}
    \oplus p_1^{(2)}
    \oplus p_1^{(2)}.
\end{equation}
We want $b_k(0)$ to act by $p_1^{(2)}$ on all three summands with $\epsilon\ne0$. By \eqref{eq:two-dimensional-substitution-blocks}, we need only join $p_1^{(2)}$ to $e_L(u_1^{(k)},I)$ on the summand indexed by $(0,1)$, corresponding to the filled squares in \eqref{eq:dyadic-square-grid}. We then follow $\tau_k$.

%%%%%%%%%%%%%%%%%%%%%%%%%%%%%%%%%%%%%%%

\subsubsection{A path from \texorpdfstring{$e_L(u,1)$ to $p_1^{(2)}$}{eL(u,1) to the constant projection}}\label{subsec:path-eu1}

We first construct the path in $M_2(C(S^1))$. In \cref{ex:R2-bk-explicit} we evaluate it at $u_1^{(k)}$ and use it in reverse.

\begin{lemma}\label{lem:laurent-contraction}
Let $L\geqslant1$. There is a smooth path $t'\mapsto\eta(t',\cdot)$ of self-adjoint matrices in $M_2(C(S^1))$ such that
\begin{equation}\label{eq:path-poly-endpoints}
    \eta(0,\cdot)=e_L(\cdot,1),\qquad
    \eta(1,\cdot)=p_1^{(2)},\qquad
    \eta(t',1)=p_1^{(2)}
    \quad(0\leqslant t'\leqslant1).
\end{equation}
Each entry of $\eta(t',\cdot)$ is a Laurent polynomial of degree at most $L$. For $0\leqslant t'\leqslant1$, we have
\begin{equation}\label{eq:contraction-matrix-idempotence-identity}
    \eta(t',\cdot)^2-\eta(t',\cdot)=\cos^2(\pi t'/2)\bigl(f_L^2+(g_L+h_L)^2-f_L\bigr)I_2.
\end{equation}
\end{lemma}

\begin{proof}
We replace the lower right entry $1-f_L$ of $e_L(\cdot,1)$ by $(1-f_L)\cos^2(\pi t'/2)$ and keep the trace equal to $1$. We have
\begin{equation}\label{eq:contraction-lower-diagonal}
\begin{aligned}
    &(1-f_L)^2\cos^4(\pi t'/2)-(1-f_L)\cos^2(\pi t'/2)\\
    &\qquad=\cos^2(\pi t'/2)\bigl(f_L^2-f_L-(1-f_L)^2\sin^2(\pi t'/2)\bigr).
\end{aligned}
\end{equation}
To cancel the last term, we add an imaginary part to the upper right entry. Let
\begin{equation}\label{eq:laurent-polynomial-paths}
    \eta(t',\cdot)\colonequals p_1^{(2)}+\cos\tfrac{\pi t'}{2}
    \begin{pmatrix}
        -(1-f_L)\cos\tfrac{\pi t'}{2} & g_L+h_L-\mathrm{i}(1-f_L)\sin\tfrac{\pi t'}{2}\\
        g_L+h_L+\mathrm{i}(1-f_L)\sin\tfrac{\pi t'}{2} & (1-f_L)\cos\tfrac{\pi t'}{2}
    \end{pmatrix}.
\end{equation}
The entries are Laurent polynomials in $z$ of degree at most $L$ whose coefficients are smooth functions of $t'$. Since $f_L,g_L,h_L$ are real-valued on $S^1$, $\eta(t',\cdot)$ is self-adjoint. At $t'=0,1$ we obtain $e_L(\cdot,1)$ and $p_1^{(2)}$, respectively. By \eqref{eq:loring-poly-normalization}, $\eta(t',1)=p_1^{(2)}$ for all $t'$.

The entries of $\eta(t',\cdot)$ commute and its trace is $1$. Thus the off-diagonal entries of $\eta(t',\cdot)^2-\eta(t',\cdot)$ vanish and the diagonal entries are equal. By \eqref{eq:contraction-lower-diagonal}, either diagonal entry is
\begin{equation}\label{eq:contraction-diagonal}
\begin{aligned}
    &\cos^2(\pi t'/2)\Bigl(f_L^2-f_L-(1-f_L)^2\sin^2(\pi t'/2)+\underbrace{\bigl|g_L+h_L-\mathrm{i}(1-f_L)\sin(\pi t'/2)\bigr|^2}_{(g_L+h_L)^2+(1-f_L)^2\sin^2(\pi t'/2)}\Bigr)\\
    &\qquad=\cos^2(\pi t'/2)\bigl(f_L^2+(g_L+h_L)^2-f_L\bigr).
\end{aligned}
\end{equation}
\end{proof}

For the $i$th coordinate, let
\begin{equation}\label{eq:eta-path}
    \eta_k(t')\colonequals\eta(t',u_i^{(k)}).
\end{equation}
By \eqref{eq:path-poly-endpoints}, $\eta_k(0)=e_L(u_i^{(k)},1)$ and $\eta_k(1)=p_1^{(2)}$. To join $e_L(u_i^{(k)},I_\ell)$ to $p_\ell^{(2\ell)}$ we use $\eta_k(t')\otimes I_\ell$.

\begin{lemma}\label{lem:eta-control}
For all $k\geqslant0$ and $0\leqslant t'\leqslant1$, the operator $\eta_k(t')$ is self-adjoint with scalar part $p_1^{(2)}$ and
\begin{equation}\label{eq:eta-idempotence-bound}
    \|\eta_k(t')^2-\eta_k(t')\|
    \leqslant\|f_L^2+(g_L+h_L)^2-f_L\|_\infty.
\end{equation}
Moreover,
\begin{equation}\label{eq:contraction-propagation}
    \operatorname{prop}\bigl(\eta_k(t')-p_1^{(2)}\bigr)\leqslant L\,2^{-k}.
\end{equation}
The same estimates hold for $\eta_k(t')\otimes I_\ell$ with scalar part $p_\ell^{(2\ell)}$.
\end{lemma}

\begin{proof}
By functional calculus, $\eta_k(t')$ is self-adjoint. Since $\pi(u_i^{(k)})=1$, we have $\pi_2(\eta_k(t'))=\eta(t',1)=p_1^{(2)}$. Evaluating \eqref{eq:contraction-matrix-idempotence-identity} at $u_i^{(k)}$ and using $\cos^2(\pi t'/2)\leqslant1$, we obtain \eqref{eq:eta-idempotence-bound}. Each entry of $\eta(t',\cdot)-p_1^{(2)}$ is a Laurent polynomial of degree at most $L$ and vanishes at $1$. By \eqref{eq:scale-laurent-prop} and \eqref{eq:matrix-propagation}, we obtain \eqref{eq:contraction-propagation}.

The scalar part of $\eta_k(t')\otimes I_\ell$ is $p_1^{(2)}\otimes I_\ell=p_\ell^{(2\ell)}$. After a permutation of the matrix coordinates, $\eta_k(t')\otimes I_\ell$ is the direct sum of $\ell$ copies of $\eta_k(t')$. Thus both estimates hold for $\eta_k(t')\otimes I_\ell$.
\end{proof}

%%%%%%%%%%%%%%%%%%%%%%%%%%%%%%%%%%%%%%%

%%%%%%%%%%%%%%%%%%%%%%%%%%%%%%%%%%%%%%%

\subsubsection{Paths on the summands of \texorpdfstring{$H^{(k+1)}$}{the finer lattice module}}\label{subsec:substitution-paths}

For each summand in \eqref{eq:H-block-decomp} with $\epsilon\ne0$, we construct a path $\gamma_{\epsilon,k}$ from $\tau_k(0)|_\epsilon$ to its scalar part $P(1,\ldots,1)$. We proceed by induction on $n$.

For $n=1$ we have $\tau_k(0)|_\epsilon=I$ and take the constant path at $I$. For $n=2$ we use \eqref{eq:two-dimensional-substitution-blocks}. With $\eta_k$ as in \eqref{eq:eta-path} for the first coordinate, let
\begin{equation}\label{eq:two-dimensional-summand-paths}
    \gamma_{\epsilon,k}(t')\colonequals
    \begin{cases}
        \eta_k(t'), & \epsilon=(0,1),\\
        p_1^{(2)}, & \epsilon=(1,0)\text{ or }(1,1).
    \end{cases}
\end{equation}

Let $n\geqslant3$ and write $\epsilon=(\epsilon',\epsilon_n)$. If $\epsilon_n=1$, then $u_n^{(k)}(0)|_\epsilon=I$ by \eqref{eq:coordinate-path-coset-restriction}. For odd $n$ both factors in \eqref{eq:odd-recursion} are then the identity. For even $n$, write $\ell=2j$. By \eqref{eq:loring-poly-normalization}, $e_L(I,v)=p_j^{(\ell)}$ for every $j\times j$ matrix $v$. In either case we take the constant path at $P(1,\ldots,1)$.

If $\epsilon_n=0$, then $\epsilon'\ne0$. Let $u\colonequals u_n^{(k)}$. As in \eqref{eq:induction-matrix-entries}, we take the direct sum of copies of $\gamma_{\epsilon',k}(t')$, one for each $x_n\in2^{-k}\Z$. We use the same notation for this direct sum.

For odd $n$, let $r\colonequals\gamma_{\epsilon',k}$ and let $\ell=2j$ be the size of $r(t')$. Let $p\colonequals p_j^{(\ell)}$. In the pair from dimension $n-1$ the scalar projection is $q_0^{(k)}$ for $n=3$ and $q^{(k)}$ for $n\geqslant5$. Keeping this projection fixed in \eqref{eq:odd-recursion}, we obtain
\begin{equation}\label{eq:odd-coset-homotopy-endpoint}
    \gamma_{\epsilon,k}(t')\colonequals
    \begin{cases}
        \bigl(I_\ell-p+up\bigr)
        \bigl(I_\ell+(u^*-I)r(t')\bigr), & n=3,\\
        \bigl(I_\ell+(u-I)r(t')\bigr)
        \bigl(I_\ell-p+u^*p\bigr), & n\geqslant5.
    \end{cases}
\end{equation}
By \eqref{eq:odd-recursion}, $\gamma_{\epsilon,k}(0)=\tau_k(0)|_\epsilon$. By induction, $r(1)=p$. Since $p$ commutes with $u$ and $p(I_\ell-p)=0$, we have
\begin{equation}\label{eq:odd-summand-endpoint}
    \gamma_{\epsilon,k}(1)=(I_\ell-p+up)(I_\ell-p+u^*p)=I_\ell-p+uu^*p=I_\ell.
\end{equation}

For even $n\geqslant4$, let $v\colonequals\gamma_{\epsilon',k}$ and let $\ell$ be the size of $v(t')$. By \eqref{eq:intro-even-recursion}, $\tau_k(0)|_\epsilon=e_L(u,v(0))$. With $\eta_k$ as in \eqref{eq:eta-path} for the last coordinate, let
\begin{equation}\label{eq:even-coset-contraction-path}
    \gamma_{\epsilon,k}(t')\colonequals
    \begin{cases}
        e_L\bigl(u,v(2t')\bigr), & 0\leqslant t'\leqslant1/2,\\
        \eta_k(2t'-1)\otimes I_\ell, & 1/2\leqslant t'\leqslant1.
    \end{cases}
\end{equation}
By induction, $v(1)=I_\ell$. Thus $e_L(u,v(1))=e_L(u,I_\ell)=\eta_k(0)\otimes I_\ell$, so the two formulas agree at $t'=1/2$. At $t'=1$ we obtain $p_\ell^{(2\ell)}$ by \eqref{eq:path-poly-endpoints}.

%%%%%%%%%%%

We need the estimates in \cref{lem:single-L-choice} along the paths $\tau_k$ and $\gamma_{\epsilon,k}$, with $L$ independent of $k$, $\epsilon$ and $t'$.

\begin{lemma}[Uniform quasi-projection and quasi-unitary bounds]\label{lem:uniform-path-control-choice}
Let $N\geqslant1$ be an integer, let $0<\rho<1/4$ and let $f_L,g_L,h_L$ be as in \S\,\ref{subsec:loring-element}. For all sufficiently large $L$, we have the following estimates in every dimension $1\leqslant m\leqslant N$.

For all $k\geqslant0$, $0\ne\epsilon\in\{0,1\}^m$ and $0\leqslant t'\leqslant1$, the matrices $\tau_k(t')$ and $\gamma_{\epsilon,k}(t')$ are $\rho$-quasi-projections if $m$ is even and $\rho$-quasi-unitaries if $m$ is odd.
\end{lemma}

\begin{proof}
We proceed by induction on $N$. For $N=1$, $\tau_k(t')=u_1^{(k)}(t')$ is unitary and $\gamma_{\epsilon,k}(t')=I$. Let $N\geqslant2$. We apply the inductive hypothesis with $N-1$ and $\rho/4$. We also require
\begin{equation}\label{eq:uniform-path-polynomial-choice}
\begin{aligned}
    \|h_L\|_\infty &\leqslant1,\\
    \|f_L^2+g_L^2+h_L^2-f_L\|_\infty
    +2\sqrt{2}\,\|g_Lh_L\|_\infty &<\rho/2.
\end{aligned}
\end{equation}
By \eqref{eq:loring-functions}, $\|h\|_\infty\leqslant1/2$, $f^2+g^2+h^2=f$ and $gh=0$. Thus both inequalities hold for all sufficiently large $L$ by uniform convergence.

In dimension $N$ the estimates are immediate for the constant paths. For $N\geqslant3$ we use $\tau_k$ in dimension $N-1$. If $\epsilon=(\epsilon',0)$, then $\epsilon'\ne0$ and we also use $\gamma_{\epsilon',k}$.

We tensor these matrices with the identity on the last coordinate factor. For $\tau_k$ this factor is $\ell^2(2^{-(k+1)}\Z)$, and for $\gamma_{\epsilon',k}$ it is $\ell^2(2^{-k}\Z)$. In either case we obtain a direct sum of copies of the original matrix, so the same estimates hold. The entries are Laurent polynomials in the first $N-1$ coordinate unitaries and so commute with the last coordinate unitary and its adjoint.

\begin{itemize}
\item Suppose $N$ is odd. Let $w$ be the product in \eqref{eq:odd-recursion} or \eqref{eq:odd-coset-homotopy-endpoint}. In the first case let $r=\tau_k(t')$ in dimension $N-1$ and in the second let $r=\gamma_{\epsilon',k}(t')$.

For $N=3$ the scalar projection occurs in the first factor, so we apply \eqref{eq:odd-step-q-unitarity-bounds} to $w$. For $N\geqslant5$ it occurs in the second factor, so we apply the same estimate to $w^*$. By induction,
\begin{equation}\label{eq:uniform-path-odd-induction}
    \max\{\|w^*w-I\|,\|ww^*-I\|\}\leqslant4\|r^2-r\|<4(\rho/4)=\rho.
\end{equation}

\item Suppose $N$ is even. By \cref{lem:eta-control}, $\eta_k(t')$ and $\eta_k(t')\otimes I_\ell$ are self-adjoint. By \eqref{eq:uniform-path-polynomial-choice},
\begin{equation}\label{eq:uniform-path-contraction-bound}
\begin{aligned}
    \|\eta_k(t')^2-\eta_k(t')\|&\leqslant\|f_L^2+(g_L+h_L)^2-f_L\|_\infty\\
    &\leqslant\|f_L^2+g_L^2+h_L^2-f_L\|_\infty
                 +2\|g_Lh_L\|_\infty<\rho/2.
\end{aligned}
\end{equation}
The same estimate holds for $\eta_k(t')\otimes I_\ell$. We use these estimates in \eqref{eq:two-dimensional-summand-paths} and on the second half of \eqref{eq:even-coset-contraction-path}.

For the remaining matrices we use \eqref{eq:intro-loring-polynomial} with
\begin{equation}\label{eq:even-path-induction-inputs}
    (u,v)=\begin{cases}
        \bigl(u_1^{(k)}(t'),u_2^{(k)}(t')\bigr), & \text{for }\tau_k,\quad N=2,\\
        \bigl(u_N^{(k)}(t'),\tau_k(t')\bigr), & \text{for }\tau_k,\quad N\geqslant4,\\
        \bigl(u_N^{(k)},\gamma_{\epsilon',k}(2t')\bigr), & \text{for }\gamma_{\epsilon,k},\quad N\geqslant4,\quad 0\leqslant t'\leqslant1/2.
    \end{cases}
\end{equation}
In the first case $v$ is unitary. In the last two cases we take $v$ in dimension $N-1$, so $v$ is a $(\rho/4)$-quasi-unitary by induction.

We take $\delta=\rho/4$ in \eqref{eq:quantitative-loring-estimate}. Since $\sqrt{1+\rho/4}<\sqrt{2}$, it follows from \eqref{eq:uniform-path-polynomial-choice} that
\begin{equation}\label{eq:uniform-path-even-induction}
\begin{aligned}
    \|e_L(u,v)^2-e_L(u,v)\|
    &\leqslant\|f_L^2+g_L^2+h_L^2-f_L\|_\infty\\
    &\quad+2\sqrt{2}\,\|g_Lh_L\|_\infty+\rho/4\\
    &<\rho/2+\rho/4<\rho.
\end{aligned}
\end{equation}
The matrix $e_L(u,v)$ is self-adjoint by \cref{lem:quantitative-loring-estimate}.\qedhere
\end{itemize}
\end{proof}

\begin{lemma}\label{lem:other-blocks}
Let $\ell$ be the matrix size in dimension $n$. For even $n$ we have $P(1,\ldots,1)=p_j^{(\ell)}$ with $\ell=2j$, and for odd $n$ we have $P(1,\ldots,1)=I_\ell$. For every $\epsilon\ne0$ and $0\leqslant t'\leqslant1$,
\begin{equation}\label{eq:coset-scalar}
    \pi_\ell(\gamma_{\epsilon,k}(t'))=\gamma_{\epsilon,k}(1)=P(1,\ldots,1).
\end{equation}
\end{lemma}

\begin{proof}
By construction, $\gamma_{\epsilon,k}(1)=P(1,\ldots,1)$. Thus it suffices to compute the scalar part for the nonconstant paths. Since $\pi(u_n^{(k)})=1$, both factors in \eqref{eq:odd-coset-homotopy-endpoint} have scalar part $I_\ell$.

For $n=2$ we apply \cref{lem:eta-control} to \eqref{eq:two-dimensional-summand-paths}. For even $n\geqslant4$ let $u$ and $v$ be as in \eqref{eq:even-coset-contraction-path}, so that $v(t')$ has size $j$. By \eqref{eq:loring-poly-normalization} and \cref{lem:eta-control},
\begin{equation}\label{eq:summand-scalar-values}
\begin{aligned}
    \pi_{2j}\bigl(e_L(u,v(2t'))\bigr)
    &=e_L\bigl(1,\pi_j(v(2t'))\bigr)=p_j^{(2j)}, &&0\leqslant t'\leqslant1/2,\\
    \pi_{2j}\bigl(\eta_k(2t'-1)\otimes I_j\bigr)
    &=p_1^{(2)}\otimes I_j=p_j^{(2j)}, &&1/2\leqslant t'\leqslant1.
\end{aligned}
\end{equation}
\end{proof}

\begin{lemma}\label{lem:summand-estimates}
Let $C_0$ be as in \eqref{eq:dyadic-propagation-constant}. For $k\geqslant0$, $0\ne\epsilon\in\{0,1\}^n$ and $0\leqslant t'\leqslant1$, we have
\begin{equation}\label{eq:coset-homotopy-propagation}
    \operatorname{prop}\bigl(\tau_0(t')-P(1,\ldots,1)\bigr)\leqslant C_0,\qquad
    \operatorname{prop}\bigl(\gamma_{\epsilon,k}(t')-P(1,\ldots,1)\bigr)\leqslant C_0\,2^{-k}.
\end{equation}
Each $\gamma_{\epsilon,k}$ is piecewise smooth, and
\begin{equation}\label{eq:summand-dilation}
    \gamma_{\epsilon,k}(t')=W^k\gamma_{\epsilon,0}(t')W^{-k}.
\end{equation}
\end{lemma}

\begin{proof}
We first take $k=0$. Let $u$ be either $u_i^{(0)}$ on $H^{(0)}$ or $u_i^{(0)}(t')$ on $H^{(1)}$. By \eqref{eq:scale-shift-prop}, \eqref{eq:omegaik-control} and \eqref{eq:prop-prop}, $u$ and $u^*$ have propagation at most $1$.

We proceed by induction on $n$. For the constant paths we have $\gamma_{\epsilon,0}(t')-P(1,\ldots,1)=0$. For $n=1$ we only consider $\tau_0(t')=u_1^{(0)}(t')$, which has propagation at most $1$. For the inductive step, suppose that in dimension $n-1$ both $\tau_0(t')$ and $\gamma_{\epsilon',0}(t')$ have propagation at most $r$ for all $t'\in[0,1]$ and all $\epsilon'\ne0$. As in \eqref{eq:induction-matrix-entries}, we take a direct sum of copies of each operator, one for each value of the last coordinate. Thus each direct sum has propagation at most $r$.

\begin{itemize}
\item Suppose $n\geqslant3$ is odd. We expand the products in \eqref{eq:odd-recursion} and \eqref{eq:odd-coset-homotopy-endpoint} as in \eqref{eq:odd-step-propagation-expansion}, with $u=u_n^{(0)}(t')$ and $u=u_n^{(0)}$, respectively. One of $q,q_0$ is a scalar projection. The other is $\tau_0(t')$ or $\gamma_{\epsilon',0}(t')$ in dimension $n-1$. Thus $\operatorname{prop}(q_0q)\leqslant r$.

Since $(u-I)$, $(u^*-I)$ and $(2I-u-u^*)$ have propagation at most $1$, we obtain
\begin{equation}\label{eq:summand-odd-propagation}
\begin{aligned}
    &\operatorname{prop}\bigl((u-I)q_0+(u^*-I)q+(2I-u-u^*)q_0q\bigr)\\
    &\qquad\leqslant1+\max\{\operatorname{prop}(q_0),\operatorname{prop}(q),\operatorname{prop}(q_0q)\}
    \leqslant1+r.
\end{aligned}
\end{equation}

\item Suppose $n$ is even. We take $N=n$ and $k=0$ in \eqref{eq:even-path-induction-inputs}. In each case $\operatorname{prop}(v)\leqslant r$, with $r=1$ for $n=2$. By \eqref{eq:polynomial-propagation}, the diagonal entries of $e_L(u,v)$ have propagation at most $L$. For the $(1,2)$-entry we have
\begin{equation}\label{eq:summand-even-propagation}
\begin{aligned}
\operatorname{prop}\bigl(g_L(u)+h_L(u)v\bigr)
    &\leqslant\max\bigl\{\operatorname{prop}(g_L(u)),\operatorname{prop}(h_L(u))+\operatorname{prop}(v)\bigr\}\\
    &\leqslant L+r.
\end{aligned}
\end{equation}
The $(2,1)$-entry is its adjoint. Thus $\operatorname{prop}(e_L(u,v))\leqslant L+r$ by \eqref{eq:matrix-propagation}. By \cref{lem:eta-control} and \eqref{eq:unitization-propagation}, $\eta_0(t')$ and $\eta_0(t')\otimes I_\ell$ have propagation at most $L$.
\end{itemize}

We add at most $1$ in each odd dimension and at most $L$ in each even dimension. Since $P(1,\ldots,1)$ has propagation zero, we obtain
\begin{equation}\label{eq:summand-degree-bound}
    \max\{\operatorname{prop}(\tau_0(t')-P(1,\ldots,1)),\operatorname{prop}(\gamma_{\epsilon,0}(t')-P(1,\ldots,1))\}
    \leqslant\lceil n/2\rceil+L\lfloor n/2\rfloor=C_0.
\end{equation}

By \eqref{eq:laurent-polynomial-paths}, \eqref{eq:odd-coset-homotopy-endpoint} and \eqref{eq:even-coset-contraction-path}, the entries of $\gamma_{\epsilon,k}(t')$ are Laurent polynomials in $u_1^{(k)},\ldots,u_n^{(k)}$. Their coefficients are independent of $k$ and are smooth functions of $t'$ on each of finitely many closed subintervals covering $[0,1]$. Thus $\gamma_{\epsilon,k}$ is piecewise smooth, and we obtain \eqref{eq:summand-dilation} by \eqref{eq:dilation-polynomial}. Since $W^kP(1,\ldots,1)W^{-k}=P(1,\ldots,1)$, we apply \eqref{eq:dilation-propagation} to $\gamma_{\epsilon,0}(t')-P(1,\ldots,1)$ to obtain \eqref{eq:coset-homotopy-propagation}.
\end{proof}

%%%%%%%%%%%%%%%%%%%%%%%%%%%%%%%%%%%%%%%

\subsubsection{A path between the two lattice representatives}
\label{subsec:bk-path}

On each summand with $\epsilon\ne0$, we join $P(1,\ldots,1)$ to $\tau_k(0)|_\epsilon$ by reversing the path $\gamma_{\epsilon,k}$.

\begin{construction}\label{constr:bk}
For $0\leqslant t'\leqslant1/2$, let
\begin{equation}\label{eq:bk-first-half}
    b_k(t')\colonequals
\underbrace{\left.\tau_k(0)\right|_{H^{(k)}}}_{\epsilon=0}
\oplus\bigoplus_{\epsilon\ne0}\gamma_{\epsilon,k}(1-2t')
\end{equation}
with respect to \eqref{eq:H-block-decomp}. Since $\gamma_{\epsilon,k}(0)=\tau_k(0)|_\epsilon$ for $\epsilon\ne0$, we have
\begin{equation}\label{eq:refinement-path-midpoint}
    b_k\left(\frac12\right)=\bigoplus_{\epsilon\in\{0,1\}^n}\left.\tau_k(0)\right|_\epsilon
    =\tau_k(0).
\end{equation}

For $1/2\leqslant t'\leqslant1$, let
\begin{equation}\label{eq:bk-second-half}
    b_k(t')\colonequals\tau_k(2t'-1).
\end{equation}
By \eqref{eq:tau-endpoint-pair} and \cref{lem:other-blocks}, $b_k(0)$ acts by the representative on $H^{(k)}$ and by $P(1,\ldots,1)$ on its orthogonal complement. At $t'=1$ we obtain the representative on $H^{(k+1)}$.
\end{construction}

\begin{example}[Dimension two]\label{ex:R2-bk-explicit}
We order the summands as in \eqref{eq:two-dimensional-substitution-blocks}. On the first half of the interval only the second summand varies. We have
\begin{equation}\label{eq:two-dimensional-refinement-first-half}
b_k(t')=e_L(u_1^{(k)},u_2^{(k)})\oplus\underbrace{\eta_k(1-2t')}_{\epsilon=(0,1)}\oplus p_1^{(2)}\oplus p_1^{(2)},\qquad 0\leqslant t'\leqslant1/2,
\end{equation}
and
\begin{equation}\label{eq:two-dimensional-refinement-second-half}
    b_k(t')=e_L\bigl(u_1^{(k)}(2t'-1),u_2^{(k)}(2t'-1)\bigr),
    \qquad 1/2\leqslant t'\leqslant1.
\end{equation}
\end{example}

\begin{proposition}\label{prop:bk-control}
Let $0<\rho<1/4$ and choose $L$ as in \cref{lem:uniform-path-control-choice} with $N=n$. Let $C_0$ be as in \eqref{eq:dyadic-propagation-constant}. For every $k\geqslant0$ the path $b_k$ is piecewise smooth. For $0\leqslant t'\leqslant1$ we have
\begin{equation}\label{eq:bk-roe-algebra}
    b_k(t')-P(1,\ldots,1)\in M_\ell(C^*(2^{-(k+1)}\Z^n)),\qquad
    \operatorname{prop}(b_k(t')-P(1,\ldots,1))\leqslant C_0\,2^{-k}.
\end{equation}
Moreover, $b_k(t')$ is a $\rho$-quasi-projection for even $n$ and a $\rho$-quasi-unitary for odd $n$.
\end{proposition}

\begin{proof}
For $0\leqslant t'\leqslant1/2$, we subtract $P(1,\ldots,1)$ on each summand of \eqref{eq:bk-first-half}. By \eqref{eq:tau-endpoint-pair} and \cref{lem:scale-recursive-propagation,lem:other-blocks}, each difference belongs to $M_\ell(C^*(2^{-k}\Z^n))$. We translate each difference to the corresponding coset in \eqref{eq:dyadic-lattice-coset-decomposition} and extend it by zero. This preserves local compactness and propagation. Thus $b_k(t')-P(1,\ldots,1)\in M_\ell(C^*(2^{-(k+1)}\Z^n))$.

For $1/2\leqslant t'\leqslant1$, we have $b_k(t')=\tau_k(2t'-1)$. Since $(u_i^{(k)}(2t'-1)-I)\in C^*(2^{-(k+1)}\Z^n)$ for each $i$, we have $\pi_\ell(b_k(t'))=P(1,\ldots,1)$ by \eqref{eq:substitution-at-shifts}.

On the second half of the interval the norm estimates follow from \cref{lem:uniform-path-control-choice}. On the first half we use the same lemma and the fact that $\tau_k(0)$ is block diagonal with respect to \eqref{eq:H-block-decomp}. For even $n$, $b_k(t')$ is self-adjoint and
\begin{equation}\label{eq:bk-first-norm}
\begin{aligned}
    \|b_k(t')^2-b_k(t')\|&=\max\Bigl\{\bigl\|\left.(\tau_k(0)^2-\tau_k(0))\right|_{H^{(k)}}\bigr\|,\\
&\qquad\max_{\epsilon\ne0}\|\gamma_{\epsilon,k}(1-2t')^2-\gamma_{\epsilon,k}(1-2t')\|\Bigr\}<\rho.
\end{aligned}
\end{equation}
For odd $n$ we obtain the two inequalities in \eqref{eq:quasi-unitary-inequalities} in the same way.

By \cref{lem:summand-estimates} and \eqref{eq:shift-path-linear-combination}, $b_k$ has finitely many pieces, each smooth up to its endpoints. The two formulas for $b_k$ agree at $t'=1/2$ by \eqref{eq:refinement-path-midpoint}.

By \eqref{eq:coset-homotopy-propagation}, $\tau_0(t')-P(1,\ldots,1)$ and $\gamma_{\epsilon,0}(t')-P(1,\ldots,1)$ have propagation at most $C_0$. The same holds for the restriction of $\tau_0(0)-P(1,\ldots,1)$ to $H^{(0)}$. Thus $\operatorname{prop}(b_0(t')-P(1,\ldots,1))\leqslant C_0$ for all $t'\in[0,1]$.

For $x\in\Z^n$ and $\epsilon\in\{0,1\}^n$ we have
\begin{equation}\label{eq:dilation-coset-point}
    2^{-k}(x+\epsilon/2)=2^{-k}x+2^{-(k+1)}\epsilon.
\end{equation}
Thus $W^k$ maps the summand indexed by $\epsilon$ in $H^{(1)}$ onto the summand with the same index in $H^{(k+1)}$.

By \eqref{eq:coordinate-path-coset-restriction} and \eqref{eq:dyadic-dilation-unitary-conjugacy}, we have $W^ku_i^{(0)}(0)W^{-k}=u_i^{(k)}(0)$ on each summand. At $t'=1$, dilation by $2^{-k}$ takes the backward shift by $1/2$ in the $i$th coordinate to the backward shift by $2^{-(k+1)}$. Thus $W^ku_i^{(0)}(1)W^{-k}=u_i^{(k)}(1)$. Since the coefficients in \eqref{eq:shift-path-linear-combination} sum to $1$, we obtain by \eqref{eq:dyadic-unitary-path} and \eqref{eq:substitution-at-shifts}
\begin{equation}\label{eq:dilated-shift-path}
\begin{aligned}
    W^ku_i^{(0)}(t')W^{-k}
    &=\frac{1+e^{\pi\mathrm{i}t'}}{2}u_i^{(k)}(0)+\frac{1-e^{\pi\mathrm{i}t'}}{2}u_i^{(k)}(1)
    =u_i^{(k)}(t'),\\
    W^k\tau_0(t')W^{-k}&=\tau_k(t').
\end{aligned}
\end{equation}

In \eqref{eq:bk-first-half} we use \eqref{eq:dilated-shift-path} at $0$ on the first summand and \eqref{eq:summand-dilation} on the other summands. In \eqref{eq:bk-second-half} we use \eqref{eq:dilated-shift-path} at $2t'-1$. Using $W^kP(1,\ldots,1)W^{-k}=P(1,\ldots,1)$ and \eqref{eq:dilation-propagation}, we obtain for $0\leqslant t'\leqslant1$
\begin{equation}\label{eq:fine-dilation}
\begin{aligned}
    b_k(t')&=W^kb_0(t')W^{-k},\\
    \operatorname{prop}(b_k(t')-P(1,\ldots,1))&=2^{-k}\operatorname{prop}(b_0(t')-P(1,\ldots,1))\leqslant C_0\,2^{-k}.
\end{aligned}
\end{equation}
\end{proof}

%%%%%%%%%%%%%%%%%%%%%%%%%%%%%%%%%%%%%%%

\subsection{Concatenation of the paths on \texorpdfstring{$H_{\R^n}$}{the fixed Hilbert space}}
\label{subsec:ak-path}

Recall from \cref{prop:bk-control} that $P(1,\ldots,1)$ is the scalar part of $b_k(t')$. By \cref{constr:bk},
\begin{equation}\label{eq:successive-lattice-endpoints}
    b_{k+1}(0)=b_k(1)\oplus P(1,\ldots,1),
\end{equation}
where $P(1,\ldots,1)$ acts on the orthogonal complement of $H^{(k+1)}$ in $H^{(k+2)}$.

To concatenate the paths, we extend each $b_k(t')$ by $P(1,\ldots,1)$ to $H_{\R^n}$. On $(H^{(j)})^{\oplus\ell}$ we also write $V_j$ for the direct sum of $\ell$ copies of $V_j$. For $k\geqslant0$ and $0\leqslant t'\leqslant1$, let
\begin{equation}\label{eq:ak-path}
    a_k(t')\colonequals P(1,\ldots,1)+V_{k+1}\bigl(b_k(t')-P(1,\ldots,1)\bigr)V_{k+1}^*.
\end{equation}

\begin{proposition}\label{prop:ak-control}
Let $0<\rho<1/4$ and choose $L$ as in \cref{lem:uniform-path-control-choice} with $N=n$. For each $k\geqslant0$, the path $a_k$ is piecewise smooth and
\begin{equation}\label{eq:ak-endpoints}
    a_k(1)=a_{k+1}(0).
\end{equation}
For all $t'\in[0,1]$ we have
\begin{equation}\label{eq:embedded-refinement-path-propagation}
    \operatorname{prop}\bigl(a_k(t')-P(1,\ldots,1)\bigr)\leqslant C_0\,2^{-k},
\end{equation}
where $C_0$ is as in \eqref{eq:dyadic-propagation-constant}. Moreover, $a_k(t')$ is a $\rho$-quasi-projection for even $n$ and a $\rho$-quasi-unitary for odd $n$. There is a constant $s_0>0$, independent of $k$, such that $\|a_k'(t')\|\leqslant s_0$ on each smooth piece.
\end{proposition}

\begin{proof}
By \eqref{eq:successive-lattice-endpoints} and \eqref{eq:dyadic-inclusion-image}, we have
\begin{equation}\label{eq:concatenation-endpoint}
\begin{aligned}
    a_{k+1}(0)-P(1,\ldots,1)&=V_{k+2}\bigl((b_k(1)-P(1,\ldots,1))\oplus0\bigr)V_{k+2}^*\\
    &=V_{k+1}\bigl(b_k(1)-P(1,\ldots,1)\bigr)V_{k+1}^*=a_k(1)-P(1,\ldots,1).
\end{aligned}
\end{equation}

Since $2^{-(k+1)}\Z^n$ is closed and discrete in $\R^n$, we have as in \eqref{eq:lattice-inclusion-compression}
\begin{equation}\label{eq:embedded-propagation}
    \operatorname{prop}(a_k(t')-P(1,\ldots,1))
    =\operatorname{prop}(b_k(t')-P(1,\ldots,1))
    \overset{\eqref{eq:bk-roe-algebra}}{\leqslant}C_0\,2^{-k}.
\end{equation}

By \eqref{eq:ak-path}, $a_k(t')=b_k(t')\oplus P(1,\ldots,1)$. For even $n$ both summands are self-adjoint and $P(1,\ldots,1)^2=P(1,\ldots,1)$. For odd $n$ we have $P(1,\ldots,1)=I_\ell$. Thus
\begin{equation}\label{eq:embedded-defects}
\begin{aligned}
    a_k(t')^2-a_k(t')&=\bigl(b_k(t')^2-b_k(t')\bigr)\oplus0 &&(n\text{ even}),\\
    a_k(t')^*a_k(t')-I_\ell&=\bigl(b_k(t')^*b_k(t')-I_\ell\bigr)\oplus0 &&(n\text{ odd}),\\
    a_k(t')a_k(t')^*-I_\ell&=\bigl(b_k(t')b_k(t')^*-I_\ell\bigr)\oplus0 &&(n\text{ odd}).
\end{aligned}
\end{equation}
In each case the norm is less than $\rho$ by \cref{prop:bk-control}.

By \eqref{eq:fine-dilation} and \eqref{eq:dyadic-dilation} with $j=1$,
\begin{equation}\label{eq:extended-dilation}
\begin{aligned}
    a_k(t')-P(1,\ldots,1)&=V_{k+1}W^k\bigl(b_0(t')-P(1,\ldots,1)\bigr)W^{-k}V_{k+1}^*\\
    &=W^kV_1\bigl(b_0(t')-P(1,\ldots,1)\bigr)V_1^*W^{-k}\\
    &=W^k\bigl(a_0(t')-P(1,\ldots,1)\bigr)W^{-k}.
\end{aligned}
\end{equation}
By \cref{prop:bk-control}, $b_0$ has finitely many pieces, each smooth up to its endpoints. Let $s_0>0$ be an upper bound for $\|b_0'(t')\|$ on these pieces. By \eqref{eq:ak-path} and \eqref{eq:extended-dilation}, each $a_k$ is smooth on the same pieces. Since $V_1$ is an isometry, we obtain by \eqref{eq:dilation-derivative}

\begin{equation}\label{eq:embedded-derivative}
\|a_k'(t')\|=\|a_0'(t')\|=\|V_1b_0'(t')V_1^*\|=\|b_0'(t')\|\leqslant s_0.
\end{equation}
\end{proof}

%%%%%%%%%%%%%%%%%

\subsubsection{The paths on \texorpdfstring{$[0,\infty)$}{the half-line}}
\label{subsec:global-localization-reps}

\begin{construction}\label{constr:global-representatives}
Let $0<\rho<1/4$ and let $f_L,g_L,h_L$ be as in \S\,\ref{subsec:loring-element}. Choose $L$ as in \cref{thm:roe-generators} and \cref{lem:uniform-path-control-choice} with $N=n$.

For the nonconstant matrix Laurent polynomial $P$, we concatenate the paths $a_k$. For each integer $k\geqslant0$, let
\begin{equation}\label{eq:concatenation}
    a(k+t')\colonequals a_k(t')=b_k(t')\oplus P(1,\ldots,1),
    \qquad 0\leqslant t'\leqslant1,
\end{equation}
where $P(1,\ldots,1)$ acts on the orthogonal complement of $(H^{(k+1)})^{\oplus\ell}$ in $H_{\R^n}^{\oplus\ell}$. By \eqref{eq:ak-endpoints}, $a$ is well-defined and continuous.

For even $n$, let $\ell=2j$ be the matrix size. We take the constant path at $p_j^{(\ell)}$ for the scalar projection. In the order of \eqref{eq:common-degree-ordered-pairs}, let
\begin{equation}\label{eq:localization-pairs}
    \bigl(q_L(t),q_{0,L}(t)\bigr)\colonequals
    \begin{cases}
        \bigl(a(t),p_1^{(2)}\bigr), & n=2,\\
        \bigl(p_j^{(\ell)},a(t)\bigr), & n\geqslant4\text{ even}.
    \end{cases}
\end{equation}
For odd $n$, let $u_{\beta_n,L}(t)\colonequals a(t)$.
\end{construction}

\begin{proposition}\label{prop:localization-algebra-belongs}
The functions in \cref{constr:global-representatives} are bounded and uniformly norm-continuous. Moreover,
\begin{equation}\label{eq:even-localization-algebra-membership}
    q_L-p_j^{(\ell)},\quad q_{0,L}-p_j^{(\ell)}
    \in M_\ell(C_L^*(\R^n))
    \qquad (n\text{ even}),
\end{equation}
and
\begin{equation}\label{eq:odd-localization-algebra-membership}
    u_{\beta_n,L}-I_\ell\in M_\ell(C_L^*(\R^n))
    \qquad (n\text{ odd}).
\end{equation}
\end{proposition}

\begin{proof}
Let $k\geqslant0$ be an integer. Since $W^kP(1,\ldots,1)W^{-k}=P(1,\ldots,1)$, it follows from \eqref{eq:extended-dilation} and \eqref{eq:concatenation} that
\begin{equation}\label{eq:global-path}
    a(k+t')=a_k(t')=W^ka_0(t')W^{-k}=W^ka(t')W^{-k},\qquad 0\leqslant t'\leqslant1.
\end{equation}
In particular, $\|a\|_\infty=\max_{0\leqslant t'\leqslant1}\|a(t')\|$.

Let $0\leqslant s<t$. By \cref{prop:ak-control}, we can choose a partition $s=t_0<\cdots<t_m=t$ such that $a$ is smooth on each subinterval up to its endpoints. By \eqref{eq:embedded-derivative},
\begin{equation}\label{eq:global-uniform-continuity}
    \|a(t)-a(s)\|\leqslant\sum_{i=1}^m\|a(t_i)-a(t_{i-1})\|\leqslant s_0\sum_{i=1}^m(t_i-t_{i-1}) =s_0(t-s).
\end{equation}
Thus $a$ is uniformly norm-continuous on $[0,\infty)$.

By \eqref{eq:ak-path}, \eqref{eq:bk-roe-algebra} and \eqref{eq:dyadic-inclusion-roe-algebras},
\begin{equation}\label{eq:global-roe-algebra}
    a(k+t')-P(1,\ldots,1)=V_{k+1}\bigl(b_k(t')-P(1,\ldots,1)\bigr)V_{k+1}^*\in M_\ell(C^*(\R^n)).
\end{equation}
Thus $a(t)-P(1,\ldots,1)$ is locally compact for every $t\geqslant0$. For $t\in[k,k+1]$ we have $\operatorname{prop}(a(t)-P(1,\ldots,1))\leqslant C_0\,2^{-k}$ by \eqref{eq:embedded-refinement-path-propagation}. Hence $a-P(1,\ldots,1)\in M_\ell(C_L^*(\R^n))$ by \cref{def:localization-algebra}. For even $n$ the other difference in \eqref{eq:even-localization-algebra-membership} is zero.
\end{proof}

%%%%%%%%%%%%%%%%%

\subsubsection{The classes in \texorpdfstring{$K_*(C_L^*(\R^n))$}{the K-theory of the localization algebra}}
\label{subsec:localization-functional-calculus}

We now verify the quasi-projection and quasi-unitary inequalities in the supremum norm with the same $\rho$ as in \cref{prop:ak-control}.

\begin{lemma}\label{lem:localization-functional-calculus}
In $M_\ell(C_L^*(\R^n)^+)$ the paths in \cref{constr:global-representatives} are $\rho$-quasi-projections for even $n$ and $\rho$-quasi-unitaries for odd $n$.
\end{lemma}

\begin{proof}
By \cref{prop:localization-algebra-belongs}, each path belongs to $M_\ell(C_L^*(\R^n)^+)$.

For even $n$ the constant path is a projection and $a$ is self-adjoint. By \eqref{eq:global-path} and unitary invariance of the norm,
\begin{equation}\label{eq:localization-even-maximum}
    \|a^2-a\|
    =\sup_{t\geqslant0}\|a(t)^2-a(t)\|
    =\max_{0\leqslant t'\leqslant1}\|a(t')^2-a(t')\|<\rho.
\end{equation}
Since $a$ is continuous on $[0,1]$, the supremum is attained. The strict inequality follows from \cref{prop:ak-control}. For odd $n$ we obtain in the same way
\begin{equation}\label{eq:localization-odd-maxima}
\begin{aligned}
    \|a^*a-I_\ell\|&=\max_{0\leqslant t'\leqslant1}\|a(t')^*a(t')-I_\ell\|<\rho,\\
    \|aa^*-I_\ell\|&=\max_{0\leqslant t'\leqslant1}\|a(t')a(t')^*-I_\ell\|<\rho.
\end{aligned}
\end{equation}
\end{proof}

For even $n$, $q_L$ and $q_{0,L}$ have the same scalar part $p_j^{(\ell)}$. As in \eqref{eq:pair-in-k-zero}, we write
\begin{equation}\label{eq:tilde-beta-even}
    \widetilde{\beta}_n\colonequals[\chi(q_L)]-[\chi(q_{0,L})]
    \in K_0(C_L^*(\R^n)).
\end{equation}
For odd $n$, $u_{\beta_n,L}$ is invertible by \eqref{eq:quasi-unitary-inverse} and has scalar part $I_\ell$. We write
\begin{equation}\label{eq:tilde-beta-odd}
    \widetilde{\beta}_n\colonequals[u_{\beta_n,L}]
    \in K_1(C_L^*(\R^n)).
\end{equation}

%%%%%%%%%%%%%%%%%%%%%%%%%%%%%%%%%%%%%%%%%%%%%%%%%%

\subsection{Evaluation of the paths at zero}
\label{subsec:localization-generator-theorem}

By \eqref{eq:euclidean-evaluation-isomorphism}, $\widetilde{\beta}_n$ is determined by its image under evaluation at zero.

\begin{theorem}\label{thm:localization-generators}
Let $n\geqslant1$ and $0<\rho<1/4$. Choose the sequences $f_L,g_L,h_L$ and the integer $L$ as in \cref{constr:global-representatives}. Let $P$ be any of the $\ell\times\ell$ matrix Laurent polynomials in \cref{thm:roe-generators} for $m=n$. Let $a$ be the corresponding path.

The path $a$ is bounded, uniformly norm-continuous and piecewise smooth, and $a-P(1,\ldots,1)\in M_\ell(C_L^*(\R^n))$. Moreover, $a$ is a $\rho$-quasi-projection for even $n$ and a $\rho$-quasi-unitary for odd $n$. For every integer $k\geqslant0$, we have
\begin{equation}\label{eq:integer-values}
    a(k)-P(1,\ldots,1)=V_k\bigl(P(u_1^{(k)},\ldots,u_n^{(k)})-P(1,\ldots,1)\bigr)V_k^*.
\end{equation}
For $0\leqslant t'\leqslant1$, we have
\begin{equation}\label{eq:intro-localization-propagation}
\begin{aligned}
    a(k+t')&=W^ka(t')W^{-k},\\
\operatorname{prop}\bigl(a(k+t')-P(1,\ldots,1)\bigr)&\leqslant\bigl(\lceil n/2\rceil+L\lfloor n/2\rfloor\bigr)2^{-k}.
\end{aligned}
\end{equation}
There is a constant $s_0>0$, independent of $k$, such that $\|a'(t)\|\leqslant s_0$ on each smooth piece.

The class $\widetilde{\beta}_n$ in \eqref{eq:tilde-beta-even} or \eqref{eq:tilde-beta-odd} generates $K_{n\bmod 2}(C_L^*(\R^n))$. We have
\begin{equation}\label{eq:evaluation-of-localization-generator}
    (\operatorname{ev}_0)_*\widetilde{\beta}_n=(i_n)_*\beta_n,\qquad
    \widetilde{\beta}_n=\varepsilon_n\operatorname{Ind}_L(D_n),
\end{equation}
where $\varepsilon_n$ is the sign in \eqref{eq:lattice-dirac-index}.
\end{theorem}

\begin{proof}
By \cref{prop:localization-algebra-belongs}, $a$ is bounded and uniformly norm-continuous, with $a-P(1,\ldots,1)\in M_\ell(C_L^*(\R^n))$. The norm estimates follow from \cref{lem:localization-functional-calculus}.

If $P$ is constant, then $a(t)=P(1,\ldots,1)$ for all $t\geqslant0$, so \eqref{eq:integer-values} and \eqref{eq:intro-localization-propagation} hold and $a'(t)=0$. For nonconstant $P$, $a$ is piecewise smooth and $\|a'(t)\|\leqslant s_0$ on each smooth piece by \cref{prop:ak-control}. We obtain \eqref{eq:intro-localization-propagation} from \eqref{eq:global-path}, \eqref{eq:embedded-refinement-path-propagation} and \eqref{eq:dyadic-propagation-constant}.

Since $V_{k+1}|_{H^{(k)}}=V_k$, we obtain from \eqref{eq:concatenation}, \eqref{eq:ak-path} and \cref{constr:bk}
\begin{equation}\label{eq:integer-values-calculation}
\begin{aligned}
    a(k)-P(1,\ldots,1)&=a_k(0)-P(1,\ldots,1)\\
    &=V_{k+1}\bigl(b_k(0)-P(1,\ldots,1)\bigr)V_{k+1}^*\\
    &=V_{k+1}\bigl((P(u_1^{(k)},\ldots,u_n^{(k)})-P(1,\ldots,1))\oplus0\bigr)V_{k+1}^*\\
    &=V_k\bigl(P(u_1^{(k)},\ldots,u_n^{(k)})-P(1,\ldots,1)\bigr)V_k^*.
\end{aligned}
\end{equation}

Recall that the homomorphism in \eqref{eq:dyadic-inclusion-roe-algebras} for $k=0$ induces $(i_n)_*$ on $K$-theory. On matrices over the unitizations we have the unital $*$-homomorphism
\begin{equation}\label{eq:unital-lattice-inclusion}
\begin{aligned}
    M_\ell(C^*(\Z^n)^+)&\longrightarrow M_\ell(C^*(\R^n)^+),\\
    B&\longmapsto \pi_\ell(B)+V_0\bigl(B-\pi_\ell(B)\bigr)V_0^*.
\end{aligned}
\end{equation}
For any $P$ as in the statement, let $B=P(u_1,\ldots,u_n)$. Then $\pi_\ell(B)=P(1,\ldots,1)$. By \eqref{eq:integer-values} with $k=0$, the image of $B$ is $a(0)$.

For even $n$, let $(q^{(0)},q_0^{(0)})$ be the ordered pair on $\Z^n$. By \cref{lem:localization-functional-calculus}, $\chi$ is continuous on the spectra of $q_L$ and $q_{0,L}$. The unital extension of evaluation at zero and the homomorphism in \eqref{eq:unital-lattice-inclusion} commute with continuous functional calculus. Thus by \eqref{eq:tilde-beta-even},
\begin{equation}\label{eq:evaluation-even-pair}
\begin{aligned}
    (\operatorname{ev}_0)_*\widetilde{\beta}_n
    &=[\chi(q_L(0))]-[\chi(q_{0,L}(0))]\\
    &=(i_n)_*\bigl([\chi(q^{(0)})]-[\chi(q_0^{(0)})]\bigr).
\end{aligned}
\end{equation}
For odd $n$, by \eqref{eq:tilde-beta-odd} we have
\begin{equation}\label{eq:evaluation-odd-unitary}
    (\operatorname{ev}_0)_*\widetilde{\beta}_n=[u_{\beta_n,L}(0)]=(i_n)_*[u_{\beta_n,L}^{(0)}].
\end{equation}

In both cases the class in $K_{n\bmod 2}(C^*(\Z^n))$ is $\beta_n$ by \eqref{eq:even-induction-data} and \eqref{eq:odd-induction-data}. Thus by \eqref{eq:lattice-dirac-index} and \eqref{eq:dirac-evaluation},
\begin{equation}\label{eq:local-dirac-index-comparison}
    (\operatorname{ev}_0)_*\widetilde{\beta}_n
=(i_n)_*\beta_n
=\varepsilon_n\operatorname{Ind}(D_n)
=(\operatorname{ev}_0)_*\bigl(\varepsilon_n\operatorname{Ind}_L(D_n)\bigr).
\end{equation}
By \cref{thm:roe-generators}, $(i_n)_*\beta_n$ generates $K_{n\bmod 2}(C^*(\R^n))$. Since $(\operatorname{ev}_0)_*$ is an isomorphism by \eqref{eq:euclidean-evaluation-isomorphism}, $\widetilde{\beta}_n$ generates $K_{n\bmod 2}(C_L^*(\R^n))$ and $\widetilde{\beta}_n=\varepsilon_n\operatorname{Ind}_L(D_n)$. By \cref{prop:independence-of-L} and injectivity of $(\operatorname{ev}_0)_*$, $\widetilde{\beta}_n$ is independent of the choices in \cref{constr:global-representatives}.
\end{proof}

By \eqref{eq:integer-values}, $a(k)$ acts by $P(u_1^{(k)},\ldots,u_n^{(k)})$ on $(H^{(k)})^{\oplus\ell}$ and by $P(1,\ldots,1)$ on its orthogonal complement. This proves \cref{thm:intro-localization-representatives}.

%%%%%%%%%%%%%%%%%%%%%%%%%%%%%%%%%%%%%%%

\bibliographystyle{amsplain}
\bibliography{references}

@article {Adams2001,
    AUTHOR = {Adams, David H.},
     TITLE = {On the continuum limit of fermionic topological charge in lattice gauge theory},
   JOURNAL = {J. Math. Phys.},
  FJOURNAL = {Journal of Mathematical Physics},
    VOLUME = {42},
      YEAR = {2001},
    NUMBER = {12},
     PAGES = {5522--5533},
      ISSN = {0022-2488,1089-7658},
   MRCLASS = {81T27 (58J30 58J90 81T13 81T25)},
  MRNUMBER = {1866670},
       DOI = {10.1063/1.1415087},
       URL = {https://doi.org/10.1063/1.1415087},
}

@article {AokiEtAl2026,
    AUTHOR = {Aoki, Shoto and Fukaya, Hidenori and Furuta, Mikio and Matsuo, Shinichiroh and Onogi, Tetsuya and Yamaguchi, Satoshi},
     TITLE = {The index of lattice {D}irac operators and {$K$}-theory},
   JOURNAL = {Lett. Math. Phys.},
  FJOURNAL = {Letters in Mathematical Physics},
    VOLUME = {116},
      YEAR = {2026},
    NUMBER = {3},
     PAGES = {Paper No. 57, 59},
      ISSN = {0377-9017,1573-0530},
   MRCLASS = {19K56 (81Q35)},
  MRNUMBER = {5076866},
       DOI = {10.1007/s11005-026-02080-w},
       URL = {https://doi.org/10.1007/s11005-026-02080-w},
}

@article {CorneanGardeJensen2022,
    AUTHOR = {Cornean, Horia and Garde, Henrik and Jensen, Arne},
     TITLE = {Discrete approximations to {D}irac operators and norm resolvent convergence},
   JOURNAL = {J. Spectr. Theory},
  FJOURNAL = {Journal of Spectral Theory},
    VOLUME = {12},
      YEAR = {2022},
    NUMBER = {4},
     PAGES = {1589--1622},
      ISSN = {1664-039X,1664-0403},
   MRCLASS = {47A10 (47A58 47B39)},
  MRNUMBER = {4590014},
MRREVIEWER = {Luo\ Yi\ Shi},
       DOI = {10.4171/jst/438},
       URL = {https://doi.org/10.4171/jst/438},
}

@article {EngelWulffZeidler2021,
    AUTHOR = {Engel, Alexander and Wulff, Christopher and Zeidler, Rudolf},
     TITLE = {Slant products on the {H}igson-{R}oe exact sequence},
   JOURNAL = {Ann. Inst. Fourier (Grenoble)},
  FJOURNAL = {Universit\'e{} de Grenoble. Annales de l'Institut Fourier},
    VOLUME = {71},
      YEAR = {2021},
    NUMBER = {3},
     PAGES = {913--1021},
      ISSN = {0373-0956,1777-5310},
   MRCLASS = {58J22 (19K33 46L80 51F30 57R67)},
  MRNUMBER = {4398217},
MRREVIEWER = {Jonathan\ M.\ Rosenberg},
       DOI = {10.5802/aif.3406},
       URL = {https://doi.org/10.5802/aif.3406},
}

@article {EwertMeyer2019,
    AUTHOR = {Ewert, Eske Ellen and Meyer, Ralf},
     TITLE = {Coarse geometry and topological phases},
   JOURNAL = {Comm. Math. Phys.},
  FJOURNAL = {Communications in Mathematical Physics},
    VOLUME = {366},
      YEAR = {2019},
    NUMBER = {3},
     PAGES = {1069--1098},
      ISSN = {0010-3616,1432-0916},
   MRCLASS = {46E35 (19M05 58B34)},
  MRNUMBER = {3927086},
       DOI = {10.1007/s00220-019-03303-z},
       URL = {https://doi.org/10.1007/s00220-019-03303-z},
}

@article{HasenfratzEtAl1998,
  author = {Hasenfratz, Peter and Laliena, Victor and Niedermayer, Ferenc},
  title = {{The index theorem in QCD with a finite cut-off}},
  journal = {Phys. Lett. B},
  volume = {427},
  year = {1998},
  number = {1--2},
  pages = {125--131},
  doi = {10.1016/S0370-2693(98)00315-3},
  url = {https://doi.org/10.1016/S0370-2693(98)00315-3}
}

@misc{Kowalski2009,
  author = {Kowalski, Emmanuel},
  title = {{Spectral theory in Hilbert spaces}},
  howpublished = {Lecture notes, ETH Z{\"u}rich},
  year = {2009},
  month = {Spring Semester},
  urldate = {2026-12-09},
  note = {\url{https://people.math.ethz.ch/~kowalski/spectral-theory.pdf}},
  url = {https://people.math.ethz.ch/~kowalski/spectral-theory.pdf}
}

@article {Kubota2022,
    AUTHOR = {Kubota, Yosuke},
     TITLE = {The index theorem of lattice {W}ilson-{D}irac operators via higher index theory},
   JOURNAL = {Ann. Henri Poincar\'e},
  FJOURNAL = {Annales Henri Poincar\'e. A Journal of Theoretical and Mathematical Physics},
    VOLUME = {23},
      YEAR = {2022},
    NUMBER = {4},
     PAGES = {1297--1319},
      ISSN = {1424-0637,1424-0661},
   MRCLASS = {19K56 (46L80 81T13)},
  MRNUMBER = {4407739},
MRREVIEWER = {Evgeniy\ V.\ Troitski\u i},
       DOI = {10.1007/s00023-022-01159-z},
       URL = {https://doi.org/10.1007/s00023-022-01159-z},
}

@article {LiWillett2018,
    AUTHOR = {Li, Kang and Willett, Rufus},
     TITLE = {Low-dimensional properties of uniform {R}oe algebras},
   JOURNAL = {J. Lond. Math. Soc. (2)},
  FJOURNAL = {Journal of the London Mathematical Society. Second Series},
    VOLUME = {97},
      YEAR = {2018},
    NUMBER = {1},
     PAGES = {98--124},
      ISSN = {0024-6107,1469-7750},
   MRCLASS = {46L80 (20F69 55M10)},
  MRNUMBER = {3764069},
MRREVIEWER = {Ignacio\ Vergara},
       DOI = {10.1112/jlms.12100},
       URL = {https://doi.org/10.1112/jlms.12100},
}

@article {Loring1988,
    AUTHOR = {Loring, Terry A.},
     TITLE = {{$K$}-theory and asymptotically commuting matrices},
   JOURNAL = {Canad. J. Math.},
  FJOURNAL = {Canadian Journal of Mathematics. Journal Canadien de Math\'ematiques},
    VOLUME = {40},
      YEAR = {1988},
    NUMBER = {1},
     PAGES = {197--216},
      ISSN = {0008-414X,1496-4279},
   MRCLASS = {47A55 (15A27 19A31 19K99 46L80 46M20)},
  MRNUMBER = {928219},
MRREVIEWER = {Claude\ Schochet},
       DOI = {10.4153/CJM-1988-008-9},
       URL = {https://doi.org/10.4153/CJM-1988-008-9},
}

@article {LudewigThiang2022,
    AUTHOR = {Ludewig, Matthias and Thiang, Guo Chuan},
     TITLE = {Cobordism invariance of topological edge-following states},
   JOURNAL = {Adv. Theor. Math. Phys.},
  FJOURNAL = {Advances in Theoretical and Mathematical Physics},
    VOLUME = {26},
      YEAR = {2022},
    NUMBER = {3},
     PAGES = {673--710},
      ISSN = {1095-0761,1095-0753},
   MRCLASS = {46L80 (46L60 58J50 81Q10 81V70)},
  MRNUMBER = {4557607},
       DOI = {10.4310/atmp.2022.v26.n3.a4},
       URL = {https://doi.org/10.4310/atmp.2022.v26.n3.a4},
}

@article {Nakamura2024,
    AUTHOR = {Nakamura, Shu},
     TITLE = {Remarks on discrete {D}irac operators and their continuum limits},
   JOURNAL = {J. Spectr. Theory},
  FJOURNAL = {Journal of Spectral Theory},
    VOLUME = {14},
      YEAR = {2024},
    NUMBER = {1},
     PAGES = {255--269},
      ISSN = {1664-039X,1664-0403},
   MRCLASS = {47B39 (81Q05 81T27)},
  MRNUMBER = {4741062},
       DOI = {10.4171/jst/478},
       URL = {https://doi.org/10.4171/jst/478},
}

@book {NowakYu2023,
    AUTHOR = {Nowak, Piotr W. and Yu, Guoliang},
     TITLE = {Large scale geometry},
    SERIES = {EMS Textbooks in Mathematics},
   EDITION = {Second},
 PUBLISHER = {EMS Press, Berlin},
      YEAR = {[2023] \copyright 2023},
     PAGES = {xvi+197},
      ISBN = {978-3-98547-018-1; 978-3-98547-518-6},
   MRCLASS = {51F30 (19K56 20F69 46L87 53C23 54C20 54E40 58B34)},
  MRNUMBER = {4646531},
}

@article {SchmidtUmeda2023,
    AUTHOR = {Schmidt, Karl Michael and Umeda, Tomio},
     TITLE = {Continuum limits for discrete {D}irac operators on 2{D} square lattices},
   JOURNAL = {Anal. Math. Phys.},
  FJOURNAL = {Analysis and Mathematical Physics},
    VOLUME = {13},
      YEAR = {2023},
    NUMBER = {3},
     PAGES = {Paper No. 46, 36},
      ISSN = {1664-2368,1664-235X},
   MRCLASS = {47A10 (47B37 47B93 81T27)},
  MRNUMBER = {4589246},
       DOI = {10.1007/s13324-023-00809-7},
       URL = {https://doi.org/10.1007/s13324-023-00809-7},
}

@incollection {Willett2020,
    AUTHOR = {Willett, Rufus},
     TITLE = {Bott periodicity and almost commuting matrices},
 BOOKTITLE = {{$K$}-theory in algebra, analysis and topology},
    SERIES = {Contemp. Math.},
    VOLUME = {749},
     PAGES = {379--388},
 PUBLISHER = {Amer. Math. Soc., [Providence], RI},
      YEAR = {[2020] \copyright 2020},
      ISBN = {978-1-4704-5026-7},
   MRCLASS = {46L80},
  MRNUMBER = {4087646},
MRREVIEWER = {Ralf\ Meyer},
       DOI = {10.1090/conm/749/15079},
       URL = {https://doi.org/10.1090/conm/749/15079},
}

@book {WillettYu2020,
    AUTHOR = {Willett, Rufus and Yu, Guoliang},
     TITLE = {Higher index theory},
    SERIES = {Cambridge Studies in Advanced Mathematics},
    VOLUME = {189},
 PUBLISHER = {Cambridge University Press, Cambridge},
      YEAR = {2020},
     PAGES = {xi+581},
      ISBN = {978-1-108-49106-8},
   MRCLASS = {46-02 (19Kxx 46L80 47L60 58J22)},
  MRNUMBER = {4411373},
MRREVIEWER = {Man-Ho\ Ho},
       DOI = {10.1017/9781108867351},
       URL = {https://doi.org/10.1017/9781108867351},
}

@article {Yamashita2021,
    AUTHOR = {Yamashita, Mayuko},
     TITLE = {A lattice version of the {A}tiyah-{S}inger index theorem},
   JOURNAL = {Comm. Math. Phys.},
  FJOURNAL = {Communications in Mathematical Physics},
    VOLUME = {385},
      YEAR = {2021},
    NUMBER = {1},
     PAGES = {495--520},
      ISSN = {0010-3616,1432-0916},
   MRCLASS = {58J20 (19K56)},
  MRNUMBER = {4275791},
MRREVIEWER = {Peter\ Haskell},
       DOI = {10.1007/s00220-021-04021-1},
       URL = {https://doi.org/10.1007/s00220-021-04021-1},
}

@article {Yu1997,
    AUTHOR = {Yu, Guoliang},
     TITLE = {Localization algebras and the coarse {B}aum-{C}onnes conjecture},
   JOURNAL = {$K$-Theory},
  FJOURNAL = {$K$-Theory. An Interdisciplinary Journal for the Development, Application, and Influence of $K$-Theory in the Mathematical Sciences},
    VOLUME = {11},
      YEAR = {1997},
    NUMBER = {4},
     PAGES = {307--318},
      ISSN = {0920-3036,1573-0514},
   MRCLASS = {19K56 (46L80 58G12)},
  MRNUMBER = {1451759},
MRREVIEWER = {Vicumpriya\ S.\ Perera},
       DOI = {10.1023/a:1007766031161},
       URL = {https://doi.org/10.1023/a:1007766031161},
}

@article {Yu1998,
    AUTHOR = {Yu, Guoliang},
     TITLE = {The {N}ovikov conjecture for groups with finite asymptotic dimension},
   JOURNAL = {Ann. of Math. (2)},
  FJOURNAL = {Annals of Mathematics. Second Series},
    VOLUME = {147},
      YEAR = {1998},
    NUMBER = {2},
     PAGES = {325--355},
      ISSN = {0003-486X,1939-8980},
   MRCLASS = {57R67 (19K35 19L47 46L89)},
  MRNUMBER = {1626745},
MRREVIEWER = {Evgeniy\ V.\ Troitski\u i},
       DOI = {10.2307/121011},
       URL = {https://doi.org/10.2307/121011},
}

@article {Yu2000,
    AUTHOR = {Yu, Guoliang},
     TITLE = {The coarse {B}aum-{C}onnes conjecture for spaces which admit a uniform embedding into {H}ilbert space},
   JOURNAL = {Invent. Math.},
  FJOURNAL = {Inventiones Mathematicae},
    VOLUME = {139},
      YEAR = {2000},
    NUMBER = {1},
     PAGES = {201--240},
      ISSN = {0020-9910,1432-1297},
   MRCLASS = {19K56 (46L80 57R67 58J22)},
  MRNUMBER = {1728880},
MRREVIEWER = {Nigel\ Higson},
       DOI = {10.1007/s002229900032},
       URL = {https://doi.org/10.1007/s002229900032},
}

\end{document}